\documentclass[11pt, a4paper]{amsart}
\usepackage{graphicx} 
\usepackage{geometry}
\usepackage{amssymb}
\usepackage{mathtools}
\usepackage{amsmath,bm}
\usepackage{appendix}
\usepackage{amsthm}
\usepackage{hyperref}
\hypersetup{colorlinks, allcolors=black}
\usepackage{color}   
\usepackage{stmaryrd}
\usepackage{dsfont}
\usepackage{caption}
\usepackage{subcaption}
\usepackage{float}
\usepackage{booktabs}
\usepackage{accents}
\usepackage{longtable}

\usepackage{xcolor}

\usepackage[style=numeric, backend=biber, giveninits=true, doi=false, url=false, isbn=false, maxnames=99]{biblatex}
\numberwithin{equation}{section}
\newtheorem{theorem}{Theorem}[section]
\newtheorem{proposition}[theorem]{Proposition}

\newtheorem{remark}[theorem]{Remark}
\newtheorem{lemma}[theorem]{Lemma}
\newtheorem{assumption}{Assumption}

\allowdisplaybreaks

\newcommand{\R}{\mathbb{R}}
\newcommand{\PP}{\mathbb{P}}

\newcommand{\FF}{\mathbb{F}}
\newcommand{\calF}{\mathcal{F}}

\newcommand{\RR}{\mathbb{R}}

\newcommand{\E}{\mathbb{E}}
\newcommand{\EP}{\E_{\PP^N_\theta}\!}

\newcommand{\CTN}{\mathcal{C}([0,1], \R^N)}

\newcommand{\calL}{\mathcal{L}}
\newcommand{\calN}{\mathcal{N}}
\newcommand{\calR}{\mathcal{R}}
\newcommand{\calE}{\mathcal{E}}
\newcommand{\calC}{\mathcal{C}}
\newcommand{\calB}{\mathcal{B}}
\newcommand{\calS}{\mathcal{S}}

\newcommand{\calG}{\mathcal{G}}

\newcommand{\PPRR}{\mathcal{P}_{p}(\RR)}
\newcommand{\PDRR}{\mathcal{P}_{2}(\RR)}

\newcommand{\tr}{\mathrm{tr}}
\renewcommand{\d}{\, \mathrm{d}}

\newcommand{\Lip}{\mathrm{Lip}}
\newcommand{\Var}{\mathrm{Var}}

\title{Testing for Common Noise in McKean--Vlasov Particle Systems}

\author[Th\'eophile Le Gall]{Th\'eophile Le Gall\textsuperscript{*}}
\author[Yating Liu]{Yating Liu\textsuperscript{*}}

\thanks{\hspace*{-\parindent}\textsuperscript{*}CEREMADE, CNRS, UMR 7534,
Universit\'e Paris-Dauphine, PSL University,
75016 Paris, France.\newline
E-mail addresses: \texttt{legall@ceremade.dauphine.fr}
and \texttt{liu@ceremade.dauphine.fr}.}

\begin{document}

\maketitle
\begin{center}
    December 27, 2026
\end{center}

\begin{abstract}
We  propose a test for the presence of common noise in a system of $N$ interacting diffusions of McKean--Vlasov type, observed at $n+1$ equidistant times over a fixed time horizon.
The drift and the idiosyncratic diffusion coefficient are unknown nuisance functions, and the test does not require their estimation.
The test is based on a suitably normalised average of the realized covariations between distinct particles.
As $N,n\to\infty$ with $N=o(n^{1/2})$, the test attains a prescribed asymptotic level uniformly over the nuisance class and is consistent.
It detects common-noise coefficients of order $N^{-1/2}\, n^{-1/4}$, so that a larger population allows the detection of a weaker common noise.  We also compute the limiting power of the test along local alternatives.
When the diffusion coefficients are constant, the test is asymptotically optimal. Finally, we illustrate the theoretical results using simulated data and apply the test to a panel of S\&P~500 stock prices.
\end{abstract}

\section{Introduction}\label{sec:introduction}
Over the past  decades, interacting particle systems and their mean-field limits \cite{McKean1966, Sznitman1991} have found applications in fields ranging from mathematical biology to finance (see e.g. \cite{fournier-jourdain17, Carmona-Fouque-sun, lucon-poquet2021, Vuong2022}). Most existing methods for statistical inference in interacting particle systems have been developed under the assumption that there is no common noise (see, for instance, \cite{della2022nonparametric, della2023lan, amorino2023parameter}). These methods typically rely on the propagation of chaos. As the number of particles $N\to\infty$, the empirical measure $\mu^N$ of the $N$ particles converges to a deterministic limit, and any fixed number of particles become asymptotically independent.

However, in addition to their idiosyncratic noises, the particles may be driven by a common noise affecting the entire population (see \cite{Carmona_Delarue2, LackerPolyMFG, nikolaev2025quantitative}).
In this case, the limit of $\mu^N$ is a random flow of conditional laws given the common noise, and the particles may remain dependent even as $N\to\infty$.
Propagation of chaos then holds only conditionally on the common noise \cite[Theorem~2.12]{Carmona_Delarue2}.
As illustrated in Figure~\ref{fig:visual}, the presence of common noise may not be readily apparent from the observed trajectories.
The difficulty lies in distinguishing the dependence induced by common noise from that arising from the interaction between particles through $\mu^N$, especially when both the drift and the idiosyncratic diffusion coefficient are unknown.
More recently, inference procedures have also been developed for systems of diffusions coupled through a common noise (see \cite{genon2026parametric}).
Testing for the absence of common noise is therefore a natural preliminary step in choosing an appropriate inference procedure. \smallskip

\subsection{Setting}

We consider a system of $N$ interacting one-dimensional particles
\[
\bm{X}_t = (X^1_t,...,X^N_t), \quad t\in[0,1]
\]
whose dynamics are defined by
\begin{equation}\label{eq:particle_system}
\left\{ \begin{aligned} 
& \d X^i_t = b\!\left(t,X^i_t, \mu^N_t\right)\d t + \sigma\!\left(t,X^i_t, \mu^N_t\right)\d B^i_t + \sigma_0\!\left(t,X^i_t, \mu^N_t\right)\d B^0_t, \quad i= 1, \ldots,N, \\ 
& \calL(X^1_0,...,X^N_0) = \mu^{\otimes N}_0,
\end{aligned} \right.
\end{equation}
where $\mu^N_t = N^{-1} \sum_{i=1}^N \delta_{X^i_t}$ is the empirical measure of the system.
Throughout the paper, we consider the time interval $[0,1]$. The processes $B^0,B^1,\ldots,B^N$ are mutually independent standard Brownian motions, independent of the initial particle positions.
For each $i=1,\ldots,N$, the Brownian motion $B^i$ represents the idiosyncratic noise of particle $i$, while $B^0$ models the common noise affecting all particles simultaneously.
The coefficients $b$, $\sigma$, and $\sigma_0$ capture respectively the drift, idiosyncratic volatility, and common noise intensity, each potentially depending on time, individual state, and the empirical distribution $\mu^N$. 
The functions $b$, $\sigma$ and $\sigma_0$ are unknown.
In this context, we are interested in testing the presence of common noise, \textit{i.e.} testing whether $\sigma_0$ vanishes identically, from the discrete observations
\[
\big(X^i_{t_m}\big)_{1\leq i\leq N,\ 0\leq m\leq n}, \qquad t_m = m/n,
\]
of the system over the fixed time horizon $[0,1]$.
The drift $b$ and the idiosyncratic coefficient $\sigma$ play the role of nuisance parameters. We consider the asymptotic regime in which both $N$ and $n$ tend to infinity.
For some of our results, we further assume that $N=o(n^{1/2})$.
\medskip

\subsection{Related works}
Statistical inference for interacting particle systems has attracted increasing attention over the past decade, with a particular emphasis on the estimation of the drift coefficient.
We refer to \cite{Kasonga1990} for an early contribution and to \cite{genon2024parametric} for a more recent one.
A goodness-of-fit test for the diffusion coefficient has also been proposed in \cite{heidari2025goodness}.

The problem of detecting common noise considered in this paper is also closely related to the literature on high-frequency statistics for semimartingales (see \cite{ait2014high, jacod2013test, discretization-processes, jacod2009testing}).
In particular, we refer to \cite{ait2020high} for factor models, \cite{ait2019principal} for principal component analysis and \cite{zheng2011estimation} for the estimation of integrated covariance matrices in the high-frequency setting.

To the best of our knowledge, no test for the presence of common noise in interacting particle systems has previously been proposed.
In Section~\ref{sec:main_result}, after presenting our main results, we compare them with those of the two most closely related studies \cite{amorino2023parameter, genon2026parametric} and discuss the connections between our test and the works \cite{kong2018systematic, pesaran2004general}.

\subsection{Contributions}
We propose a test for the absence of common noise that does not require estimating either the drift $b$ or the idiosyncratic diffusion coefficient $\sigma$.
The key observation underlying our approach is that, although the interaction through the empirical measure $\mu_t^N$ induces dependence between particles, only the common noise contributes to the quadratic covariation $\langle X^i,X^j\rangle$ between two distinct particles $i\neq j$.
We therefore consider the average realized covariation over all $N(N-1)$ pairs of distinct particles,
\[
F^{N,n} = \frac{1}{N(N-1)} \sum_{i\neq j} \sum_{m=1}^n \Delta^n_m X^i\, \Delta^n_m X^j,
\]
where $\Delta^n_m X^i = X^i_{t_m}-X^i_{t_{m-1}}$. We then construct our test statistic by normalising $F^{N,n}$ using an estimator of its asymptotic variance based solely on the observed increments.

We study the asymptotic properties of the proposed test as $N,n\to\infty$ with $N=o(n^{1/2})$.
We first establish that the test attains the prescribed asymptotic level $\alpha$ uniformly over the nuisance class and is consistent against any fixed alternative (Theorem~\ref{thm:test_level_alpha}). Beyond these results, our main contribution is to characterise the detection scale of the test in terms of both the number of particles and the sampling frequency. More precisely, we show that the test can detect common-noise coefficients of order
\[
\kappa_{N,n} = N^{-1/2}\,n^{-1/4},
\]
which we refer to as the detection scale.
Under local alternatives of the form $\sigma_{0,n}=\rho\,\kappa_{N,n}$, where $\rho$ satisfies the same regularity assumptions as $\sigma_0$, we derive an explicit expression for the limiting power of the test, with convergence holding uniformly over the nuisance class (Theorem~\ref{thm:test_local_alternative}--\textit{(i)}).
Furthermore, when both $\sigma$ and $\rho$ are constant, we show that no other test satisfying the same uniform asymptotic level constraint can achieve a higher limiting power.
Our test is therefore asymptotically optimal in this setting (Theorem~\ref{thm:test_local_alternative}--\textit{(ii)}).

The asymptotic regime $N\to\infty$ is of particular interest since increasing the number of particles improves the ability of the test to detect common noise.
Indeed, for fixed $N$, analogous results hold as $n\to\infty$, with a detection scale of order $n^{-1/4}$ (see Remark~\ref{rem:fixed_N}).
When $N\to\infty$, averaging over pairs of distinct particles reduces the fluctuations of $F^{N,n}$ under the null hypothesis to order $N^{-1}n^{-1/2}=\kappa_{N,n}^2$.
Since the signal is quadratic in $\sigma_0$, this yields an additional factor of $N^{-1/2}$ in the detection scale. Moreover, the two asymptotic regimes also differ in the expression for the limiting power under local alternatives.
For fixed $N$, the limiting signal-to-noise ratio is generally random, as it depends on the trajectories of the particle system, and the limiting power is obtained by taking an expectation over these trajectories.
By contrast, when $N\to\infty$, the limiting signal-to-noise ratio is deterministic and can be expressed in terms of the coefficients and the mean-field flow in the absence of common noise.

\subsection{Organisation of this paper}

The remainder of the paper is organised as follows.
In Section~\ref{sec:model_assumptions}, we state the main assumptions and describe the statistical model.
Section~\ref{sec:construction_estimators} is devoted to the construction of the test.
In Section~\ref{sec:main_result}, we present our main theoretical results and discuss their connections with the existing literature. In Section~\ref{sec:simulated}, we illustrate our theoretical results through numerical simulations and investigate the influence of the number of particles on the power of the test.
In particular, our simulations show that, for a fixed sampling frequency, increasing the number of particles allows for the detection of smaller common-noise coefficients, in agreement with the theoretical detection scale $\kappa_{N,n}$.
In Section~\ref{sec:financial}, we apply our test to a panel of S\&P~500 stocks, considering both the full panel and individual sectors. Finally, we prove Theorems~\ref{thm:test_level_alpha} and~\ref{thm:test_local_alternative} in Sections~\ref{sec:proof_thm} and~\ref{sec:proof_thm2}, respectively.
The remaining proofs are collected in Section~\ref{sec:proofs}.
\medskip

\section{Model and assumptions}\label{sec:model_assumptions}

In this section, we introduce the statistical model and state our main assumptions.
For the reader's convenience, the notation used throughout the paper is summarised in Appendix~\ref{sec:appendix_notation}.

\subsection{Assumptions}

We write $|\cdot|$ for the Euclidean norm on $\R^N$ and the absolute value on $\R$. 
The coefficients $b$, $\sigma$ and $\sigma_0$ are real-valued functions defined on $[0,1]\times\R\times\PDRR$.
Here, $\PDRR$ denotes the set of probability measures on $\R$ with a finite second moment, endowed with the $2$--Wasserstein distance
\begin{equation}\label{eq:def_wasserstein_distance}
    \mathcal{W}_2(\mu, \nu) = \underset{\pi\in \Pi(\mu, \nu)}{\inf} \left\{\int_{\R\times \R}|x-y|^2\, \pi(dx,dy) \right\}^{\frac{1}{2}},
\end{equation} 
where $\Pi(\mu, \nu)$ denotes the set of probability measures on $\R\times \R$ with respective marginals $\mu$ and $\nu$. Throughout the paper, all functions are assumed to be Borel measurable, with product spaces equipped with the product topology.

\smallskip

Before stating our assumptions, we introduce two regularity seminorms.
For a map $f:[0,1]\times\R\times\PDRR\to\R$, we set
\[
|f|_{\Lip} \coloneqq \sup_{t\in[0,1]}\ \sup_{(x,\mu)\neq(y,\nu)} \frac{\left|f(t,x,\mu)-f(t,y,\nu)\right|}{|x-y|+\mathcal{W}_2(\mu,\nu)}, \qquad |f|_{1/2} \coloneqq \sup_{(x,\mu)}\ \sup_{s\neq t} \frac{\left|f(t,x,\mu)-f(s,x,\mu)\right|}{\big(1+|x|+\mathcal{W}_2(\mu,\delta_0)\big)\,|t-s|^{1/2}},
\]
both with values in $[0,\infty]$.
We say that $f$ is Lipschitz in $(x,\mu)$ uniformly in time when $|f|_{\Lip}<\infty$, and $\tfrac12$-Hölder continuous in time up to a linear weight in space and measure when $|f|_{1/2}<\infty$.

\smallskip

We work under the following integrability property for the initial condition $\mu_0$.
\begin{assumption}\label{ass:initial_condition}
For an index $p\geq 8$, we have $\mu_0 \in \PPRR$.
\end{assumption}

We make the following Lipschitz smoothness assumption on the drift coefficient.
\begin{assumption}\label{ass:drift}
The drift $b : [0,1]\times\R\times\PDRR \to \R$ is Lipschitz in $(x, \mu)$ uniformly in time, and is $\tfrac{1}{2}$-Hölder continuous in time up to a linear weight in space and measure.
\end{assumption}
\noindent
Fix $L>0$.
We denote by $\calB$ the space of functions $b$ satisfying Assumption~\ref{ass:drift} and such that
\[
\max\big(|b|_{1/2}, |b|_{\Lip}, \sup_{t\in[0,1]} \left|b(t, 0, \delta_0)\right|\big) \leq L.
\]

We work under Lipschitz regularity and ellipticity assumptions on the idiosyncratic coefficient.
\begin{assumption}\label{ass:sigma}
The idiosyncratic coefficient $\sigma : [0,1]\times\R\times\PDRR \to \R$ is Lipschitz in $(x, \mu)$ uniformly in time, and is $\tfrac{1}{2}$-Hölder continuous in time up to a linear weight in space and measure.
Moreover, there exists $\underline\sigma>0$ such that 
\[
\forall\, t\in[0,1], \, x\in \R, \, \mu\in \PDRR, \quad \sigma^2(t,x, \mu) \geq \underline{\sigma}^2.
\]
\end{assumption}
\noindent
Fix $\underline\sigma \in (0,L)$.
We denote by $\calS$ the space of functions $\sigma$ satisfying Assumption~\ref{ass:sigma} with the fixed lower bound $\underline \sigma$ and  such that
\[
\max\big(|\sigma|_{1/2}, |\sigma|_{\Lip}, \sup_{t\in[0,1]} \left|\sigma(t, 0, \delta_0)\right|\big) \leq L.
\]

We make the following Lipschitz regularity assumption on the common noise coefficient.
\begin{assumption}\label{ass:sigma_0}
The common noise coefficient $\sigma_0 : [0,1]\times\R\times\PDRR \to \R$ is Lipschitz in $(x, \mu)$ uniformly in time, and is $\tfrac{1}{2}$-Hölder continuous in time up to a linear weight in space and measure.
\end{assumption}
\noindent
We denote by $\calS_0$ the space of functions $\sigma_0$ satisfying Assumption~\ref{ass:sigma_0} such that
\[
\max \big(|\sigma_0|_{1/2}, |\sigma_0|_{\Lip}, \sup_{t\in[0,1]} \left|\sigma_0(t, 0, \delta_0)\right|\big) \leq L.
\]
Throughout the paper, the common-noise coefficient ranges over a calibrated class whose amplitude $\kappa\in[0,1]$ may depend on $(N,n)$, and all estimates are expressed in terms of $\kappa$.
For $\kappa \in [0,1]$, we define the calibrated class
\begin{equation}\label{eq:def_S0_kappa}
\calS_0(\kappa) \coloneqq \kappa\,\calS_0 = \big\{\kappa\,\rho \,:\, \rho\in\calS_0\big\}.
\end{equation}
Since $\kappa\leq1$, one has $\calS_0(\kappa)\subset\calS_0$, and every $\sigma_0\in\calS_0(\kappa)$ satisfies
\[
\max\big(|\sigma_0|_{1/2},\, |\sigma_0|_{\Lip}, \sup_{t\in[0,1]} \left|\sigma_0(t,0,\delta_0)\right|\big)\leq \kappa\, L,
\]
so that the Hölder, Lipschitz and the anchoring constants of the common-noise coefficient are controlled by its amplitude $\kappa$. 
This is the only property of $\calS_0(\kappa)$ used in the proofs.

We say that the joint regime condition holds if, as $n\to\infty$,
$N=N_n$ and
\begin{equation}\label{eq:joint_regime}
N_n \to\infty,\qquad
N_n = o(n^{1/2}), \qquad
\sigma_{0,n}\in\calS_0(\kappa_{N,n}), \qquad
\kappa_{N,n}\coloneqq N^{-1/2}\,n^{-1/4}.
\end{equation}

Assumptions~\ref{ass:initial_condition},~\ref{ass:drift},~\ref{ass:sigma},~\ref{ass:sigma_0} are sufficient to guarantee the well-posedness of \eqref{eq:particle_system}.
Indeed, for every $(b, \sigma, \sigma_0)\in \calB\times\calS\times\calS_0$, the coefficients of \eqref{eq:particle_system}, seen as functions of $\bm X_t\in\R^N$, are Lipschitz with linear growth, since the empirical measure map is $1$-Lipschitz from $\R^N$ into $(\PDRR,\mathcal W_2)$, so that \eqref{eq:particle_system} admits a unique strong solution, see \cite[Chapter IX]{revuz2013continuous}.

\medskip

\subsection{Statistical model}\label{subsec:statistical_model}

We work on the canonical space $\calC^N = \CTN$ of continuous trajectories of $N$ particles, endowed with the topology of uniform convergence and the associated Borel $\sigma$-algebra $\calF$.
 We denote by $\bm{X} = (X^1, \ldots, X^N)$ the canonical process on $\calC^N$, defined coordinate-wise by $X^i_t(\omega) = \omega^i_t$, and by $\FF = (\calF_t)_{t\in[0,1]}$ the natural filtration, where $\calF_t \coloneqq \sigma(\bm{X}_s, \, s\leq t)$.

Fix an initial distribution $\mu_0$ satisfying Assumption~\ref{ass:initial_condition}.
The parameter space is
\begin{equation}\label{eq:Theta_def}
    \Theta \coloneqq \calB \times \calS \times \calS_0,
\end{equation}
and we write a generic element as $\theta = (b, \sigma, \sigma_0)$.
For $\kappa\in[0,1]$, we also set $\Theta(\kappa) \coloneqq \calB\times\calS\times\calS_0(\kappa)$, where $\calS_0(\kappa)$ is the calibrated class defined in \eqref{eq:def_S0_kappa}, so that $\Theta(\kappa)\subset\Theta$ and $\Theta(1)=\Theta$.
Since the coefficients act on each particle only through its own state and the empirical measure $\mu^N$ of the system, a given $\theta\in \Theta$ specifies the particle system \eqref{eq:particle_system} for every number of particles $N\geq2$, so that the class $\Theta$ does not depend on $N$.

We denote by $\PP^N_\theta$ the law of the solution of \eqref{eq:particle_system} on the canonical space $(\calC^N, \calF)$, and by $\EP$ the corresponding expectation. 
As $\mu_0$ is fixed throughout, we omit it from the notation.

The system is observed at the times $t_m = m/n$, $m = 0, \ldots, n$, and we define the observation $\sigma$-fields
\begin{equation*}
\calF^{\,n}_m = \sigma\left(\bm{X}_{t_k}, \, 0\leq k\leq m\right), \quad m = 0, \ldots, n.
\end{equation*}
We consider a sequence of integers $(N_n)_{n\geq 1}$ with $N_n\geq 2$ and we write $N=N_n$. 
All limits are taken as $n\to\infty$.

The following conventions on parameters are used throughout the paper. 
For $\theta=(b,\sigma,\sigma_0)\in\Theta$, we write $\theta^0 \coloneqq (b,\sigma,0)$ for the parameter with the same nuisance parameter $(b,\sigma)$ and no common noise, so that $\PP^N_{\theta^0}$ is the law of the system under the null hypothesis. 
More generally, a superscript $0$ on a parameter indicates that its common-noise coefficient is identically zero. 
When the coefficients depend on $n$, we consider a sequence $\theta_n=(b_n,\sigma_n,\sigma_{0,n})$ in $\Theta$, and $\PP^N_{\theta_n}$ then denotes the law on $\calC^{N_n}$ of the system with $N=N_n$ particles and coefficients $\theta_n$.
A subscript $n$ on a parameter or on a coefficient always indicates such a dependence.
Unless stated otherwise, $\|\cdot\|_{L^p}$ denotes the norm of $L^p(\PP^N_\theta)$, where $\theta$ is the parameter under consideration. 
Whenever a statement or a proof involves a specific parameter or a specific sequence of parameters, it is defined at the beginning of this statement or proof.
\smallskip

The statistical experiment generated by the observations $(\bm{X}_{t_m})_{0\leq m\leq n}$ is realized as
\begin{equation}\label{eq:experiment}
\calE_n = \Big(\calC^{N_n}, \, \calF^{\, n}_n, \, \big(\PP^{N_n}_{\theta} \big|_{\calF^{\, n}_n} \big)_{\theta\in \Theta} \Big),\, n\geq 1.
\end{equation}

A test in the experiment $\calE_n$ is an $\calF^{\, n}_n$-measurable map $\psi : \calC^N\to\{0,1\}$, and its law under $\PP^N_\theta$ only depends on the restriction of this measure to $\calF^{\, n}_n$. 

We introduce the classes of common-noise coeﬃcients under  the null  and  alternative hypotheses, respectively denoted by $\calS_0^0$ and $\calS_0^1$,
\begin{equation}
\begin{aligned}
    & \calS_0^0 = \left\{\sigma_0\in \calS_0, \, \sigma_0(t,x, \mu) = 0, \, \forall (t,x, \mu)\in [0,1]\times\R\times\PDRR \right\}, \\
    & \calS_0^1 = \left\{\sigma_0\in \calS_0, \, \sigma_0(t,x, \mu) > 0, \, \forall (t,x, \mu)\in [0,1]\times\R\times\PDRR  \right\}.
\end{aligned}
\end{equation}
The associated full parameter spaces are denoted by $\Theta^0$ and $\Theta^1$, where $\Theta^k \coloneqq \calB\times\calS \times \calS_0^k$ for $k\in \{0,1\}$.
In particular, $\Theta^0 = \Theta(0) = \{\theta^0, \, \theta\in\Theta\}$ is the set of parameters of the null hypothesis, and $\Theta^0\subset\Theta(\kappa)$ for every $\kappa\in[0,1]$.
The null hypothesis corresponds to the absence of common noise,
\[
H_0 : \sigma_0 \in \calS_0^0,
\]
and the alternative hypothesis is $H_1:\sigma_0\in\calS_0^1$.
The null hypothesis is associated with the measures $\PP^N_\theta$, $\theta\in\Theta^0$, and the alternative with the measures $\PP^N_\theta$, $\theta\in\Theta^1$.
Since $\sigma_0$ and $-\sigma_0$ induce the same law $\PP^N_\theta$, the positivity required in $\calS_0^1$ only means that $\sigma_0$ does not vanish, in which case its sign is constant by continuity.

\bigskip

\section{Construction of the test}\label{sec:construction_estimators}

We first identify a signal $F^N$ that vanishes under $H_0$ and is positive under $H_1$, then estimate it from the discrete observations and normalise the estimator, which yields the test.
The test exploits the quadratic covariations that the common noise induces between distinct particles.
Since the Brownian motions $B^0, B^1, \ldots, B^N$ are mutually independent, for $i \neq j$,
\begin{equation}\label{eq:cross_covariation}
\langle X^i, X^j \rangle_t = \int_0^t \sigma_0(s,X^i_s, \mu^N_s)\, \sigma_0(s,X^j_s, \mu^N_s) \d s, \quad t\in[0,1].
\end{equation}
The cross-covariation between distinct particles thus depends \emph{only} on the common noise coefficient $\sigma_0$.
We aggregate all pairwise cross-covariations by averaging over the $N(N-1)$ off-diagonal pairs:
\begin{equation}\label{eq:def_F_N}
F^N \coloneqq \frac{1}{N(N-1)} \sum_{i \neq j} \langle X^i, X^j \rangle_1 = \frac{1}{N(N-1)} \sum_{i \neq j} \int_0^1 \sigma_0(t,X^i_t, \mu^N_t)\, \sigma_0(t,X^j_t, \mu^N_t) \d t.
\end{equation}
Under $H_0$, the off-diagonal covariations vanish and $F^N = 0$ almost surely.
Under $H_1$, all oﬀ-diagonal covariations
are strictly positive and $F^N > 0$ almost surely.
The signal $F^N$ thus separates the null from the alternative.
The positivity condition in $\calS_0^1$ cannot be dropped, since a common-noise coefficient that changes sign may produce a vanishing signal although $\sigma_0\not\equiv0$, see Remark~\ref{rem:detected_quantity}.

If the whole path were observed, $\langle X^1,X^2\rangle_1$ would be known and the testing problem would be trivial, so that the discrete observation scheme is what makes it non-trivial, as in the high-frequency literature \cite{ait2014high, discretization-processes}.

The observation times of Section~\ref{subsec:statistical_model} read $t_m=m\,h_n$ with $h_n=1/n$.
We consider the following estimator of $F^N$ based on the
discrete observations, 
\begin{equation}\label{eq:def_FNn}
F^{N,n} = \displaystyle \frac{1}{N(N-1)} \sum_{i\neq j} \sum_{m=1}^n \Delta^n_m X^i\, \Delta^n_m X^j,
\end{equation}
where, for any continuous process $Y=(Y_t)_{t\in[0,1]}$, $\Delta^n_m Y = Y_{t_m} - Y_{t_{m-1}}$.
This estimator is consistent by \cite[Theorem 3.4.1]{discretization-processes}.
Its fluctuations in the joint regime \eqref{eq:joint_regime} are described by the central limit theorem of Proposition~\ref{prop:clt_joint}, on which the test is built.
For fixed $N$, $\sqrt{n}(F^{N,n} - F^N)$ converges stably in law, as $n\to\infty$, to a random variable that is centered Gaussian conditionally on the trajectories (see \cite[Theorem~5.4.2]{discretization-processes}), with conditional variance
\begin{equation}\label{eq:def_V^N}
    V^N \coloneqq \frac{2}{N^2(N-1)^2} \sum_{i\neq j} \sum_{k\neq l} \int_0^1 c^{ik}_t\, c^{jl}_t \d t,
\end{equation}
where the processes $(c^{ij}_t)_{t\in[0,1]}$ are given, for every $t\in[0,1]$, $i,j=1,...,N$, by
\begin{equation}\label{eq:def_vs}
\left\{
\begin{aligned}
    c^{ii}_t &= \sigma^2(t,X^i_t, \mu^N_t) + \sigma_0^2(t,X^i_t, \mu^N_t), \quad i=1,...,N, \\
    c^{ij}_t &= \sigma_0(t,X^i_t, \mu^N_t)\, \sigma_0(t,X^j_t, \mu^N_t), \quad i\neq j.
\end{aligned} \right.
\end{equation}
To normalise $F^{N,n}$, we use the consistent estimator of $V^N$ defined by
\begin{equation}\label{eq:def_Vn}
V^{N,n} \coloneqq \frac{1}{N^2(N-1)^2} \sum_{i\neq j, \, k\neq l} \left(A^{ijkl}_n - D^{ijkl}_n \right),
\end{equation}
where
\begin{equation*}
\begin{aligned}
    A^{ijkl}_n &= n\, \sum_{m=1}^{n-1} \Delta^n_m X^i\, \Delta^n_m X^j\, \Delta^n_m X^k\, \Delta^n_m X^l, \\
    D^{ijkl}_n &= n\, \sum_{m=1}^{n-1} \Delta^n_m X^i\, \Delta^n_m X^j\, \Delta^n_{m+1} X^k\, \Delta^n_{m+1} X^l.
\end{aligned}
\end{equation*}
The test statistic is defined on the event $\{V^{N,n}>0\}$ by
\begin{equation}\label{eq:U_N_def}
U^{N,n} \coloneqq \sqrt{\frac{n}{\,V^{N,n}}} \,F^{N,n}.
\end{equation}
The estimator $V^{N,n}$ may take nonpositive values, since the terms $D^{ijkl}_n$ are subtracted in \eqref{eq:def_Vn}.
On the event $\{V^{N,n}\leq 0\}$, the normalisation in \eqref{eq:U_N_def} is undefined, and we set $U^{N,n}=0$ by the convention \eqref{eq:convention_UNn} below.

Fix $\alpha\in(0,1)$ and let $q_{1-\alpha}$ be the $(1-\alpha)$-quantile of the standard normal distribution.
We define the test
\begin{equation}\label{eq:test}
\phi^{N,n} \coloneqq \bm 1_{\{V^{N,n} \leq 0\}} + \bm 1_{\{V^{N,n} > 0,\ U^{N,n} > q_{1-\alpha}\}},
\end{equation}
which rejects $H_0$ if $\phi^{N,n}=1$ and accepts it if $\phi^{N,n}=0$.
Since $\{V^{N,n}>0\}\in\calF^{\,n}_n$, the test $\phi^{N,n}$ of \eqref{eq:test} is $\calF^{\,n}_n$-measurable, hence a test in the sense of Section~\ref{subsec:statistical_model}.
On the event $\{V^{N,n}\leq 0\}$, the test rejects $H_0$, regardless of the value $U^{N,n}=0$ set by this convention.
This choice does not affect the asymptotic level, since, in the joint regime~\eqref{eq:joint_regime}, the probability of $\{V^{N,n}\leq 0\}$ vanishes under the null hypothesis by Lemma~\ref{lem:relative_consistency}--\textit{(iii)}, and it avoids a separate treatment of this event in the proof of consistency.
In this regime, the test statistic $U^{N,n}$ is asymptotically distribution-free under the null hypothesis, see Proposition~\ref{prop:clt_joint}.
In particular, the nuisance coefficients $b$ and $\sigma$ need not be estimated.

\medskip

\section{Main results}\label{sec:main_result}

The following theorems are stated uniformly over the nuisance class $\calB\times\calS$, except for the optimality
statement in Theorem~\ref{thm:test_local_alternative}--\textit{(ii)},
which concerns the constant-diffusion model. 
The first theorem establishes the basic properties of the test, namely its asymptotic level and its consistency.

\begin{theorem}\label{thm:test_level_alpha}
Assume Assumptions~\ref{ass:initial_condition},~\ref{ass:drift},~\ref{ass:sigma} and~\ref{ass:sigma_0} hold.
\begin{enumerate}

\item[\textit{(i)}] \textbf{Uniform asymptotic level.} Under the null hypothesis $H_0:\sigma_0\in \calS_0^0$, for every sequence of integers $(N_n)_{n\geq1}$ such that $N_n\geq2$, $N_n\to\infty$ and $N_n=o(n^{1/2})$,
\begin{equation}\label{eq:unif_level}
\lim_{n\to\infty} \, \sup_{\theta\in \Theta^0} \left|\PP^{N_n}_{\theta} \left(\phi^{N_n,n}=1\right) - \alpha\right|=0.
\end{equation}

\item[\textit{(ii)}] \textbf{Asymptotic consistency.} For every fixed $\sigma_0 \in \calS_0^1$, writing $\theta=(b,\sigma,\sigma_0)\in\Theta^1$,
\[
\lim_{n\to\infty}\, \sup_{N\geq2}\, \sup_{(b,\sigma)\in\calB\times\calS} \PP^N_\theta \left(\phi^{N,n}=0\right) = 0.
\]
\end{enumerate}
\end{theorem}

\medskip 

Theorem~\ref{thm:test_level_alpha} describes the test at the two extremes, under the null and against fixed alternatives.
Against a fixed $\sigma_0>0$, the signal $F^N$ is positive, while the estimation error $F^{N,n} - F^N$ is of order $n^{-1/2}$ by Lemma~\ref{lem:cons_est_quad_var}, so that the rejection probability tends to one.
The theorem does not say how small a common noise the test can detect, nor whether another procedure could detect it better. Theorem~\ref{thm:test_local_alternative} below provides the central asymptotic result of the paper. 
The scale of the detection frontier is fixed by two competing magnitudes. 
First, by Proposition~\ref{prop:clt_joint} the fluctuations of $F^{N,n}$ around $F^N$ are of order $N^{-1}\, n^{-1/2}$.
Second, the signal is quadratic in the common-noise intensity, because each off-diagonal covariation $\langle X^i, X^j\rangle_1$ is built from a product $\sigma_0(t,X^i_t, \mu^N_t)\, \sigma_0(t,X^j_t, \mu^N_t)$, so that $F^N$ scales like $\sigma_0^2$.
A common-noise intensity of order $\kappa_{N,n} = N^{-1/2}\,n^{-1/4}$ thus generates a signal $F^N$ of the same order as the fluctuations of its estimator.
We therefore consider, in the joint regime~\eqref{eq:joint_regime}, the local alternatives $\sigma_{0,n}=\rho\,\kappa_{N,n}$, with $\rho\in\calS_0$.

To state the optimality of the test, we denote by $\Theta_{\mathrm{cst}}$ the set of parameters $(b,\sigma,\sigma_0)\in\Theta$ whose coefficients $\sigma$ and $\sigma_0$ are constant, with $\sigma^2\in[\underline\sigma^2,L^2]$ and  $\sigma_0^2\in[0,L^2]$, the drift $b\in\calB$ being arbitrary, and we set $\Theta^0_{\mathrm{cst}} \coloneqq \Theta_{\mathrm{cst}}\cap\Theta^0$.
We say that a sequence $(\psi^{N,n})_{n\geq1}$ of $\calF^{\,n}_n$-measurable tests has uniform asymptotic level $\alpha$ over the null class if
\begin{equation}\label{eq:unif_level_constant}
\limsup_{n\to\infty}\ \sup_{\theta\in\Theta^0_{\mathrm{cst}}}\PP^N_\theta\left(\psi^{N,n}=1\right)\leq\alpha,
\end{equation}
that is, uniformly over the drifts $b\in\calB$ and the constant idiosyncratic coefficients $\sigma^2\in[\underline\sigma^2,L^2]$.
Since $\Theta^0_{\mathrm{cst}}\subset\Theta^0$, Theorem~\ref{thm:test_level_alpha}--\textit{(i)} shows that in the joint regime the test $\phi^{N,n}$ belongs to this class, so that the comparison in Theorem~\ref{thm:test_local_alternative}--\textit{(ii)} is made among procedures sharing its level guarantee.
\smallskip

For $(b,\sigma)\in\calB\times\calS$, let $(\nu_t)_{t\in[0,1]}$ denote the flow of marginal laws of the McKean-Vlasov equation without common noise
\begin{equation}\label{eq:MKV_no_CN}
\d\bar Y_t=b(t,\bar Y_t,\nu_t)\d t+\sigma(t,\bar Y_t,\nu_t)\d W_t,\qquad \nu_t=\calL(\bar Y_t),\qquad \calL(\bar Y_0)=\mu_0,
\end{equation}
where $W$ is a Brownian motion independent of $\bar Y_0$, on some probability space.
This equation is well posed under Assumptions~\ref{ass:initial_condition},~\ref{ass:drift} and~\ref{ass:sigma}, see \cite[Proposition~2.8]{Carmona_Delarue2} with $\sigma_0\equiv0$.
The flow $(\nu_t)_{t\in[0,1]}$ is deterministic and depends only on $(b,\sigma)$ and $\mu_0$.
\smallskip

\begin{theorem}\label{thm:test_local_alternative}
Assume Assumptions~\ref{ass:initial_condition},~\ref{ass:drift},~\ref{ass:sigma} and~\ref{ass:sigma_0} hold.
Let $\alpha\in(0,1)$, and let $N=N_n$ with $N_n\geq2$, $N_n\to\infty$ and $N_n=o(n^{1/2})$.
For $\rho\in\calS_0$, set $\sigma_{0,n} = \rho\,\kappa_{N,n} \in \calS_0(\kappa_{N,n})$.
For $(b,\sigma)\in \calB\times\calS$, we write $\theta_n \coloneqq (b,\sigma,\sigma_{0,n}) \in \Theta(\kappa_{N,n})$ for the corresponding local alternative.
Set
\[
\gamma(\rho) =\int_0^1 \Big(\int_\R \rho(t,x, \nu_t)\nu_t(\mathrm{d}x)\Big)^2 \d t\, \bigg(2\int_0^1  \Big(\int_\R \sigma(t,x, \nu_t)^2\nu_t(\mathrm{d}x)\Big)^2 \d t\bigg)^{-\frac{1}{2}},
\]
which depends on $(b,\sigma)$ through the flow of measures $(\nu_t)_{t\in[0,1]}$ and the idiosyncratic intensity $\sigma$.
\begin{enumerate}
\item[\textit{(i)}] \textbf{Limiting power on local alternatives.} For every $\rho\in \calS_0$, the power along the local alternative satisfies, uniformly over the nuisance class,
\[
\lim_{n\to\infty} \, \sup_{(b,\sigma)\in \calB\times\calS} \, \Big|\PP^N_{\theta_n} \left(\phi^{N,n}=1 \right) - \Phi\left(\gamma(\rho) - q_{1-\alpha}\right)\Big| = 0,
\]
where $\Phi$ denotes the cumulative distribution function of a standard normal random variable.
\smallskip

\item[\textit{(ii)}] \textbf{Power envelope at the detection boundary.}
Suppose moreover that $\rho$ is a constant with $\rho^2\in(0,L^2]$.
Then, for every sequence $(\psi^{N,n})_{n\geq1}$ of $\calF^{\,n}_n$-measurable tests satisfying \eqref{eq:unif_level_constant},
\[
\limsup_{n\to\infty}\ \sup_{b\in\calB, \sigma^2\in[\underline\sigma^2,L^2]} \Big(\PP^N_{\theta_n}\big(\psi^{N,n}=1\big) - \Phi\big(\gamma(\rho)-q_{1-\alpha}\big)\Big) \leq0,
\]
where $\sigma$ ranges over constant idiosyncratic coefficients, for which $\theta_n\in\Theta_{\mathrm{cst}}$ and $\gamma(\rho) = \rho^2/(\sqrt2\,\sigma^2)$.
\end{enumerate}
\end{theorem}

Theorem~\ref{thm:test_local_alternative} identifies $\kappa_{N,n}$ as the detection boundary in the constant-diffusion setting.

Part~\textit{(i)} is an attainability statement: uniformly over the nuisance class, the power of $\phi^{N,n}$ converges to $\Phi(\gamma(\rho)-q_{1-\alpha})$, where the deterministic quantity $\gamma(\rho)$ compares the signal generated by the local alternative, computed along the McKean--Vlasov flow without common noise, with the standard deviation of the statistic under the null, and thus plays the role of a local signal-to-noise ratio. 
When $\rho$ vanishes or changes sign, the sequence lies outside $H_1$, and \textit{(i)} gives the limiting rejection probability along it.

Part~\textit{(ii)} is an impossibility statement: when the idiosyncratic coefficient $\sigma$ is an unknown constant and $\rho$ is constant, no sequence of tests with the same level guarantee as $\phi^{N,n}$ can asymptotically exceed this power.
The two parts then meet exactly, so that $\Phi(\gamma(\rho)-q_{1-\alpha})$ is the asymptotic power envelope of the local testing problem and $(\phi^{N,n})_{n\geq1}$ is asymptotically optimal in the constant-diffusion setting.

As $\rho^2$ ranges over $(0,L^2]$ with $L$ being arbitrary, the power envelope $\Phi(\gamma(\rho)-q_{1-\alpha})$ increases from $\alpha$ to $1$, so that a common noise of intensity $\rho\,\kappa_{N,n}$ with small $\rho^2$ cannot be detected by any test of asymptotic level $\alpha$ with power much larger than $\alpha$, whereas for large $\rho^2$ the power of $\phi^{N,n}$ is close to one.
Part~\textit{(ii)} also has a transparent interpretation in terms of limit experiments. 
By Lemma~\ref{lem:LAN}, the log-likelihood ratio of the local alternative with respect to the null behaves asymptotically as that of $\calN(\gamma(\rho),1)$ with respect to $\calN(0,1)$, a problem in which the one-sided test rejecting above $q_{1-\alpha}$ is most powerful by the Neyman--Pearson lemma, see \cite[Theorem~3.2.1]{lehmann2005testing}. 
The test $\phi^{N,n}$ asymptotically reproduces this optimal test, see \cite{LeCam1986} and \cite[Chapter~15]{vanderVaart1998} for this approach to asymptotic optimality.
Part~\textit{(ii)} is restricted to constant idiosyncratic coefficients, and whether $\phi^{N,n}$ still attains the power envelope for general $\sigma\in\calS$ is left open.

\medskip

\textbf{Comparison with related work.} Closest to our setting are two recent works on parametric inference from discrete observations over a fixed time horizon, as $N,n\to\infty$.
\cite{amorino2023parameter} jointly estimate the drift and diffusion parameters of an interacting particle system without common noise, whose two coefficients depend on the state of the particle and on the empirical measure.
\cite{genon2026parametric} consider $N$ diffusions that do not interact and are coupled through a common noise only, of the form $\mathrm{d} \xi^i_t = b(\xi^i_t,\tau)\d t+\sqrt{v}\,(\mathrm{d} B^i_t+\sqrt{c}\d B^0_t)$, where the constants $v,c>0$ and the drift parameter $\tau$ are unknown.
Our study differs from these works in three respects.
First, we do not estimate the coefficients but test whether a common noise is present.
Second, in the parametrisation of \cite{genon2026parametric}, our null hypothesis is $c=0$.
Their assumption $c>0$ excludes this value.
Let $\widehat c_{n,N}$ denote their estimator of $c$.
The expression $2c^2$ for the limiting variance of $\sqrt{n}\,(\widehat c_{n,N}-c)$ vanishes at $c=0$ (see \cite[Theorem~1]{genon2026parametric}).
Near the null, the test can detect a common noise with variance $\sigma_0^2$ of order $N^{-1}n^{-1/2}$.
For fixed $v$, this order is much smaller than the $n^{-1/2}$ estimation error for a fixed $c>0$.
The asymptotic regimes also differ, since our limit theorems require $N=o(n^{1/2})$ whereas their asymptotic normality results are stated under $n^{1/2}=o(N)$.
Third, our model is nonparametric and combines the two sources of dependence that these works treat separately, namely the mean-field interaction of \cite{amorino2023parameter} and the common noise of \cite{genon2026parametric}.

For large panels, \cite{kong2018systematic} estimates the systematic and idiosyncratic parts of the integrated volatility of each component of a high-dimensional It\^o process.
This work concerns estimation and assumes a positive lower bound on the smallest eigenvalue of the Gram matrix of the loadings on the common Brownian motions, divided by the dimension, see \cite[Assumption~4]{kong2018systematic}.
In the present paper, the common-noise coefficient is zero under the null hypothesis and tends to zero along the local alternatives.

In the econometrics of panel data, the cross-section dependence test of \cite{pesaran2004general} is based on the average of the pairwise correlation coefficients of the residuals of individual regressions, a discrete-time statistic close in spirit to ours.
Its power is analysed under local alternatives in a multi-factor error model with factor loadings of order $N^{-1/2}$ times the inverse fourth root of the time dimension, see \cite[Section~8.1]{pesaran2004general}.
This is the same order as the local scale $\kappa_{N,n}$.
In our framework, the observations are those of a continuous-time system over a fixed time horizon, the statistic is computed from the raw increments without a preliminary regression, and the particles interact under the null hypothesis as well, since the coefficients depend on the empirical measure.
\begin{remark}[A limitation of our test]\label{rem:detected_quantity}
The test detects the common noise through a mean-field average of $\sigma_0$.
Fix $\theta\in\Theta$ and let $(\mu_t)_{t\in[0,1]}$ be the flow of conditional laws given $B^0$ of the McKean-Vlasov process with common noise associated with $\theta$, which is the limit of $(\mu^N_t)_{t\in[0,1]}$ by the conditional propagation of chaos \cite[Theorem~2.12]{Carmona_Delarue2}.
By propagation of chaos, which is conditional when $\sigma_0\not\equiv0$, $F^N$ converges in probability, as $N\to\infty$, to
\[
F^\infty\coloneqq\int_0^1\Big(\int_\R\sigma_0(t,x,\mu_t)\,\mu_t(\mathrm{d}x)\Big)^2\d t.
\]
If $\sigma_0\in\calS_0^1$, then $F^\infty>0$ almost surely.
Without a sign condition, $F^\infty$ may vanish although $\sigma_0\not\equiv0$.
For instance, if $b\equiv0$, $\sigma$ is constant, $\sigma_0(t,x,\mu)=\lambda\,x$ with $0<\lambda\leq L$ and $\mu_0$ is centered, then $m_t=\int_\R x\,\mu_t(\mathrm{d}x)$ solves $\d m_t=\lambda\,m_t\,\d B^0_t$ with $m_0=0$, so that $F^\infty=0$.
Such alternatives are not covered by Theorem~\ref{thm:test_level_alpha}--\textit{(ii)}.
Similarly, $\gamma(\rho)$ in Theorem~\ref{thm:test_local_alternative} vanishes when $\int_\R\rho(t,x,\nu_t)\,\nu_t(\mathrm{d}x)=0$ for almost every $t$.
\end{remark}

\begin{remark}[The case of a fixed number of particles]\label{rem:fixed_N}
For every fixed $N\geq 2$, the test has asymptotic level $\alpha$ as $n\rightarrow \infty$, uniformly over the nuisance class, and consistency against fixed alternatives follows from Theorem \ref{thm:test_level_alpha}-(ii).
In this regime the detection scale is $n^{-1/4}$, of which $\kappa_{N,n}$ is the counterpart when $N\to\infty$.
The extra factor $N^{-1/2}$ comes from the averaging over the $N(N-1)$ pairs of particles.
We do not include the proofs for fixed $N$, which follow the scheme of the joint regime with the following changes.
The drift remainder of Lemma~\ref{lem:drift_remainder} is of order $n^{-1}$, hence negligible with respect to the fluctuations of $F^{N,n}$, of order $n^{-1/2}$, without any condition on $n$.
The random variance $V^N$ does not concentrate around $\bar{V}^N$, so that Lemma~\ref{lem:relative_consistency}--\textit{(i)} has no direct counterpart and the conditional variance of the martingale array has a random limit.
Proposition~\ref{prop:clt_joint} is therefore replaced by a version of the stable central limit theorem of \cite[Theorem~5.4.2]{discretization-processes} that is uniform over the nuisance class, and the studentisation by $V^{N,n}$ yields a standard Gaussian limit independent of the trajectories.
Along the local alternatives $\sigma_{0,n}=\rho \kappa_{N, n}$, $S^{N,n}$ converges in law to a random signal-to-noise ratio, computed along the system without common noise, and the comparison with the flow $(\nu_t)_{t\in[0,1]}$ is not needed.
For constant $\sigma$ and $\rho$, this ratio is deterministic and is given by
\[
\gamma_N(\rho)=\sqrt{\frac{N-1}{N}}\,\gamma(\rho).
\]
Thus, for fixed $N$ and $\rho\neq0$, the limiting power of our test is below the upper bound obtained in Lemma~\ref{lem:power_envelope_gaussian} below.
This does not mean that a better test exists for fixed $N$: since $\sigma$ is unknown, the sharp bound is $\Phi(\gamma_N(\rho)-q_{1-\alpha})$ when $\sigma^2<L^2$, and the test attains it.
The main difference between the two regimes is thus that, in general, $V^N$ remains random in the limit, so that the signal-to-noise ratio is random and the limiting power is an expectation over the trajectories.
When $N\to\infty$, it becomes the deterministic quantity $\gamma(\rho)$, computed along the flow $(\nu_t)_{t\in[0,1]}$.
\end{remark}

\begin{remark}\label{rem:differenced}
By Remark~\ref{rem:sharpness_N}, the condition $N=o(n^{1/2})$ comes from a bias due to the drift, whose ratio to the fluctuations of the statistic is of order $N/\sqrt n$.
We expect that this condition can be weakened by replacing each increment $\Delta^n_m X^i$ by the difference $\Delta^n_m X^i-\Delta^n_{m+1}X^i$ of two consecutive increments in the definition of $F^{N,n}$.
This difference removes the drift at first order, so that the drift remainder of Lemma~\ref{lem:drift_remainder} is no longer the binding constraint, while the other steps of the proofs still require $N=o(n)$.
The common-noise signal is preserved up to a constant factor, but consecutive terms become dependent, so that the central limit theorem and the variance estimator $V^{N,n}$ have to be adapted.
For constant coefficients, a direct computation suggests a signal-to-noise ratio of $2\gamma(\rho)/\sqrt6\approx0.82\,\gamma(\rho)$, so that this variant would not attain the power envelope of Theorem~\ref{thm:test_local_alternative}--\textit{(ii)}.
\end{remark}

\section{Numerical experiments and an application to financial data}

Section \ref{sec:illustrative} illustrates how the test can detect common noise that is barely visible in the particle
trajectories. In Section \ref{sec:simulated}, we show that, for a fixed number of time steps, the test can detect weaker
common noise as the number of particles increases. In Section \ref{sec:financial}, we apply the test to a panel of
S\&P 500 constituents. The statistic exceeds the nominal critical value in every sector, and the rejection
rate over short time windows increases with the number of assets.
Further checks on simulated data are gathered in Appendix~\ref{sec:appendix_clt}, and diagnostics on the financial data in Appendices~\ref{sec:appendix_diffusivity} and~\ref{sec:appendix_residuals}.
The code is available at \url{https://github.com/theophile-legall/common-noise-test}.

\subsection{An illustrative example}\label{sec:illustrative}

We first compare two systems that differ only by the presence of a common noise.
We simulate the following system of active rotators \cite{shinomoto1986phase}, also studied with a common noise in \cite{dolmatova2017synchronization},
\begin{equation}\label{eq:rotators_sim}
\d X^i_t = \Big(-\sin X^i_t + \int_\R \sin\big(y-X^i_t\big)\,\mu^N_t(\mathrm{d}y)\Big)\d t + \d B^i_t + \sigma_0\d B^0_t, \qquad i = 1, \ldots, N,
\end{equation}
on $[0,1]$ with constant $\sigma_0\geq0$, and $X^i_0=0$ for all $i$.
Each particle is attracted by the minima of the periodic potential $-\cos x$ and tends to align with the other particles.
We simulate $N=100$ particles using the Euler scheme on an observation grid with $n=90000$ equal time steps.
The system is simulated once with $\sigma_0=0$ and once with $\sigma_0=0.05$, with the same idiosyncratic Brownian motions.
The common-noise coefficient is thus $5\%$ of the idiosyncratic one.
With $N=100$ and $n=90000$, the detection scale is $\kappa_{N,n}=N^{-1/2}n^{-1/4}\approx5.8\times10^{-3}$, so that $\sigma_0=0.05$ corresponds to $\rho\approx8.7$ in the local alternatives $\sigma_{0,n}=\rho\,\kappa_{N,n}$ of Theorem~\ref{thm:test_local_alternative}.
By Theorem~\ref{thm:test_local_alternative}--\textit{(i)}, the asymptotic power of the test equals $0.95$ for a common-noise coefficient of about $0.0125$, about four times smaller than $\sigma_0=0.05$.
In $1000$ replications, the rejection rate is $0.66$ for $\sigma_0=0.01$ and $1$ for $\sigma_0=0.015$, in line with this prediction.

\begin{figure}[h]
    \centering
    \includegraphics[width=0.7\textwidth]{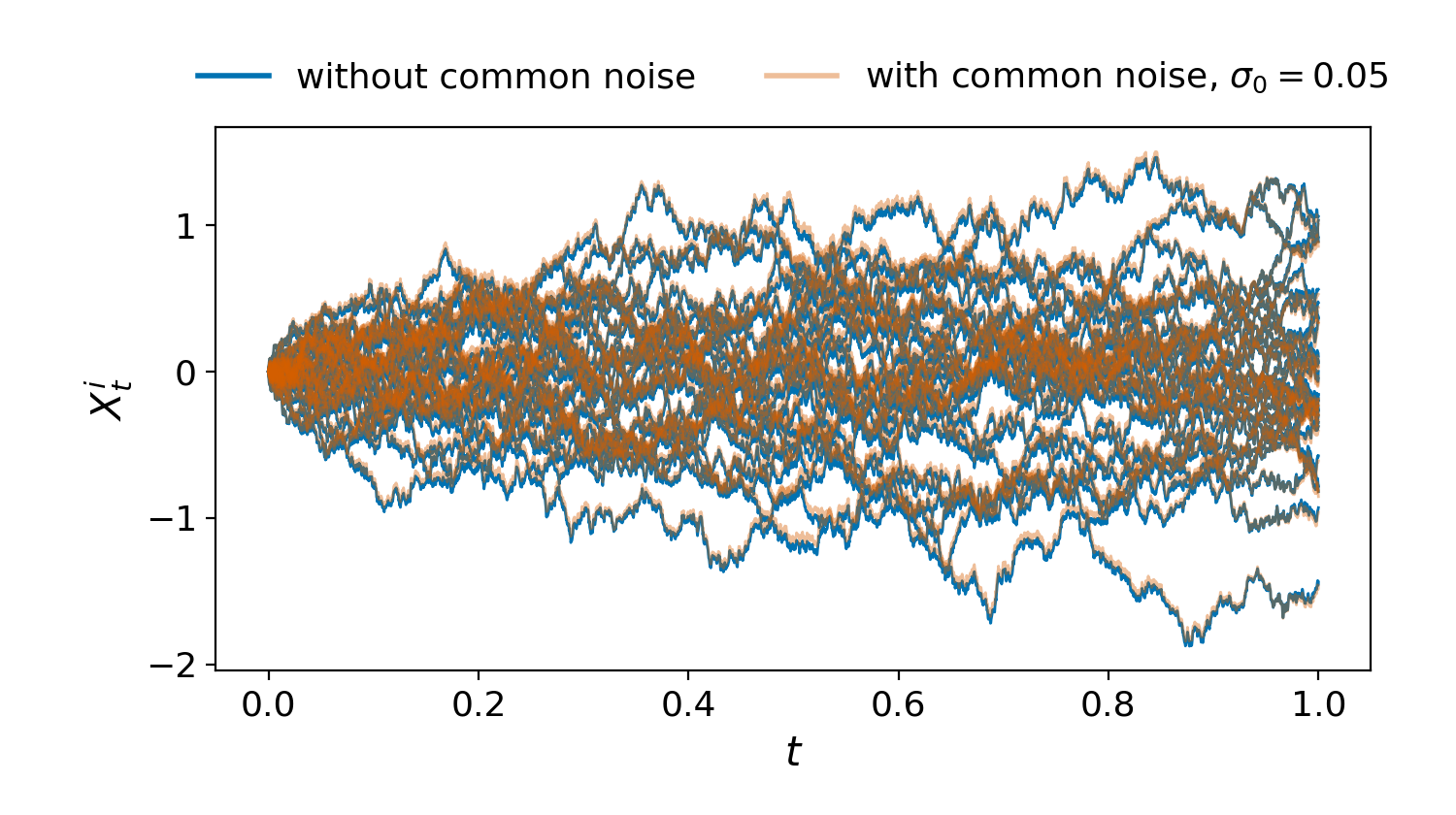}
    \caption{The test detects common noise even when the paths nearly coincide. 
Thirty of the $N=100$ particles of~\eqref{eq:rotators_sim}, without common noise (blue) and with $\sigma_0=0.05$ (orange, drawn on top with transparency), with the same idiosyncratic noises and $n=90000$.
The test gives $U^{N,n}=0.6$ without common noise and $U^{N,n}=42.3$ with common noise. For $\alpha=0.05$, the critical value is 
$q_{1-\alpha}\approx 1.645$.}
    \label{fig:visual}
\end{figure}

Figure~\ref{fig:visual} shows thirty of the hundred particles of each system.
The two systems remain close, and the common noise is hardly apparent on the trajectories.
The test, however, clearly separates them, with $U^{N,n}=0.6$ without common noise and $U^{N,n}=42.3$ with common noise, to be compared with $q_{1-\alpha}\approx1.645$ for $\alpha=0.05$.

\subsection{Empirical level and power of the test}\label{sec:simulated}

We now study how the number of particles aﬀects
the empirical level and power of the test. We consider the following linear particle system
\begin{equation}\label{eq:MKV_sim}
\d X^i_t = b(t, X^i_t, \mu^N_t)\d t + \sigma\, \d B^i_t + \sigma_0\d B^0_t, \qquad i = 1, \ldots, N,
\end{equation}
on $[0,1]$ with $b(t,x, \mu) = \beta-\left(x - \int y\, \mu(\mathrm{d}y)\right)$, $\beta=1/2$, $\sigma=1$, constant $\sigma_0 \geq 0$, and $X^i_0=0$.
The null hypothesis corresponds to $\sigma_0 = 0$.
The model is linear, so the system can be simulated exactly at the observation times, see~\cite{legall2024particle} for the simulation of particle systems of this type.
We fix $n=90000$ observations and let the number of particles vary from $N=2$ to $N=300$, with $2000$ replications for each value of $N$.
The \emph{empirical level} is the rejection rate of the test under $H_0$, that is, the proportion of replications with $\sigma_0=0$ in which the test rejects.
It estimates the actual level of the test, to be compared with the nominal level $\alpha$.
The drift of~\eqref{eq:MKV_sim} has a non-zero empirical mean, which shifts the statistic upwards when $N/\sqrt n$ is not small (Remark~\ref{rem:sharpness_N}).
For $N\leq100$, that is, $N/\sqrt n\leq1/3$, the empirical level lies between $0.047$ and $0.057$ for $\alpha=0.05$, close to the approximate level given by the constant-drift approximation of Remark~\ref{rem:sharpness_N}, at most $0.056$.
For $N=300$, $N/\sqrt n=1$ is not small, and this approximation gives a level of about $0.07$.
A separate run of $20000$ replications under $H_0$ gives an empirical level of $0.072$, with a Monte Carlo standard deviation of about $0.002$.

To summarise the power of the test by a single number, we use the \emph{detection threshold}, that is, the smallest value of $\sigma_0^2$ for which the power is at least $1/2$.
The lower the threshold, the weaker the common noise that the test can detect.
The probability $1/2$ is a convention, and another power level only changes the constants below, not the rates.

\begin{figure}[h]
    \centering
    \includegraphics[width=0.8\textwidth]{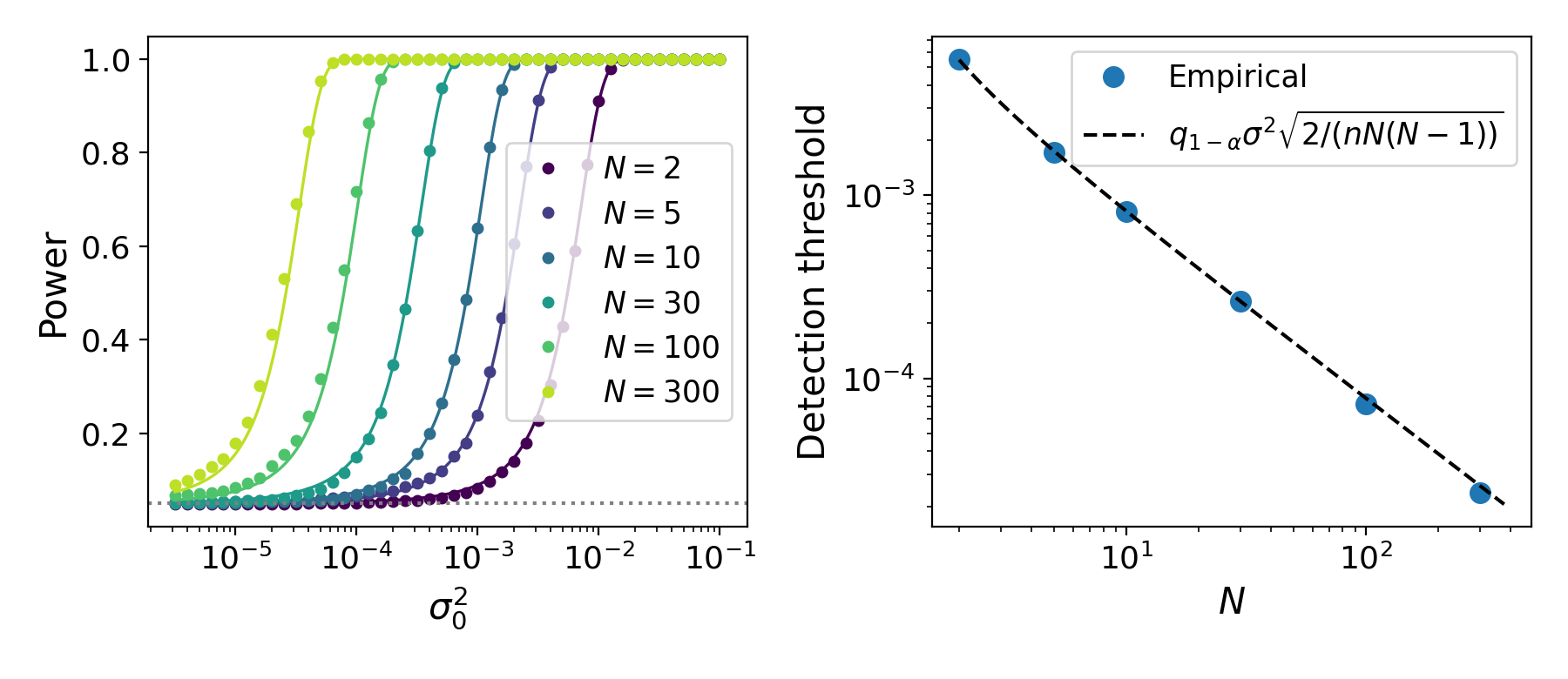}
    \caption{More particles allow the test to detect a weaker common noise.
Left: power as a function of $\sigma_0^2$ for $N$ from $2$ to $300$, with the Gaussian approximation $\Phi(S^{N,n}-q_{1-\alpha})$ of the power deduced from~\eqref{eq:typeII-formula} (solid lines).
Right: detection threshold as a function of $N$ on a log-log scale, with the prediction~\eqref{eq:threshold_closed_form} (dashed).
Model~\eqref{eq:MKV_sim}, $n=90000$, $2000$ replications, $\alpha=0.05$.}
    \label{fig:power_vs_N}
\end{figure}

Figure~\ref{fig:power_vs_N} shows the result.
With $N=2$ particles, the estimated detection threshold equals $5.55\times10^{-3}$.
With $N=300$ particles and the same $n$, it equals $2.37\times10^{-5}$.
In other words, the test detects with $300$ particles a common noise whose variance is about $230$ times smaller than with $2$ particles.
This decrease approximately follows the prediction~\eqref{eq:threshold_closed_form}, derived in Appendix~\ref{sec:appendix_clt}, according to which the threshold is proportional to $1/\sqrt{n\,N(N-1)}$.
It reflects the factor $N^{-1/2}$ in the detection scale $\kappa_{N,n}=N^{-1/2}n^{-1/4}$ of Theorem~\ref{thm:test_local_alternative}, which comes from the averaging over the $N(N-1)$ pairs of particles, see Remark~\ref{rem:fixed_N}.

\subsection{Application to S\&P~500 data}\label{sec:financial}
We use the daily closing prices of the current S\&P~500 constituents from January~2019 to December~2025.
After removing the assets listed after January~2019 or with more than $1\%$ of their observations missing, we obtain a panel of $N=477$ assets and $n=1758$ daily increments.
Each process $X^i$ is the log-price of asset $i$.
Since the panel is built from the current constituents, it is subject to a survivor bias.

The results below are descriptive and are not covered by the theoretical guarantees.
First, the full panel, with $N/\sqrt n\approx11.4$, is far from the joint regime~\eqref{eq:joint_regime}, and in any case this regime is an asymptotic condition.
By Remark~\ref{rem:sharpness_N}, a non-zero average drift can shift the statistic upwards.
Subtracting from each increment the average increment of the same asset changes $U^{N,n}$ by less than $0.03$, for the full panel and for every sector, so a constant drift does not explain these values.
Second, daily returns appear
to contain both idiosyncratic and common jumps, which our continuous model~\eqref{eq:particle_system} does not cover.
Filtering out potential jumps increases $U^{N,n}$ on the full panel, suggesting that they do not drive the rejection there (Appendix~\ref{sec:appendix_diffusivity}, Table~\ref{tab:jumps}).

\subsubsection*{Full panel and sectors.}
\begin{figure}[h]
    \centering
    \includegraphics[width=0.75\textwidth]{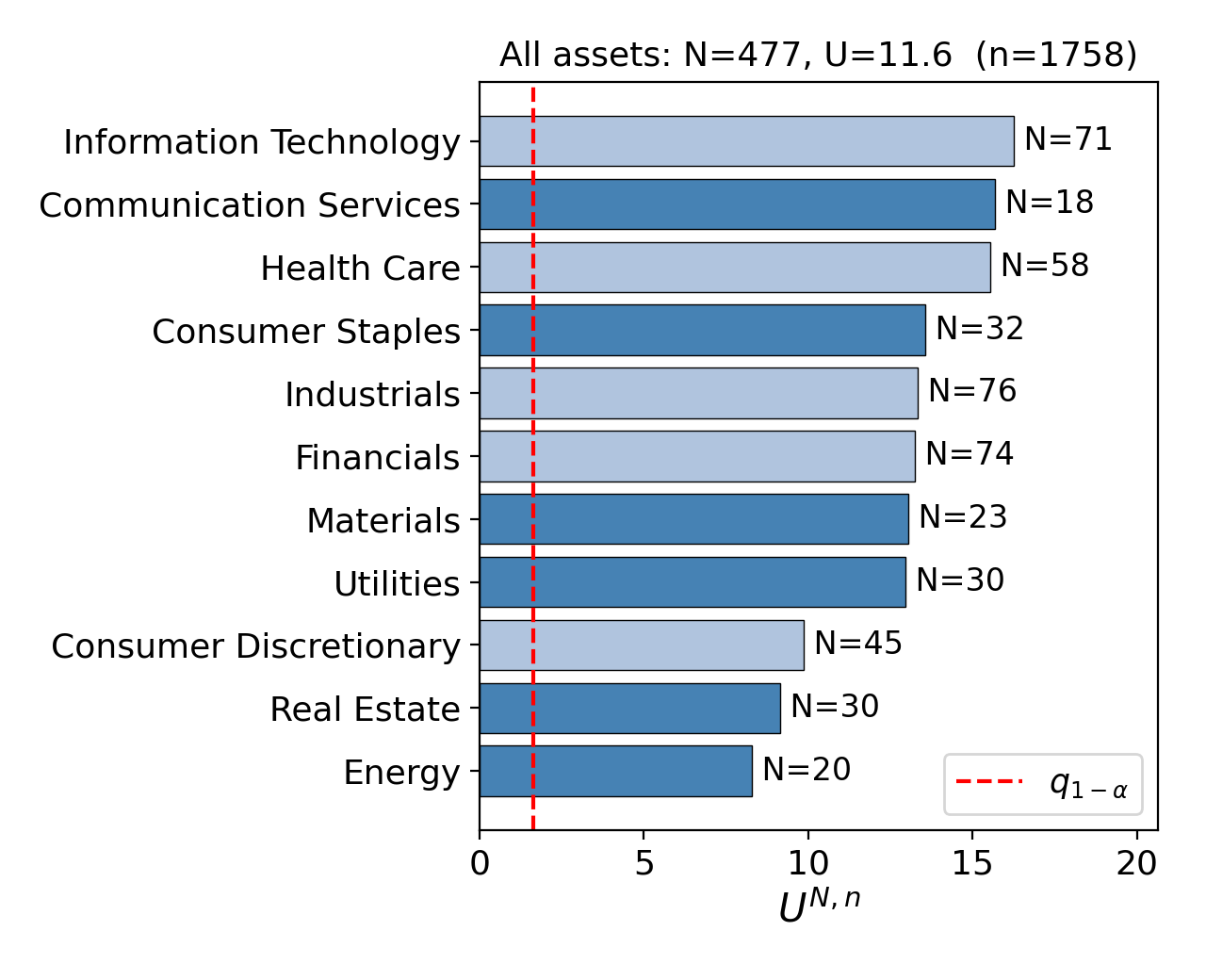}
    \caption{The test rejects the absence of common noise in every GICS sector.
$U^{N,n}$ per sector over 2019--2025 ($n=1758$), dark bars for $N\leq\sqrt n$ and light bars for $N>\sqrt n$.
Dashed red line: critical value $q_{1-\alpha}$ ($\alpha=0.05$).}
    \label{fig:sector}
\end{figure}

On the full panel, $U^{N,n}=11.6$, far above the critical value $q_{1-\alpha}\approx1.64$ for $\alpha=0.05$.
We then apply the test separately within each sector of the Global Industry Classification Standard (GICS).
The test rejects the absence of common noise in every sector, with $U^{N,n}$ between $8.3$ (Energy, $N=20$) and $16.3$ (Information Technology, $N=71$), see Figure~\ref{fig:sector}.
The results suggest a common component not only for the market as a whole, but also within economically homogeneous groups.

\subsubsection*{Number of assets and length of the observation window.}
\begin{figure}[h]
    \centering
    \includegraphics[width=0.6\textwidth]{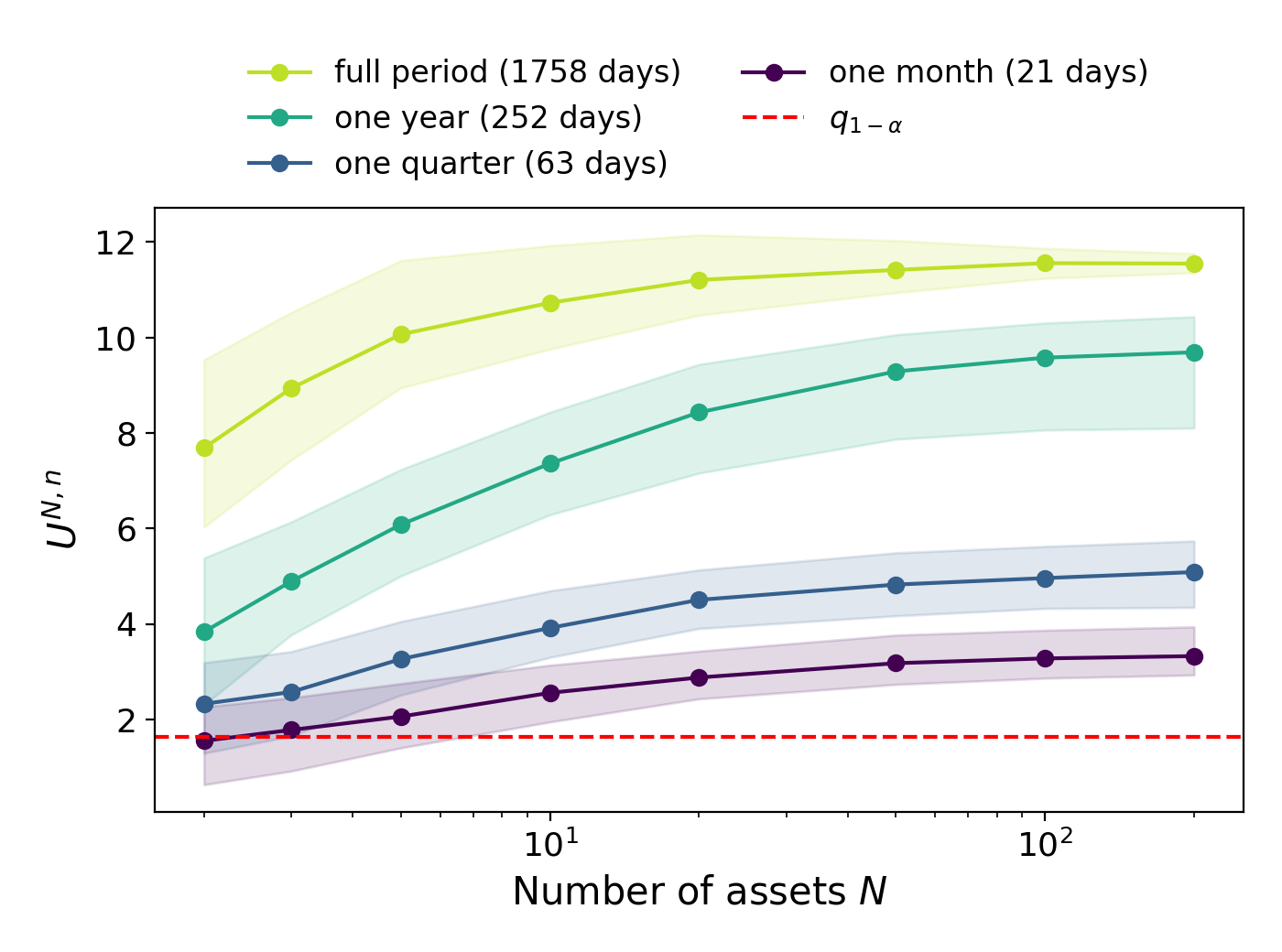}
    \caption{On short windows, more assets are needed to detect the common noise reliably.
Median of $U^{N,n}$ as a function of $N$, with an interquartile band, over non-overlapping windows of one month, one quarter or one year, and over the full period (about $600$ random subpanels per value of $N$ and per window length).
Dashed red line: critical value $q_{1-\alpha}$ ($\alpha=0.05$).}
    \label{fig:pval_N}
\end{figure}

Over the full period, the common component is strong enough to be detected with a few assets.
This is not always true on shorter windows, where the signal is weaker.
We split the period into non-overlapping windows of one month, one quarter or one year, and apply the test to random subpanels of $N$ assets within each window.
Figure~\ref{fig:pval_N} shows that the median of $U^{N,n}$ generally increases with $N$ for every window length.
On windows of one month, the test rejects for $47\%$ of the subpanels of $2$ assets, for $86\%$ of those of $10$ assets, and for more than $99\%$ of those of at least $50$ assets.
The same effect is more pronounced after we remove the market factor from the returns (Appendix~\ref{sec:appendix_residuals}).

\bigskip

\section{Proof of Theorem~\ref{thm:test_level_alpha}}\label{sec:proof_thm}

Throughout this section, $\theta=(b,\sigma,\sigma_0)$ denotes a generic element of $\Theta$, and the null hypothesis corresponds to $\theta\in\Theta^0$, that is, to $\sigma_0\equiv0$.
We fix a sequence of integers $(N_n)_{n\geq1}$ with $N_n\geq2$, $N_n\to\infty$ and $N_n=o(n^{1/2})$.
We write $N=N_n$, and all limits are taken as $n\to\infty$. 
The notation $C$ stands for a positive constant independent of $N$, $n$ and $\kappa$, and independent of the coefficients $\theta$ although it may depend on the class $\Theta$ through the uniform constants $(L,\underline\sigma)$ introduced in Section~\ref{sec:model_assumptions}. 
The value of $C$ may change from line to line.

For the proofs, we decompose the statistic on the event $\{V^{N,n}>0\}$ as $U^{N,n} = M^{N,n} + S^{N,n}$, where
\begin{equation}\label{eq:def_MNn_SNn}
M^{N,n} \coloneqq \sqrt{\frac{n}{V^{N,n}}} \big(F^{N,n} - F^N\big), \quad S^{N,n} \coloneqq \sqrt{\frac{n}{V^{N,n}}}\, F^N.
\end{equation}
On the complementary event, we adopt the convention
\begin{equation}\label{eq:convention_UNn}
U^{N,n} = M^{N,n} = S^{N,n} = 0 \quad \text{on } \{V^{N,n} \leq 0\}.
\end{equation}
With the convention \eqref{eq:convention_UNn}, $U^{N,n}$, $M^{N,n}$ and $S^{N,n}$ are real random variables defined on the whole space $\calC^N$, and the identity $U^{N,n} = M^{N,n} + S^{N,n}$ holds everywhere.
The statistic $U^{N,n}$ is $\calF^{\,n}_n$-measurable, since $F^{N,n}$ and $V^{N,n}$ are functions of the observations.
In contrast, $M^{N,n}$ and $S^{N,n}$ involve $F^N$ and are not observable.
The value $0$ plays no role in the sequel.
Indeed, the test \eqref{eq:test} does not use the value of $U^{N,n}$ on $\{V^{N,n}\leq 0\}$, and this event has a vanishing probability, uniformly over $\Theta(\kappa_{N,n})$, by Lemma~\ref{lem:relative_consistency}--\textit{(iii)}.

The section is organised as follows.
We first collect the asymptotic properties of the two building blocks of the statistic, namely the normaliser $V^{N,n}$ and the centered statistic $F^{N,n}-F^N$. 
The key ingredient is the central limit theorem of Proposition~\ref{prop:clt_joint}, which describes the fluctuations of $F^{N,n}$ around $F^N$ in the joint regime, after studentisation by the observable $V^{N,n}$.
Its limit is Gaussian and free of any unknown quantity, which is what makes the rejection region $\{U^{N,n}>q_{1-\alpha} \}$ explicit. 

The two parts of Theorem~\ref{thm:test_level_alpha} then follow from the behaviour of the signal $F^N$ under each hypothesis. 
Under $H_0$, the off-diagonal covariations vanish, since the Brownian motions $B^1,\dots,B^N$ are independent and $\langle X^i,X^j\rangle$ involves only the common-noise coefficient, see \eqref{eq:cross_covariation} and \eqref{eq:def_F_N}. 
Hence, $F^N=0$ and the statistic $U^{N,n}$ coincides with the centered statistic $M^{N,n}$ of Proposition~\ref{prop:clt_joint}, whose limit is standard Gaussian. 
The only discrepancy between the test and the rejection region $\{M^{N,n}>q_{1-\alpha}\}$ comes from the event $\{V^{N,n}\leq0\}$, on which the test rejects by construction. 
This event has a vanishing probability by Lemma~\ref{lem:relative_consistency}--\textit{(iii)}, so that the asymptotic level of the test is $\alpha$.
Under a fixed alternative $\sigma_0\in \calS_0^1$, the signal is bounded away from $0$, whereas the estimation error $F^{N,n}-F^N$ is of order $n^{-1/2}$ by Lemma~\ref{lem:cons_est_quad_var}. 
The rejection probability therefore tends to one.

\subsection{Some preliminary results}

The key result for the proof of Theorem~\ref{thm:test_level_alpha}--\textit{(i)} is the following central limit theorem which covers both the null hypothesis and the local alternatives of Theorem~\ref{thm:test_local_alternative}.
The proofs below also use the moment estimates of Lemmas~\ref{lem:moments_uniforme} and~\ref{lem:moment_bounds} and the bounds of Lemma~\ref{lem:v_two_sided}, which are stated in Section~\ref{sec:proofs}.

\begin{proposition}\label{prop:clt_joint}
Let Assumptions~\ref{ass:initial_condition}, \ref{ass:drift}, \ref{ass:sigma} and~\ref{ass:sigma_0} hold. 
Let $(N_n)_{n\geq1}$ be a sequence of integers such that $N_n\geq2$, $N_n\to\infty$ and $N_n=o(n^{1/2})$.
We write $N=N_n$. 
Then
\begin{equation}\label{eq:conv_cdf_clt}
\lim_{n\to\infty} \ \sup_{\theta\in \Theta(\kappa_{N,n})} \ \sup_{x\in \R} \ \Big| \PP^N_\theta \big(M^{N,n} \leq x\big) - \Phi(x)\Big| = 0,
\end{equation}
where $\Phi$ denotes the cumulative distribution function of the standard normal distribution.
\end{proposition}
Its proof is postponed to Section~\ref{sec:proof_clt}.

The two lemmas below control the discretization error of $F^{N,n}$ and the normalisation of the statistic. 
Since $\bar{V}^N =\EP[V^N] \asymp N^{-2}$ tends to $0$ in the joint regime, the relevant notion of accuracy for the normaliser is not the absolute error but the error relative to $\bar{V}^N$, and this is the form in which the estimates of Lemma~\ref{lem:relative_consistency} are stated.

Lemma~\ref{lem:relative_consistency}--\textit{(i)} compares the random variance $V^N$ with its deterministic counterpart $\bar{V}^N$.
It is the step that identifies the limit $1$ in the conditional variance condition \eqref{eq:N_condition} of the proof of Proposition~\ref{prop:clt_joint}.
It is also where the propagation of chaos enters.
Since the common noise has amplitude at most $\kappa_{N,n}$, the particle system is close to independent copies of the McKean-Vlasov dynamics \eqref{eq:MKV_no_CN} without common noise, so that the empirical averages defining $V^N$ concentrate around deterministic quantities.
Lemma~\ref{lem:cons_est_quad_var} quantifies the discretization error of $F^{N,n}$ at the rate $n^{-1/2}$, with a constant independent of $N$ and uniform over $\Theta$.
It is the only estimate of this kind needed under a fixed alternative, where the signal $F^N$ is bounded away from $0$ and no sharp control of the variance is required. 
Lemma~\ref{lem:relative_consistency}--\textit{(ii)} compares the observable estimator $V^{N,n}$ with $V^N$ at the scale $\bar{V}^N$.
Its proof expresses $V^{N,n}$ through the martingale difference array of Section~\ref{sec:proof_clt} and relies on Lemmas~\ref{lem:cond_variance} and~\ref{lem:lyapunov}.
The rate $(N/n)^{1/2}$ is not claimed to be optimal, but it tends to $0$ as soon as $N=o(n)$.
This is what makes the studentisation by the observable $V^{N,n}$ legitimate at the scale $\bar{V}^N$, and it is used in the last step of the proof of Proposition~\ref{prop:clt_joint}.

\begin{lemma}\label{lem:cons_est_quad_var}
Under Assumptions~\ref{ass:initial_condition},~\ref{ass:drift},~\ref{ass:sigma} and~\ref{ass:sigma_0}, there exists a constant $C$, independent of $N$ and $n$, such that for all $N\geq2$ and $n\geq1$, with $\theta=(b, \sigma, \sigma_0)$,
\[
\sup_{\theta\in \Theta} \, \EP\left[\left|F^{N,n} - F^N\right|^2\right]^{\frac{1}{2}}  \leq C\, n^{-1/2}.
\]
\end{lemma}

\begin{lemma}\label{lem:relative_consistency}
Let Assumptions~\ref{ass:initial_condition},~\ref{ass:drift},~\ref{ass:sigma} and~\ref{ass:sigma_0} hold. 
Let $(N_n)_{n\geq1}$ be a sequence of integers with $N_n\geq2$, $N_n\to\infty$ and $N_n=o(n)$, and write $N=N_n$. 
Below, the probabilities and norms are taken under $\PP^N_\theta$, and $\bar{V}^N=\EP[V^N]$.
\begin{enumerate}
\item[\textit{(i)}] $\displaystyle\lim_{n\to\infty}\, \sup_{\theta\in\Theta(\kappa_{N,n})}\, \Big\|\frac{V^N}{\bar{V}^N}-1\Big\|_{L^1}=0$.
\item[\textit{(ii)}] There exists a constant $C$ independent of the coefficients and $(N,n)$, such that, for every $n\geq1$ such that $N_n\leq n$,
\[
\sup_{\theta \in \Theta(\kappa_{N,n})}\, \Big\|\frac{V^{N,n}-V^N}{\bar{V}^N}\Big\|_{L^1}\leq C\,\sqrt{\frac{N}{n}}.
\]
\item[\textit{(iii)}] One has
\[
\lim_{n\to\infty}\, \sup_{\theta \in \Theta(\kappa_{N,n})}\, \Big\|\frac{V^{N,n}}{\bar{V}^N}-1\Big\|_{L^1} = 0,
\]
and moreover, $\displaystyle\lim_{n\to\infty}\, \sup_{\theta \in \Theta(\kappa_{N,n})}\, \PP^N_\theta\big(V^{N,n}\leq0\big) = 0$.
\item[\textit{(iv)}] For every $\varepsilon>0$,
\[
\lim_{n\to\infty}\, \sup_{\theta \in \Theta(\kappa_{N,n})}\, \PP^N_\theta\Big(V^{N,n}>0,\,\Big|\frac{V^N}{V^{N,n}}-1\Big|>\varepsilon\Big) = 0.
\]
\end{enumerate}
\end{lemma}

\subsection{Proof of Theorem~\ref{thm:test_level_alpha}--\textit{(i)}}

\begin{proof}[Proof of Theorem~\ref{thm:test_level_alpha}--\textit{(i)}]

\textit{Step 1.} 
Under the null hypothesis, $\sigma_0\equiv0$, so that the integrand in \eqref{eq:def_F_N} vanishes identically and $F^N=0$ on the whole space. 
By \eqref{eq:def_MNn_SNn}, $S^{N,n}=0$ and $U^{N,n}=M^{N,n}$ on $\{V^{N,n}>0\}$, while $U^{N,n}=M^{N,n}=0$ on $\{V^{N,n}\leq0\}$ by \eqref{eq:convention_UNn}. 
Hence, $U^{N,n}=M^{N,n}$ on the whole space. 
Moreover, the null coefficient belongs to $\calS_0$, and since $\kappa_{N,n}\leq1$, \eqref{eq:def_S0_kappa} gives $0=\kappa_{N,n}\cdot0\in\calS_0(\kappa_{N,n})$ for every $n\geq1$. 
Hence $\Theta^0\subset\Theta(\kappa_{N,n})$, so that the supremum over $\Theta^0$ is bounded by the supremum over $\Theta(\kappa_{N,n})$ in \eqref{eq:conv_cdf_clt}, and Proposition~\ref{prop:clt_joint} yields
\begin{equation}\label{eq:clt_null}
\lim_{n\to\infty}\, \sup_{\theta\in\Theta^0}\, \sup_{x\in\R}\, \big|\PP^N_\theta\big(M^{N,n}\leq x\big) - \Phi(x)\big|=0.
\end{equation}

\smallskip

\textit{Step 2.} 
Since $U^{N,n}=M^{N,n}$ on the whole space, the definition \eqref{eq:test} of the test gives $\phi^{N,n}=\bm 1_{\{V^{N,n}\leq0\}} + \bm 1_{\{V^{N,n}>0\}}\bm 1_{\{M^{N,n}>q_{1-\alpha}\}}$.
Splitting $\bm 1_{\{M^{N,n}>q_{1-\alpha}\}}$ along the same partition, we obtain the pointwise identity
\[
\phi^{N,n}-\bm 1_{\{M^{N,n} > q_{1-\alpha}\}} = \bm 1_{\{V^{N,n} \leq 0,\ M^{N,n} \leq q_{1-\alpha}\}},
\]
and taking expectations yields, for every $\theta\in\Theta^0$,
\begin{equation}\label{eq:level_reduction}
0\leq\PP^N_\theta\big(\phi^{N,n}=1\big) - \PP^N_\theta\big(M^{N,n}>q_{1-\alpha}\big)\leq\PP^N_\theta\big(V^{N,n}\leq0\big).
\end{equation}
Since $N=o(n^{1/2})$ and the null coefficient belongs to $\calS_0(\kappa_{N,n})$, Lemma~\ref{lem:relative_consistency}--\textit{(iii)} gives
\begin{equation}\label{eq:unif_V_neg}
\sup_{\theta\in\Theta^0}\PP^N_\theta\big(V^{N,n}\leq0\big) \xrightarrow[n\to\infty]{} 0.
\end{equation}
\smallskip

\textit{Step 3.} 
By definition of $q_{1-\alpha}$, we have, for every $\theta\in\Theta^0$,
\[
\big|\PP^N_\theta \big(M^{N,n}>q_{1-\alpha} \big) - \alpha\big| = \big|\PP^N_\theta \big(M^{N,n}\leq q_{1-\alpha} \big) - \Phi(q_{1-\alpha})\big|.
\]
Taking $x=q_{1-\alpha}$ in \eqref{eq:clt_null}, we get
\begin{equation}\label{eq:conv_proba_MNn}
\sup_{\theta\in\Theta^0} \big|\PP^N_\theta \big(M^{N,n}>q_{1-\alpha} \big) - \alpha\big| \xrightarrow[n\to\infty]{} 0.
\end{equation}
Taking the supremum over $\theta\in\Theta^0$ in \eqref{eq:level_reduction}, and using~\eqref{eq:unif_V_neg}, \eqref{eq:conv_proba_MNn} and the triangle inequality, we obtain
\[
\sup_{\theta\in\Theta^0} \big|\PP^N_\theta \big(\phi^{N,n}=1\big) - \alpha\big| \leq \sup_{\theta\in\Theta^0}\PP^N_\theta\big(V^{N,n}\leq0\big) + \sup_{\theta\in\Theta^0} \big|\PP^N_\theta \big(M^{N,n}>q_{1-\alpha} \big) - \alpha\big| \xrightarrow[n\to\infty]{} 0,
\]
which is \eqref{eq:unif_level}.
\end{proof}
\smallskip

\subsection{Proof of Theorem~\ref{thm:test_level_alpha}--\textit{(ii)}}

We now establish consistency under the alternative hypothesis $\sigma_0 \in \calS_0^1$.

\begin{proof}[Proof of Theorem~\ref{thm:test_level_alpha}--\textit{(ii)}]
Fix $\sigma_0\in\calS_0^1$ and set $q_+\coloneqq\max(q_{1-\alpha},0)$.
Throughout the proof, $C$ denotes a constant independent of $N$, $n$ and $(b,\sigma)\in\calB\times\calS$.

\textit{Step 1.} Let $\delta,K>0$ and $n>q_+^2K\delta^{-2}$.
On the event $\{F^{N,n}>\delta\}\cap\{V^{N,n}\leq K\}$, either $V^{N,n}\leq0$ and $\phi^{N,n}=1$ by \eqref{eq:test}, or $0<V^{N,n}\leq K$ and $U^{N,n}\geq\delta\sqrt{n/K}>q_+\geq q_{1-\alpha}$, so that $\phi^{N,n}=1$ again.
Hence
\[
\{\phi^{N,n}=0\}\subset\{F^N\leq2\delta\}\cup\big\{|F^{N,n}-F^N|>\delta\big\}\cup\{V^{N,n}>K\}.
\]
By Markov's inequality and Lemma~\ref{lem:cons_est_quad_var}, whose constant is uniform over $\Theta$ and does not depend on $N$, the second event has a probability bounded by $C\,\delta^{-2}n^{-1}$. 
For the third event, we write $g_m \coloneqq \sum_{i\neq j}\Delta^n_mX^i\,\Delta^n_mX^j$, so that $V^{N,n} = n\,(N(N-1))^{-2}\sum_{m=1}^{n-1}g_m(g_m-g_{m+1})$ by \eqref{eq:def_Vn}.
The Young inequality gives
\[
\big|V^{N,n}\big|\leq\frac{2\,n}{N^2(N-1)^2}\sum_{m=1}^n g_m^2,
\]
and Lemma~\ref{lem:moment_bounds}--\textit{(ii)} with $q=2$ bounds the expectation of the right-hand side by a constant $C$.
Markov's inequality then bounds the probability of the third event by $C\,K^{-1}$.
We obtain
\begin{equation}\label{eq:thm_main_ii_prob_bound}
\PP^N_\theta\big(\phi^{N,n}=0\big) \leq \PP^N_\theta\big(F^N\leq2\delta\big) + C\big(\delta^{-2}\,n^{-1}+K^{-1}\big),
\end{equation}
where $\theta=(b,\sigma,\sigma_0) \in\Theta^1$ with $(b,\sigma)$ not fixed.
\smallskip

\textit{Step 2.}
It remains to show that the signal is bounded away from $0$ in probability, uniformly in $N$.
For $R>0$, the set $\mathcal M_R$ of measures $\mu\in\PPRR$ such that $\int_\R|x|^p\,\mu(\mathrm{d}x)\leq R^p$ is compact in $(\PDRR,\mathcal W_2)$, see \cite[Definition~6.8 and Theorem~6.9]{villani2009optimal}.
Since $\sigma_0\in\calS_0^1$ is continuous and positive, it is bounded from below on $[0,1]\times[-R,R]\times\mathcal M_R$ by some constant $c_R>0$, and we take $\delta=c_R^2/8$ in Step~1.
Let $A_R$ be the event on which
\[
\frac1N\sum_{i=1}^N\sup_{t\leq 1}|X^i_t|^p\leq \frac{R^p}{4}.
\]
On $A_R$, the empirical measures $\mu^N_t$ belong to $\mathcal M_R$ for every $t\in[0,1]$, and at least $3N/4$ particles stay in $[-R,R]$ over the whole interval $[0,1]$ (each particle leaving $[-R,R]$ contributes more than $R^p/N$ to the empirical mean defining $A_R$). 
For two distinct such particles $i$ and $j$, the integrand of $\langle X^i,X^j\rangle_1$ in \eqref{eq:cross_covariation} is bounded from below by $c_R^2$, while all the other terms of \eqref{eq:def_F_N} are nonnegative.
Since there are at least $3N(N-1)/8$ such ordered pairs, we get $F^N\geq 3\,c_R^2/8>2\delta$ on $A_R$.
Markov's inequality and Lemma~\ref{lem:moments_uniforme} at order $p$ then give
\[
\PP^N_\theta\big(F^N\leq2\delta\big)\leq\PP^N_\theta\big(A_R^c\big)\leq C\,R^{-p}.
\]

Gathering this bound and \eqref{eq:thm_main_ii_prob_bound}, we obtain, for every $n>q_+^2 K \delta^{-2}$,
\[
\PP^N_\theta\big(\phi^{N,n}=0\big) \leq C\big(R^{-p} + \delta^{-2}\,n^{-1} + K^{-1}\big),
\]
where $C$ depends neither on $N$, $n$, $R$, $K$ nor on $(b,\sigma)\in\calB\times\calS$.
Since $\delta$ only depends on $R$ and $\sigma_0$, letting $n\to\infty$, then $R,K\to\infty$, yields 
\[
\lim_{n\to\infty}\sup_{N\geq2}\sup_{(b,\sigma)\in\calB\times\calS} \PP^N_\theta(\phi^{N,n}=0) = 0,
\]
which concludes the proof of Theorem~\ref{thm:test_level_alpha}--\textit{(ii)} since $\sigma_0$ is fixed in $\calS_0^1$.
\end{proof}
\smallskip

\section{Proof of Theorem~\ref{thm:test_local_alternative}}\label{sec:proof_thm2}

For part~\textit{(i)}, we use the decomposition $U^{N,n} = M^{N,n} + S^{N,n}$ of \eqref{eq:def_MNn_SNn}.
Proposition~\ref{prop:clt_joint} gives the convergence of $M^{N,n}$ to a standard Gaussian law, uniformly over the local alternatives. 
We then show that the signal term $S^{N,n}$ converges in probability to the deterministic limit $\gamma(\rho)$, by comparing the particle system with the McKean-Vlasov dynamics without common noise. 
For part~\textit{(ii)}, we first remove the drift. 
Lemma~\ref{lem:euler_reduction} shows that the law of the observations with drift $b$ is close in total variation to the image, by an explicit measurable map, of the law of the observations without drift.
In the driftless model with constant coefficients, the increments are i.i.d. Gaussian vectors and the log-likelihood ratio of the local alternative with respect to the null is explicit.
Lemma~\ref{lem:LAN} shows that it converges in law to $\calN(-\gamma(\rho)^2/2,\gamma(\rho)^2)$.
Lemma~\ref{lem:power_envelope_gaussian} then combines contiguity with the Neyman--Pearson lemma to bound the asymptotic power of any test of asymptotic level $\alpha$ by $\Phi(\gamma(\rho)-q_{1-\alpha})$.

The relevant scaling of the common-noise amplitude is dictated by the signal-to-noise ratio of the statistic.
On the calibrated class $\calS_0(\kappa)$ defined in \eqref{eq:def_S0_kappa}, the off-diagonal covariations satisfy $c^{ij}_t = O(\kappa^2)$ for $i\neq j$, so that $F^N$ is at most of order $\kappa^2$, and of this order for $\sigma_0=\kappa\rho$ with a non-zero constant $\rho$, whereas, for $\kappa\leq\kappa_{N,n}$, Lemma~\ref{lem:v_two_sided} gives 
\[ \bar{V}^N=\EP[V^N]\asymp N^{-2}, \]
hence a stochastic fluctuation of $F^{N,n}-F^N$ of order $\sqrt{\bar{V}^N/n} \asymp N^{-1}n^{-1/2}$.
Equating the two orders yields $\kappa^2\asymp N^{-1}n^{-1/2}$, which identifies $\kappa_{N,n} = N^{-1/2} \, n^{-1/4}$ as in~\eqref{eq:joint_regime}.

Accordingly, for the result \textit{(i)} we work under the local alternatives, and hence on the calibrated class $\calS_0(\kappa)$ with $\kappa \leq \kappa_{N,n}$, so that Proposition~\ref{prop:clt_joint} and Lemma~\ref{lem:relative_consistency} apply. 
Note that \eqref{eq:joint_regime} extends the threshold $n^{-1/4}$ of the fixed-$N$ regime (see Remark~\ref{rem:fixed_N}), the extra factor $N^{-1/2}$ reflecting the averaging over the $N(N-1)$ pairs of particles.

The proofs compare $\bm X$ with two auxiliary systems which are not defined on the canonical space.
We fix a probability space $(\Omega,\mathcal A,\mathbf P)$ carrying $\bm X_0$ with law $\mu_0^{\otimes N}$ and an independent Brownian motion $\bm B=(B^1,...,B^N,B^0)$. 
On this space, $\bm X$ is the strong solution of \eqref{eq:particle_system} with the coefficients in force, $\bm Y=(Y^1,\dots,Y^N)$ is the strong solution of \eqref{eq:particle_system} with $\sigma_0\equiv0$, with empirical measure $\nu^N_t = N^{-1}\sum_{i=1}^N\delta_{Y^i_t}$, and $\bar Y=(\bar Y^1,\dots,\bar Y^N)$ is the solution of
\begin{equation}\label{eq:particle_system_no_CN}
\d \bar Y^i_t = b(t, \bar Y^i_t, \nu_t)\d t + \sigma(t, \bar Y^i_t, \nu_t)\d B^i_t, \qquad \bar Y^i_0=X^i_0, \qquad i= 1, \ldots,N,
\end{equation}
where $(\nu_t)_{t\in[0,1]}$ is the flow of \eqref{eq:MKV_no_CN}.
The three systems are driven by the same $(\bm X_0,\bm B)$, and the $\bar Y^i$ are independent copies of the solution of \eqref{eq:MKV_no_CN}.
The law of $\bm X$ under $\mathbf P$ is the law $\PP^N_\theta$ in force.
Hence the expectation and the norms of any functional of $\bm X$ alone are the same under $\mathbf P$ and under $\PP^N_\theta$.

\subsection{Proof of Theorem~\ref{thm:test_local_alternative}--\textit{(i)}}

\begin{proof}
Throughout the proof, $\rho\in\calS_0$ is fixed, $N=N_n$, and all limits are taken as $n\to\infty$. 
By \eqref{eq:def_S0_kappa}, $\sigma_{0,n} = \rho\,\kappa_{N,n} \in \calS_0(\kappa_{N,n})$ since $\kappa_{N,n}\leq 1$.
For $(b,\sigma)\in\calB\times\calS$, we write $\theta_n=(b,\sigma,\sigma_{0,n})\in\Theta(\kappa_{N,n})$ as in Theorem~\ref{thm:test_local_alternative}, so that Proposition~\ref{prop:clt_joint} and Lemma~\ref{lem:relative_consistency} apply under $\PP^N_{\theta_n}$. 
Unless stated otherwise, probabilities, expectations and norms are taken under this measure, and $(\nu_t)_{t\in[0,1]}$ and $\gamma(\rho)$ are associated with $(b,\sigma)$. 
The letter $C$ denotes a positive constant depending only on $L$, $\underline\sigma$, and $\mu_0$.
The value of $C$ may change from line to line but is independent of $n$, $N$ and $(b,\sigma)$.

The moment bounds of Lemma~\ref{lem:moments_uniforme} hold for $\bar Y^1$ with the same proof.
Hence the linear growth of $\rho$ and the Jensen inequality bound the numerator of $\gamma(\rho)$ by a constant $K$ depending only on $L$ and $\mu_0$.
Since $\sigma^2\geq\underline\sigma^2$, the square of the denominator of $\gamma(\rho)$ is bounded from below by $2\,\underline\sigma^4$.
In particular, $\gamma(\rho)$ is a well-defined real number, bounded by $C$.\smallskip

\textit{Step 1.}
By \eqref{eq:def_MNn_SNn}, \eqref{eq:convention_UNn} and \eqref{eq:test}, we have $\{\phi^{N,n}=0\} = \{V^{N,n}>0,\ M^{N,n} + S^{N,n} \leq q_{1-\alpha}\}$. 
Fix $\varepsilon\in(0,1]$. 
On $\{\phi^{N,n} = 0\} \cap \{|S^{N,n}-\gamma(\rho)| \leq \varepsilon\}$, we have $M^{N,n} \leq q_{1-\alpha} - \gamma(\rho) + \varepsilon$. 
Conversely, on $\{V^{N,n}>0\} \cap\{|S^{N,n} - \gamma(\rho)| \leq \varepsilon\}$, the inequality $M^{N,n}\leq q_{1-\alpha}-\gamma(\rho) - \varepsilon$ implies $M^{N,n} + S^{N,n} \leq q_{1-\alpha}$, hence $\phi^{N,n}=0$.
Therefore,
\begin{equation*}
\begin{aligned}
\PP^N_{\theta_n} \big(M^{N,n}\leq q_{1-\alpha}-\gamma(\rho) - \varepsilon\big)-r^n(\varepsilon) \leq \PP^N_{\theta_n} \big(\phi^{N,n}=0\big) \leq \PP^N_{\theta_n} \big(M^{N,n}\leq q_{1-\alpha}-\gamma(\rho) + \varepsilon\big)+r^n(\varepsilon),
\end{aligned}
\end{equation*}
where $r^n(\varepsilon) = \PP^N_{\theta_n} \big(V^{N,n}\leq0\big) + \PP^N_{\theta_n} \big(V^{N,n}>0,\,|S^{N,n}-\gamma(\rho)|>\varepsilon\big)$.
The type-II error is therefore squeezed between the two values of the distribution function of $M^{N,n}$ at these points, up to the probability of the complement of this event. 
Comparing this distribution function with $\Phi$, which is $(2\pi)^{-1/2}$-Lipschitz, we obtain
\begin{equation}\label{eq:typeII_reduction}
\Big|\PP^N_{\theta_n} \big(\phi^{N,n}=0\big) - \Phi\big(q_{1-\alpha} - \gamma(\rho)\big)\Big| \leq \sup_{x\in\R} \Big|\PP^N_{\theta_n} \big(M^{N,n}\leq x\big) - \Phi(x)\Big| + \frac{\varepsilon}{\sqrt{2\pi}} + r^n(\varepsilon).
\end{equation}
After taking the supremum over $(b,\sigma)\in\calB\times\calS$, the first term of the right-hand side tends to zero by Proposition~\ref{prop:clt_joint}.
The first term of $r^n(\varepsilon)$ tends to zero by Lemma~\ref{lem:relative_consistency}--\textit{(iii)}, whose bound is uniform in $(b,\sigma)$.
The second term of $r^n(\varepsilon)$ is handled in Steps~2 to~4.
Since $\varepsilon$ is arbitrary, the theorem follows once we prove that, for every $\varepsilon\in(0,1]$,
\begin{equation}\label{eq:signal_unif}
\lim_{n\to\infty} \,\sup_{(b,\sigma)\in\calB\times\calS} \,\PP^N_{\theta_n} \big(V^{N,n}>0,\,|S^{N,n}-\gamma(\rho)|>\varepsilon\big)=0.
\end{equation}
\smallskip

\textit{Step 2.}
Writing $c^{ik}_t=\sigma_{0,n}(t,X^i_t,\mu^N_t)\,\sigma_{0,n}(t,X^k_t,\mu^N_t) + \mathbf 1_{\{i=k\}} \,\sigma(t,X^i_t,\mu^N_t)^2$ in the definitions \eqref{eq:def_F_N} and \eqref{eq:def_V^N}, expanding the products $c^{ik}_t\,c^{jl}_t$ and regrouping the two symmetric cross terms, we get
\begin{equation}\label{eq:VN_decomposition}
F^N=\kappa_{N,n}^2\,F^N(\rho), \qquad V^N=2\Big(\kappa_{N,n}^4\,V^{N,(1)}+\frac{\kappa_{N,n}^2}{N} \,V^{N,(2)}+\frac{1}{N(N-1)} \,V^{N,(3)}\Big),
\end{equation}
where
\begin{equation*}
\begin{aligned}
F^N(\rho) &= \int_0^1 \frac{1}{N(N-1)} \sum_{i\neq j} \rho(t,X^i_t,\mu^N_t)\,\rho(t,X^j_t,\mu^N_t)\d t, \\
V^{N,(1)} &= \int_0^1 \bigg(\frac{1}{N(N-1)} \sum_{i\neq j} \rho(t,X^i_t,\mu^N_t)\,\rho(t,X^j_t,\mu^N_t)\bigg)^2\d t, \\
V^{N,(2)} &= \int_0^1 \frac{2}{N(N-1)^2} \sum_{j=1}^N\sigma(t,X^j_t,\mu^N_t)^2\bigg(\sum_{i\neq j} \rho(t,X^i_t,\mu^N_t)\bigg)^2\d t, \\
V^{N,(3)} &= \int_0^1 \frac{1}{N(N-1)} \sum_{i\neq j} \sigma(t,X^i_t,\mu^N_t)^2\,\sigma(t,X^j_t,\mu^N_t)^2\d t.
\end{aligned}
\end{equation*}
The terms $V^{N,(1)}$ and $V^{N,(2)}$ are nonnegative, and $V^{N,(3)}\geq \underline\sigma^4$ by Assumption~\ref{ass:sigma}, so that $V^N>0$. 
Since $\kappa_{N,n}^2=N^{-1}n^{-1/2}$, we have $\sqrt n\,F^N=N^{-1}F^N(\rho)$.
Hence, on $\{V^{N,n}>0\}$,
\begin{equation}\label{eq:signal_expression}
S^{N,n}=F^N(\rho)\,\bigg(2\Big(n^{-1} \,V^{N,(1)}+n^{-1/2} \,V^{N,(2)}+\frac{N}{N-1} \,V^{N,(3)}\Big)\bigg)^{-1/2} \sqrt{\frac{V^N}{V^{N,n}}}.
\end{equation}
The bracket in \eqref{eq:signal_expression} is bounded from below by $2\,\underline\sigma^4$.
\smallskip

\textit{Step 3.}
We show that, uniformly in $(b,\sigma)\in\calB\times\calS$,
\begin{equation}\label{eq:unif_estimates}
\begin{aligned}
&\bigg\|F^N(\rho) - \int_0^1\bigg(\int_\R\rho(t,x,\nu_t)\,\nu_t(\mathrm{d}x)\bigg)^2\d t\bigg\|_{L^1} \xrightarrow[n\to\infty]{} 0, \\
&\bigg\|2\Big(n^{-1} \,V^{N,(1)} + n^{-1/2} \,V^{N,(2)} + \frac{N}{N-1}\, V^{N,(3)}\Big) - 2\int_0^1\bigg(\int_\R\sigma(t,x,\nu_t)^2\,\nu_t(\mathrm{d}x)\bigg)^2\d t\bigg\|_{L^1}\xrightarrow[n\to\infty]{} 0.
\end{aligned}
\end{equation}
By Assumption~\ref{ass:sigma} and \eqref{eq:def_S0_kappa}, $\rho$ has linear growth and $\sigma^2$ quadratic growth in $(x,\mu)$. 
Combined with Lemma~\ref{lem:moments_uniforme} at order $4$ and the bound \eqref{eq:W_exchangeability} on $\mathcal W_2(\mu^N_t,\delta_0)$, this gives that $\rho(t,X^i_t,\mu^N_t)$ is bounded in $L^4$ and $\sigma(t,X^i_t,\mu^N_t)^2$ in $L^2$, uniformly in $t$, $i$, $N$, $n$ and $(b,\sigma)$.

Let $f$ denote either $\rho$ or $\sigma^2$.
We compare $\bm X$ with the particle system $\bm Y$ without common noise, then $\bm Y$ with the independent particles $\bar Y^1,\dots,\bar Y^N$ of \eqref{eq:particle_system_no_CN}, whose flow is $(\nu_t)_{t\in[0,1]}$.
Since $\int_\R f(t,x,\nu_t)\,\nu_t(\mathrm{d}x)=\E[f(t,\bar Y^1_t,\nu_t)]$, the Minkowski inequality gives, for every $t\in[0,1]$,
\[
\begin{aligned}
&\bigg\|\frac1N\sum_{i=1}^N f(t,X^i_t,\mu^N_t) - \int_\R f(t,x,\nu_t)\,\nu_t(\mathrm{d}x)\bigg\|_{L^2}\\
&\leq \max_{1\leq i\leq N}\big\|f(t,X^i_t,\mu^N_t)-f(t,Y^i_t,\nu^N_t)\big\|_{L^2} + \max_{1\leq i\leq N}\big\|f(t,Y^i_t,\nu^N_t)-f(t,\bar Y^i_t,\nu_t)\big\|_{L^2} \\
&\quad + \Var\Big(\frac1N\sum_{i=1}^N f(t,\bar Y^i_t,\nu_t)\Big)^{\frac12}.
\end{aligned}
\]
This is the decomposition \eqref{eq:sd(ct)_decomposition} without its first term, with $\sigma^2$ replaced by $f$.
For $f=\sigma^2$, the proof of Lemma~\ref{lem:relative_consistency}--\textit{(i)} bounds the first two terms by $C\,\kappa_{N,n}$ and $C\sup_{u\in[0,1]}\big\|\mathcal W_2(\bar\nu^N_u,\nu_u)\big\|_{L^4}$, for every $t\in[0,1]$, where $\bar\nu^N_u$ is the empirical measure of $\bar Y^1_u,\dots,\bar Y^N_u$.
For $f=\rho$, the same bounds follow directly from $|\rho|_{\Lip}\leq L$ and from the two coupling estimates on $X^i-Y^i$ and $Y^i-\bar Y^i$ established in that proof.
The variables $f(t,\bar Y^i_t,\nu_t)$, $i=1,\dots,N$, are independent and identically distributed, and bounded in $L^2$ by the growth of $f$ and the moment bounds on $\bar Y^1$.
The last term is therefore bounded by $C\,N^{-1/2}$.
Since $C$ does not depend on $t$, we obtain
\[
\sup_{t\in[0,1]} \bigg\|\frac1N\sum_{i=1}^N f(t,X^i_t,\mu^N_t) - \int_\R f(t,x,\nu_t)\,\nu_t(\mathrm{d}x)\bigg\|_{L^2} \leq C\,\Big(\kappa_{N,n}+\sup_{u\in[0,1]}\big\|\mathcal W_2(\bar\nu^N_u,\nu_u)\big\|_{L^4}+N^{-1/2}\Big),
\]
where $C$ depends only on $L$ and $\mu_0$.
The proof of Lemma~\ref{lem:relative_consistency}--\textit{(i)} shows that the right-hand side tends to $0$, uniformly in $(b,\sigma)$.
Since the quantity inside the norm is compared with a deterministic limit, its norm depends only on the law of $\bm X$, so it may be computed on the probability space carrying the coupling.

For every $t\in[0,1]$, the elementary identity applies
\[
\frac{1}{N(N-1)} \sum_{i\neq j}a_i\,a_j=\frac{N}{N-1} \bigg(\frac1N\sum_{i=1}^N a_i\bigg)^2-\frac{1}{N(N-1)} \sum_{i=1}^N a_i^2
\]
with $a_i=f(t,X^i_t,\mu^N_t)$. 
The difference of two squares is bounded in $L^1$, via the Cauchy-Schwarz inequality, by the $L^2$ distance above times a uniformly bounded factor. 
The correction $\frac{1}{N-1}$ on the squared mean and the diagonal sum are both $O(N^{-1})$ in $L^1$. 
Integrating over $[0,1]$, we obtain the first estimate of \eqref{eq:unif_estimates}, and the same bound for
\[
\Big\|V^{N,(3)}-\int_0^1 \Big(\int_\R\sigma(t,x,\nu_t)^2\,\nu_t(\mathrm{d}x) \Big)^2\d t\Big\|_{L^1} \xrightarrow[n\to\infty]{} 0.
\]

For the remaining terms of the second estimate, we use $(\sum_{i}|a_i|)^2\leq N\sum_i a_i^2$.
The integrand of $V^{N,(1)}$ is bounded by $4\,(\frac1N\sum_i\rho(t,X^i_t,\mu^N_t)^2)^2$, hence, by Jensen's inequality, by the empirical mean of $4\,\rho(t,X^i_t,\mu^N_t)^4$.
The integrand of $V^{N,(2)}$ is bounded by $4$ times the product of the empirical means of $\sigma(t,X^j_t,\mu^N_t)^2$ and of $\rho(t,X^i_t,\mu^N_t)^2$.
By the Cauchy-Schwarz inequality and the uniform moment bounds above, 
\[
\EP[V^{N,(1)}]+\EP[V^{N,(2)}]+\EP[V^{N,(3)}]\leq C.
\]
The second estimate of \eqref{eq:unif_estimates} follows.

\textit{Step 4.}
On $\{V^{N,n}>0\}$, \eqref{eq:signal_expression} writes $S^{N,n}$ as the image under $(x,y,z)\mapsto x\,y^{-1/2}z^{1/2}$ of the triple formed by $F^N(\rho)$, the bracket in \eqref{eq:signal_expression} and $V^N/V^{N,n}$. 
The number $\gamma(\rho)$ is the image under the same map of the triple formed by the two limits in \eqref{eq:unif_estimates} and $1$. 
On the convex set $\{|x|\leq K+1,\ y\geq2\,\underline\sigma^4,\ |z-1|\leq1/2\}$, which contains the second triple, the partial derivatives of this map are bounded by a constant depending only on $K$ and $\underline\sigma$, so the map is Lipschitz there. 
Consequently, there exists $\delta\in(0,1/2]$, depending only on $\varepsilon$, $K$, and $\underline\sigma$, such that $|S^{N,n}-\gamma(\rho)|\leq\varepsilon$ as soon as $V^{N,n}>0$ and the three components of the first triple lie within distance $\delta$ of those of the second one. 
The event $\{V^{N,n}>0,\,|S^{N,n}-\gamma(\rho)|>\varepsilon\}$ is therefore contained in the union of three events.
On the first one, $F^N(\rho)$ is at a distance greater than $\delta$ from its limit in \eqref{eq:unif_estimates}.
On the second one, the bracket of \eqref{eq:signal_expression} is at a distance greater than $\delta$ from its limit.
On the third one, $V^{N,n}>0$ and $|V^N/V^{N,n}-1|>\delta$. 
By the Markov inequality and \eqref{eq:unif_estimates}, the probabilities of the first two events tend to $0$, uniformly in $(b,\sigma)$.
Since $N=o(n^{1/2})$, Lemma~\ref{lem:relative_consistency}--\textit{(iv)}, applied with $\delta$ in place of $\varepsilon$, shows that the probability of the third event tends to $0$, uniformly in $(b,\sigma)$.
This proves \eqref{eq:signal_unif}.
Taking the supremum over $(b,\sigma)\in\calB\times\calS$ in \eqref{eq:typeII_reduction} and letting $n\to\infty$, we get
\[
\limsup_{n\to\infty} \,\sup_{(b,\sigma)\in\calB\times\calS} \,\Big|\PP^N_{\theta_n} \big(\phi^{N,n}=0\big) - \Phi\big(q_{1-\alpha}-\gamma(\rho)\big)\Big|\leq\frac{\varepsilon}{\sqrt{2\pi}}.
\]
Letting $\varepsilon\to 0$ concludes the proof.
\end{proof}

\subsection{Proof of Theorem~\ref{thm:test_local_alternative}--\textit{(ii)}}

Throughout this section, the idiosyncratic coefficient is an unknown constant,
\[
\sigma(t,x,\mu) \equiv \sigma, \qquad \sigma^2\in[\underline\sigma^2,L^2],
\]
the drift $b\in\calB$ being an arbitrary unknown nuisance, and $\rho$ is a fixed constant with $\rho^2\in(0,L^2]$.
We write $\bm 1=(1,\dots,1)^\top\in\R^N$ and $A_N\coloneqq\bm 1\bm 1^\top$.

The parameters of this section are denoted as follows. 
For sequences $(b_n)_{n\geq1}$ in $\calB$ and $(\sigma_n)_{n\geq1}$ of constants with $\sigma_n^2\in[\underline\sigma^2,L^2]$, we set
\begin{equation}\label{eq:param_sequences}
\theta^0_n \coloneqq (b_n,\sigma_n,0), \qquad \theta_n \coloneqq (b_n,\sigma_n,\sigma_{0,n}), \qquad \vartheta^0_n \coloneqq (0,\sigma_n,0), \qquad \vartheta_n \coloneqq (0,\sigma_n,\sigma_{0,n}).
\end{equation}
The letter $\vartheta$ is reserved for parameters whose drift is identically zero, and the superscript $0$ indicates the absence of common noise.
When the nuisance does not depend on $n$, that is, $(b_n,\sigma_n)=(b,\sigma)$, the parameter $\theta_n$ is the local alternative of Theorem~\ref{thm:test_local_alternative}. 
Since $\sigma_{0,n}^2=\rho^2\,\kappa_{N,n}^2\in[0,L^2]$, all these parameters belong to $\Theta_{\mathrm{cst}}$.

In this setting, the quantities introduced in \eqref{eq:VN_decomposition} in the proof of Theorem~\ref{thm:test_local_alternative}--\textit{(i)} are deterministic.
One has $F^N(\rho) = \rho^2$, $V^{N,(1)}=\rho^4$, $V^{N,(2)}=2\,\sigma^2\rho^2$ and $V^{N,(3)}=\sigma^4$, so that $F^N=\rho^2\,N^{-1}\,n^{-1/2}$ and \eqref{eq:signal_expression} reads, on $\{V^{N,n}>0\}$,
\[
S^{N,n}=\rho^2\,\bigg(2\Big(\rho^4\,n^{-1}+2\,\sigma^2\rho^2\,n^{-1/2}+\frac{N}{N-1}\,\sigma^4\Big)\bigg)^{-1/2}\sqrt{\frac{V^N}{V^{N,n}}}.
\]
The deterministic factor converges to $\rho^2/(\sqrt2\,\sigma^2)$, and $V^N/V^{N,n}$ converges to $1$ in probability by Lemma~\ref{lem:relative_consistency}--\textit{(iii),(iv)}, which also shows that the probability of $\{V^{N,n}\leq0\}$ vanishes.
Hence, in $\PP^N_{\theta_n}$-probability,
\begin{equation}\label{eq:conv_signal_constant}
S^{N,n}\xrightarrow[n\to\infty]{}\gamma(\rho) = \frac{\rho^2}{\sqrt2\,\sigma^2},
\end{equation}
which is the convergence \eqref{eq:signal_unif} in the present setting.
By Theorem~\ref{thm:test_local_alternative}--\textit{(i)}, the power of $\phi^{N,n}$ along the local alternative therefore converges to $\Phi(\gamma(\rho)-q_{1-\alpha})$, uniformly over $b\in\calB$ and $\sigma^2\in[\underline\sigma^2,L^2]$.
The remainder of this section shows that this value cannot be exceeded.
\medskip

\begin{lemma}\label{lem:LAN}
Let $N=N_n\geq2$ be an arbitrary sequence of integers, $\rho$ a constant such that $\rho^2\,\kappa_{N,n}^2\in(0,L^2]$, and let $(\sigma_n)_{n\geq1}$ be a sequence of constants with $\sigma_n^2\in[\underline\sigma^2,L^2]$ converging to some $\sigma^\star$.
Recall $\sigma_{0,n}=\rho\,\kappa_{N,n}$ with $\kappa_{N,n} = N^{-1/2}\,n^{-1/4}$, let $\vartheta^0_n=(0,\sigma_n,0)$ and $\vartheta_n=(0,\sigma_n,\sigma_{0,n})$ be the driftless parameters of \eqref{eq:param_sequences}, and set $\gamma(\rho) = \rho^2/(\sqrt2\,(\sigma^\star)^2)$.
Then, under $\PP^N_{\vartheta^0_n}$,
\[
\Lambda_n \coloneqq \log \frac{\d\PP^N_{\vartheta_n} \big|_{\calF^{\,n}_n}}{\d\PP^N_{\vartheta^0_n} \big|_{\calF^{\,n}_n}} \xrightarrow[n\to\infty]{\calL} \calN\Big(-\frac{\gamma^2(\rho)}{2}, \, \gamma^2(\rho)\Big).
\]
Moreover, for every $n\geq1$, the law of $\Lambda_n$ under $\PP^N_{\vartheta^0_n}$ does not depend on $N$.
\end{lemma}
\smallskip

\begin{lemma}\label{lem:power_envelope_gaussian}
Let $\alpha\in(0,1)$, and let $\rho$, $N=N_n$, $(\sigma_n)_{n\geq1}$, $\sigma^\star$, $\vartheta^0_n$, $\vartheta_n$, $\gamma(\rho)$ and $\Lambda_n$ be as in Lemma~\ref{lem:LAN}.
Then, for every sequence $(\psi_n)_{n\geq1}$ of $\calF^{\,n}_n$-measurable tests such that $\limsup_{n\to\infty} \PP^N_{\vartheta^0_n}(\psi_n=1)\leq\alpha$,
\begin{equation*}
\limsup_{n\to\infty} \, \PP^N_{\vartheta_n} \left(\psi_n=1\right)\ \leq\ \Phi\left(\gamma(\rho)-q_{1-\alpha} \right).
\end{equation*}
\end{lemma}

\begin{lemma}\label{lem:euler_reduction}
Let $b\in \calB$.
For $n\geq1$, let $T_n:x\in(\R^N)^{n+1} \mapsto y\in(\R^N)^{n+1}$ be the map defined by $y_0=x_0$ and, for $m=1,\dots,n$ and $i=1,\dots,N$,
\[
y^i_m=y^i_{m-1}+\int_{t_{m-1}}^{t_m} b\big(s,y^i_{m-1}, N^{-1} \sum_{j=1}^N \delta_{y^j_{m-1}} \big)\d s+x^i_m-x^i_{m-1}.
\]
Then $T_n$ is a Lipschitz bijection, and there exists a positive constant $C$ independent of $b$, $N$ and $n$ such that, for all $N\geq2$, $n\geq1$, all constants $\sigma^2\in[\underline\sigma^2,L^2]$ and $\sigma_0$ with $\sigma_0^2\in[0,L^2]$, and every Borel set $A\subset(\R^N)^{n+1}$, the parameters $\theta=(b,\sigma,\sigma_0)\in\Theta_{\mathrm{cst}}$ and $\vartheta=(0,\sigma,\sigma_0)$ satisfy
\[
\Big|\PP^N_\theta \big((\bm X_{t_m})_{0\leq m\leq n} \in A\big) - \PP^N_\vartheta \big(T_n\big((\bm X_{t_m})_{0\leq m\leq n} \big)\in A\big)\Big|\leq C\left(\frac{N}{n} \right)^{1/2}.
\]
Consequently, if $N/n\to 0$, then for every sequence $(\psi_n)$ of $\calF^{\,n}_n$-measurable tests, $\PP^N_\theta(\psi_n=1) - \PP^N_\vartheta(\psi_n\circ T_n=1)\to 0$ uniformly in $\theta\in\Theta_{\mathrm{cst}}$, where $\psi_n\circ T_n$ denotes $\psi_n$ evaluated at a path whose grid values are $T_n((\bm X_{t_m})_m)$, which is meaningful since $\psi_n$ depends on the path only through its grid values.
\end{lemma}

\noindent
The proofs of these lemmas are postponed to Section~\ref{sec:proofs_results_optimality}.
\smallskip

\begin{proof}[Proof of Theorem~\ref{thm:test_local_alternative}--\textit{(ii)}]
Fix a constant $\rho$ with $\rho^2\in(0,L^2]$ and a sequence $(\psi^{N,n})_{n\geq1}$ of $\calF^{\,n}_n$-measurable tests satisfying \eqref{eq:unif_level_constant}.
Since $\gamma(\rho)$ depends on $\sigma$, we write it explicitly as $\rho^2/(\sqrt2\,\sigma^2)$ whenever $\sigma$ varies.
\smallskip

\textit{Step 1.}
We reduce the statement to a convergent sequence of parameters.
For every $n\geq1$, the supremum in the statement is finite, and we choose $b_n\in\calB$ and a constant $\sigma_n$ with $\sigma_n^2\in[\underline\sigma^2,L^2]$ at which it is attained up to $n^{-1}$, and we define $\theta^0_n$, $\theta_n$, $\vartheta^0_n$ and $\vartheta_n$ from these sequences by \eqref{eq:param_sequences}.
It is then enough to prove that
\[
\limsup_{n\to\infty}\,\Big(\PP^N_{\theta_n}\big(\psi^{N,n}=1\big)-\Phi\Big(\frac{\rho^2}{\sqrt2\,\sigma_n^2}-q_{1-\alpha}\Big)\Big)\leq0.
\]
We extract a subsequence along which the quantity inside the upper limit converges to this upper limit, and then, by compactness of $\{\sigma\in\R:\sigma^2\in[\underline\sigma^2,L^2]\}$, a further subsequence along which $\sigma_n$ converges to some $\sigma^\star$ with $(\sigma^\star)^2\in[\underline\sigma^2,L^2]$.
We do not relabel this subsequence, and all limits below are taken along it.
As in Lemma~\ref{lem:LAN}, we set $\gamma(\rho) = \rho^2/(\sqrt2\,(\sigma^\star)^2)$.
Since $\Phi$ is continuous, $\Phi(\rho^2/(\sqrt2\,\sigma_n^2)-q_{1-\alpha})$ converges to $\Phi(\gamma(\rho)-q_{1-\alpha})$, and it remains to prove that
\begin{equation}\label{eq:envelope_sequence}
\limsup_{n\to\infty}\,\PP^N_{\theta_n}\big(\psi^{N,n}=1\big)\leq\Phi\big(\gamma(\rho)-q_{1-\alpha}\big).
\end{equation}
\smallskip

\textit{Step 2.}
We remove the drift.
Let $T_n$ be the map of Lemma~\ref{lem:euler_reduction} associated with $b_n$.
Since $T_n$ is Borel measurable, $\psi^{N,n}\circ T_n$ is an $\calF^{\,n}_n$-measurable test.
The map $T_n$ depends on $b_n$ only, so that the same test is used under the null hypothesis and under the alternative.
Since $\kappa_{N,n}\leq1$, both $0$ and $\sigma_{0,n}^2=\rho^2\,\kappa_{N,n}^2$ belong to $[0,L^2]$, and Lemma~\ref{lem:euler_reduction}, whose constant $C$ does not depend on the coefficients, gives, for $(\theta,\vartheta)\in\{(\theta^0_n,\vartheta^0_n),(\theta_n,\vartheta_n)\}$,
\begin{equation}\label{eq:transport_test}
\Big|\PP^N_\theta\big(\psi^{N,n}=1\big)-\PP^N_{\vartheta}\big(\psi^{N,n}\circ T_n=1\big)\Big|\leq C\,\sqrt{\frac{N}{n}}.
\end{equation}
The right-hand side tends to zero since $N=o(n^{1/2})$.
\smallskip

\textit{Step 3.} We control the level of the transported test.
By \eqref{eq:transport_test} with $(\theta,\vartheta)=(\theta^0_n,\vartheta^0_n)$, and since $\theta^0_n\in\Theta^0_{\mathrm{cst}}$,
\[
\PP^N_{\vartheta^0_n}\big(\psi^{N,n}\circ T_n=1\big)\leq\sup_{\theta\in\Theta^0_{\mathrm{cst}}}\PP^N_\theta\big(\psi^{N,n}=1\big) + C\,\sqrt{\frac{N}{n}},
\]
and \eqref{eq:unif_level_constant} yields $\limsup_{n\to\infty}\PP^N_{\vartheta^0_n}(\psi^{N,n}\circ T_n=1)\leq\alpha$.
This is the only place where the uniformity of the level over the null class is used, and it is needed because $(b_n,\sigma_n)$ varies with $n$.
\smallskip

\textit{Step 4.} We conclude in the experiment without drift.
Lemmas~\ref{lem:LAN} and~\ref{lem:power_envelope_gaussian} hold along any subsequence, with the same proofs.
In view of the convergence $\sigma_n\to\sigma^\star$ and of Step~3, Lemma~\ref{lem:power_envelope_gaussian} applies to the tests $\psi^{N,n}\circ T_n$ and gives
\[
\limsup_{n\to\infty}\,\PP^N_{\vartheta_n}\big(\psi^{N,n}\circ T_n=1\big)\leq\Phi\big(\gamma(\rho)-q_{1-\alpha}\big).
\]
By \eqref{eq:transport_test} with $(\theta,\vartheta) = (\theta_n,\vartheta_n)$, the left-hand side equals the upper limit in \eqref{eq:envelope_sequence}, which concludes the proof.
\end{proof}

\bigskip

\section{Proofs and auxiliary results}\label{sec:proofs}

\subsection{Notations and general estimates}

We recall that the notation used throughout the proofs is summarised in the \hyperref[sec:appendix_notation]{Notation appendix}.
We write $\|\cdot\|_F$ for the Frobenius norm.
Throughout Section~\ref{sec:proofs}, unless a statement or a proof specifies otherwise, $\theta=(b,\sigma,\sigma_0)$ denotes an arbitrary element of $\Theta$, all random quantities are considered under $\PP^N_\theta$, and $\|\cdot\|_{L^p}$ is the norm of $L^p(\PP^N_\theta)$.
For the sake of clarity of the proofs of the intermediary results necessary in the proof of Theorem~\ref{thm:test_level_alpha}, we write the particle system~\eqref{eq:particle_system} as follows
\begin{equation}\label{eq:particle_system_matrix}
    \d\bm{X}_t = \bm{b}(t, \bm{X}_t) \d t + \Sigma(t, \bm{X}_t)\d \bm B_t,
\end{equation}
\vspace{.5em}
\noindent
where $\bm B = (B^1,...,B^N,B^0)$ is an $(N+1)$-dimensional Brownian motion, and for $t\in[0,1]$ , $x=(x^1, \ldots,x^N)\in \R^N$,
\begin{align*}
&\mu^N = \frac{1}{N} \sum_{i=1}^N \delta_{x^i}, \\
&\bm{b}(t,x) = \begin{pmatrix}
b(t,x^1, \mu^N) \\
\vdots \\
b(t,x^N, \mu^N)
\end{pmatrix} \in \R^N,  \\
&\Sigma(t,x) = \begin{pmatrix}
\sigma(t,x^1, \mu^N) &&& \sigma_0(t,x^1, \mu^N) \\
& \ddots && \vdots \\
&& \sigma(t,x^N, \mu^N) & \sigma_0(t,x^N, \mu^N)
\end{pmatrix} \in \R^{N\times (N+1)}.
\end{align*}

The coefficients $\bm{b}$ and $\Sigma$ respectively satisfy the Lipschitz regularity and ellipticity Assumptions~\ref{ass:drift} and~\ref{ass:sigma}.

\medskip

For every $m = 1, \ldots, n$, denote by $\Delta^n_m \bm{X} \in \R^N$ the vector of increments of the particle system at step $m$, and set $\hat{c}_m \coloneqq \Delta^n_m \bm{X} (\Delta^n_m \bm{X})^\top$, the associated empirical covariation matrix.
Let $c_t \coloneqq \Sigma(t, \bm{X}_t)\Sigma(t, \bm{X}_t)^\top$ be the instantaneous covariation matrix of the system, and $J \coloneqq \mathbf{1} \mathbf{1}^\top - I_N \in \R^{N \times N}$ the off-diagonal matrix.
We introduce the local cross-covariation at step $m$ and its continuous-time counterpart
\begin{equation}
    g_m \coloneqq \tr(\hat{c}_m J) = (\Delta^n_m \bm{X})^\top J\, \Delta^n_m \bm{X}, \qquad g(t) \coloneqq \tr(c_t J),
\end{equation}
so that 
\[
F^{N,n} = \frac{1}{N(N-1)} \sum_{m=1}^n g_m \, \xrightarrow[n\to\infty]{\PP^N_\theta} \, \frac{1}{N(N-1)} \int_0^1 g(t)\, \d t = F^N.
\]
In this notation, the asymptotic variance and its estimator read
\begin{equation}\label{eq:def_VN_matrix_form}
    V^N = \frac{2}{N^2(N-1)^2} \int_0^1 \mathrm{tr}(c_t\,J\, c_t\,J)\, \d t, \qquad V^{N,n} = \frac{n}{N^2(N-1)^2} \sum_{m=1}^{n-1} g_m (g_m - g_{m+1}).
\end{equation}
The matrix form of $V^{N,n}$ in \eqref{eq:def_VN_matrix_form} coincides with the index form \eqref{eq:def_Vn} given in Section~\ref{sec:construction_estimators} and expanding the squares yields
\[
g_m^2 = \sum_{i\neq j, k\neq l} \Delta^n_m X^i \Delta^n_m X^j \Delta^n_m X^k \Delta^n_m X^l \qquad g_m\, g_{m+1} = \sum_{i\neq j, k\neq l} \Delta^n_m X^i \Delta^n_m X^j \Delta^n_{m+1} X^k \Delta^n_{m+1} X^l,
\]
so that
\[
\sum_{i\neq j, k\neq l}(A^{ijkl}_n - D^{ijkl}_n) = n \sum_{m=1}^{n-1} g_m(g_m - g_{m+1}).
\]
\medskip
We shall repeatedly compare empirical measures by coupling their atoms index by index.
Write $\mu^N_x = N^{-1}\sum_{i=1}^N\delta_{x^i}$ for $x\in\R^N$.
For $x,y\in\R^N$, this coupling gives $\mathcal W_2(\mu^N_x,\mu^N_y)^2\leq N^{-1}\sum_{i=1}^N|x^i-y^i|^2$, and $\mathcal W_2(\mu^N_x,\delta_0)^2 = N^{-1}\sum_{i=1}^N|x^i|^2$.
Consequently, for every $q\geq2$ and all random vectors $\bm u=(u^1,\dots,u^N)$ and $\bm v=(v^1,\dots,v^N)$ of $\R^N$ defined on the same probability space with finite moments of order $q$, the Minkowski inequality in $L^{q/2}$ yields
\begin{equation}\label{eq:W_exchangeability}
\big\|\mathcal W_2(\mu^N_{\bm u},\mu^N_{\bm v})\big\|_{L^q} \leq \Big(\frac1N\sum_{i=1}^N\big\|u^i-v^i\big\|_{L^q}^2\Big)^{1/2} \leq \max_{1\leq i\leq N}\big\|u^i-v^i\big\|_{L^q}, \qquad \big\|\mathcal W_2(\mu^N_{\bm u},\delta_0)\big\|_{L^q} \leq \max_{1\leq i\leq N}\big\|u^i\big\|_{L^q}.
\end{equation}

The moment estimates of this section only involve the law of $\bm X$.
We therefore carry them out on the probability space $(\Omega,\mathcal A,\mathbf P)$ of Section~\ref{sec:proof_thm2}, on which $\bm X$ solves \eqref{eq:particle_system} driven by $\bm B$, and we keep the notation $\PP^N_\theta$ for the law of $\bm X$.
Conditional expectations given $\calF_t$ are understood given $\sigma(\bm X_s,\, s\leq t)$.
The solution enjoys the following uniform moment bound, a standard consequence of Assumptions~\ref{ass:initial_condition},~\ref{ass:drift},~\ref{ass:sigma},~\ref{ass:sigma_0} and of the Burkholder-Davis-Gundy inequality (see e.g. \cite[Chapter 4]{Carmona_Delarue2}, \cite{legall2024particle}).
We prove it in Section~\ref{sec:proofs_estimates}, since the independence of the constant from $N$ and $\theta$ is used throughout.

\begin{lemma}\label{lem:moments_uniforme}
Let $p\geq8$ be the index of Assumption~\ref{ass:initial_condition}.
For every $q\in[2,p]$, there exists a constant $C=C(q,L,\mu_0)$ such that
\[
\sup_{\theta\in \Theta} \, \sup_{i=1, \dots,N} \Big\|\sup_{t\in[0,1]} \left|X^i_t\right|\Big\|_{L^q} \leq C.
\]
\end{lemma}
The bound holds for every $N\geq2$, and its constant depends on $\theta$ only through $L$.

The following lemma gathers the moment bounds used throughout the proofs.
It controls the increments of the particles and of their covariation process, all at the rates dictated by the high-frequency sampling, uniformly over the parameter set $\Theta$.

\begin{lemma}\label{lem:moment_bounds}
Let $p\geq8$ be the index of Assumption~\ref{ass:initial_condition}.
Under Assumptions~\ref{ass:initial_condition},~\ref{ass:drift},~\ref{ass:sigma},~\ref{ass:sigma_0}, there exists a constant $C=C(p,L, \mu_0)$ such that, for every $s,t\in[0,1]$, and $m=1, \dots,n$:
\begin{align*}
(i) & \quad \sup_{\theta\in \Theta} \, \sup_{i=1,...,N} \, \big\|X^i_t-X^i_s\big\|_{L^q} \leq C\,|t-s|^{\frac{1}{2}},\quad q\in[2,p], \\
(ii) & \quad \sup_{\theta\in \Theta} \, \sup_{i=1,...,N} \, \big\|\Delta^n_m X^i\big\|_{L^q} \leq C\,n^{-\frac{1}{2}}, \quad q\in[2,p], \text{ and } \\ 
& \qquad \sup_{\theta\in \Theta} \, \big\|g_m\big\|_{L^q} \leq C\, N(N-1) n^{-1},\quad q\in[2,\tfrac{p}{2}], \\
(iii) & \quad \sup_{\theta\in \Theta} \, \sup_{i,j=1,...,N} \, \big\|c^{ij}_t-c^{ij}_s \big\|_{L^q} \leq C\,|t-s|^{\frac{1}{2}}, \text{ and then } \\
& \qquad \sup_{\theta\in \Theta} \|g(t)-g(s)\|_{L^q} \leq C\, N(N-1)\, |t-s|^{\frac{1}{2}}, \quad q\in[2,\tfrac{p}{2}].
\end{align*}
\end{lemma}

The next lemma refines Lemma~\ref{lem:moment_bounds} on the calibrated class~\eqref{eq:def_S0_kappa}, where the off-diagonal covariations carry the factor $\kappa^2$.
It is proved in Section~\ref{sec:proofs_estimates}.

\begin{lemma}\label{lem:c_increments}
Let $\kappa\in[0,1]$ and $\theta\in\Theta(\kappa)$.
Let $p\geq8$ be the index of Assumption~\ref{ass:initial_condition}.
For $q\in[2,\tfrac{p}{2}]$, for every $m\in \{1,...,n\}$, every $s\in I_m = [t_{m-1},t_m)$ and all $i,k\in \{1,...,N\}$,
\[
\big\|c^{ii}_s\big\|_{L^q} \leq C, \qquad \big\|c^{ik}_s\big\|_{L^q} \leq C\kappa^2 \quad (i\neq k),
\]
\[
\big\|c^{ii}_s-c^{ii}_{t_{m-1}} \big\|_{L^q} \leq C\,n^{-1/2}, \qquad \big\|c^{ik}_s-c^{ik}_{t_{m-1}} \big\|_{L^q} \leq C\, \kappa^2\,n^{-1/2} \quad (i\neq k).
\]
\end{lemma}

\begin{lemma}\label{lem:v_two_sided}
There exist $0<C\leq C'$ such that, for every $\kappa\in[0,1]$ and every $\theta\in\Theta(\kappa)$, the normaliser $\bar{V}^N=\EP[V^N]$ satisfies
\[
C\,N^{-2} \leq \bar{V}^N \leq C'\, \big(N^{-2}+\kappa^4\big)
\]
uniformly in $N,n$.
Under the local alternatives $\kappa \leq \kappa_{N,n}$, one has
$\bar{V}^N \asymp N^{-2}$.
\end{lemma}
Lemma~\ref{lem:v_two_sided} is proved in Section~\ref{sec:proofs_estimates}.

We finally recall the following lemma, used in the proof of Lemma~\ref{lem:relative_consistency}--\textit{(i)}.
We refer to~\cite[Section 7.8]{NumericalProbability} for its proof.

\begin{lemma}[`\textit{À la Gronwall}' Lemma] \label{lem:a_la_Gronwall}
Let $f:[0,1]\longrightarrow \R_+$ be a Borel, locally bounded, non-negative and non-decreasing mapping, and let $h:[0,1]\longrightarrow\R_+$ be a non-negative and non-decreasing mapping such that
\[f(t)\leq C_1\int_0^t f(s) \d s + C_2\left(\int_0^t f^2(s)\d s \right)^\frac{1}{2} + h(t), \quad \forall t\in[0,1], \]
where $C_1$ and $C_2$ are two positive constants.
Then, for any $t\in[0,1]$,
\[f(t)\leq 2\exp\{(2C_1+C_2^2)\,t\} \, h(t). \]
\end{lemma}

\subsection{Proof of Proposition~\ref{prop:clt_joint}}\label{sec:proof_clt}

Throughout this proof, as in the rest of the paper, $C$ denotes a constant depending only on the Lipschitz and moment constants of $b, \sigma, \sigma_0$, and on the moment order, never on $N$, $n$, $m$ or on the intensity $\kappa$.
We write $N=N_n$ and all convergences are understood as $n\to\infty$.
In the decomposition and in the lemmas below, $\theta\in\Theta$ is arbitrary and all quantities are considered under $\PP^N_\theta$.

Itô's formula implies that
\[
\Delta^n_m X^i\, \Delta^n_m X^j = \int_{I_m} \left(X^i_s - X^i_{t_{m-1}} \right) \d X^j_s + \int_{I_m} \left(X^j_s - X^j_{t_{m-1}} \right) \d X^i_s + \int_{I_m} c^{ij}_s \d s.
\]
Summing over $i\neq j$ yields
\[
g_m = 2\, \sum_{i\neq j} \int_{I_m} \left(X^i_s - X^i_{t_{m-1}} \right) \d X^j_s + \int_{I_m} \tr(c_s\, J) \d s.
\]
By definition \eqref{eq:def_F_N} of $F^N$, the second term is compensated by $F^N$, so
\[
F^{N,n} - F^N = \frac{2}{N(N-1)} \sum_{m=1}^n \sum_{i\neq j} \int_{I_m} \left(X^i_s - X^i_{t_{m-1}} \right) \d X^j_s.
\]
Writing $\d X^j_s = b^j_s\,\d s + \d M^j_s$, where $M^j$ is a square-integrable martingale such that $\d\langle M^i, M^j\rangle_s = c^{ij}_s\,\d s$, we obtain
\begin{equation}\label{eq:decomp_mart_drift}
F^{N,n} - F^N = \frac{2}{N(N-1)} \sum_{m=1}^n \sum_{i\neq j} \int_{I_m} \left(X^i_s - X^i_{t_{m-1}} \right) \d M^j_s + R^{N,n},
\end{equation}
where
\[
R^{N,n} = \sum_{m=1}^n \frac{2}{N(N-1)} \sum_{i\neq j} \int_{I_m} \left(X^i_s - X^i_{t_{m-1}} \right) b^j_s \, \d s.
\]
Introduce $\bar{V}^N = \EP[V^N]$ and consider the scalar triangular array
\[
\chi^{N,n}_m \coloneqq \frac{\xi^{N,n}_m}{\sqrt{\bar{V}^N}}, \qquad \xi^{N,n}_m = \frac{2\sqrt{n}}{N(N-1)} \sum_{i\neq j} \int_{I_m} \left(X^i_s - X^i_{t_{m-1}} \right) \d M^j_s, \qquad m=1,\dots,n.
\]
The integrands are continuous and $\FF$-adapted, and we get the identity, on the event $\{V^{N,n}>0\}$,
\begin{equation}\label{eq:MNn_decomp_triang_array}
M^{N,n} = \sqrt{\frac{n}{V^{N,n}}} \left(F^{N,n} - F^N\right) = \sqrt{\frac{\bar{V}^N}{V^{N,n}}} \Big(\sum_{m=1}^n \chi^{N,n}_m + \sqrt{\frac{n}{\bar{V}^N}} \, R^{N,n}\Big).
\end{equation}

\subsubsection{Preliminary result}

The proofs of the following lemmas are postponed to Section \ref{sec:proofs_results_clt}.

\begin{lemma}\label{lem:drift_remainder}
For all $N \geq 2$, $n \geq 1$ and $\theta \in \Theta$,
\[
\Big\|R^{N,n}\Big\|_{L^1} \leq C\, n^{-1}.
\]
Consequently, along any sequence $N_n = o(n^{1/2})$,
\[
\sqrt{\frac{n}{\bar{V}^N}} \ \Big\|R^{N,n}\Big\|_{L^1} \leq C\, \frac{N}{\sqrt{n}} \xrightarrow[n\to\infty]{} 0.
\]
\end{lemma}

\begin{remark}\label{rem:sharpness_N}
The restriction $N=o(n^{1/2})$ in Proposition~\ref{prop:clt_joint} is not an artefact of the proof of Lemma~\ref{lem:drift_remainder}.
It cannot be dispensed with in general.
Indeed, the drift remainder can carry a systematic bias of order $n^{-1}$, which does not decrease with $N$, whereas the standard deviation of the statistic, $\sqrt{\bar{V}^N/n} \asymp (N\sqrt n)^{-1}$, decreases in $N$ through the averaging over the $N(N-1)$ off-diagonal pairs.
Increasing the size of the particle system reduces the noise but not the bias, and for a non-zero constant drift the resulting bias-to-noise ratio is of order $N n^{-1/2}$.

This is already visible in the simplest possible model.
Take $\theta=(\beta,\sigma,0)$ with constants $0<|\beta| \leq L$ and $\sigma$ with $\sigma^2\in[\underline\sigma^2,L^2]$, that is, $\sigma_0\equiv 0$ and $b^i_t\equiv\beta$ for every $i=1,...,N$, so that $X^1, \dots,X^N$ are independent Brownian motions with common drift $\beta$.
A direct computation gives $R^{N,n} = \beta^2/n + \varepsilon^{N,n}$ with $\EP[(\varepsilon^{N,n})^2]\leq C N^{-1}n^{-2}$, while $\bar{V}^N=2\sigma^4/(N(N-1))$.
Assume that $N=o(n)$.
Since $\sqrt{n/\bar{V}^N}\,\|\varepsilon^{N,n}\|_{L^2}\leq C\,(N/n)^{1/2}$, we get
\[
\sqrt{\frac{n}{\bar{V}^N}} \,R^{N,n} = \frac{\beta^2}{\sqrt2\, \sigma^2} \, \frac{\sqrt{N(N-1)}}{\sqrt n} + o_{\PP}(1).
\]
Steps~2 and~3 of the proof of Proposition~\ref{prop:clt_joint} only use the condition $N=o(n)$.
Hence $\sum_{m=1}^n\chi^{N,n}_m$ converges in distribution to $\calN(0,1)$ and $V^{N,n}/\bar{V}^N$ converges to $1$ in probability under $\PP^N_\theta$.
Since $U^{N,n}=M^{N,n}$ under the null hypothesis, \eqref{eq:MNn_decomp_triang_array} and Slutsky's lemma yield three regimes.
If $N=o(n^{1/2})$, the remainder vanishes and the centered limit of Proposition~\ref{prop:clt_joint} holds.
If $N\sim c\,n^{1/2}$ for some $c\in(0,\infty)$, then $U^{N,n}$ converges in distribution to $\calN(\lambda,1)$ with $\lambda=c\,\beta^2/(\sqrt2\,\sigma^2)$, so that $\PP^N_\theta(\phi^{N,n}=1)\to\Phi(\lambda-q_{1-\alpha})>\alpha$ when $\beta\neq0$.
If $N/\sqrt n\to\infty$ and $N=o(n)$, then $U^{N,n}$ tends to $+\infty$ in probability and $\PP^N_\theta(\phi^{N,n}=1)\to1$.

This suggests that the bias is driven by the empirical mean of the drifts, as illustrated in Appendix~\ref{sec:appendix_clt}.
\end{remark}

\begin{lemma}\label{lem:K_moments}
Let $\kappa\in[0,1]$ and $\theta\in\Theta(\kappa)$.
For $q\in[2,p]$, with $K^j_t \coloneqq \sum_{i\neq j} \big(X^i_t-X^i_{t_{m-1}}\big)$ for $t\in I_m$, one has, uniformly in $j,m,N,n$,
\[
\big\|K^j_t\big\|_{L^q} \leq C\, \big(N\, n^{-1/2} + N^{1/2} + N\kappa\big)\,n^{-1/2}.
\]
In particular, if we decompose $K^j$ into its drift and martingale parts, we have
\[
\big\|K^{j, \mathrm{dr}}_t \big\|_{L^q} \leq C\, N\,n^{-1} \qquad \big\|K^{j, \mathrm{mart}}_t \big\|_{L^q} \leq C\, (N^\frac{1}{2} + \kappa\, N)\,n^{-\frac{1}{2}}.
\]
\end{lemma}

\begin{lemma}\label{lem:cond_variance}
Suppose Assumptions~\ref{ass:initial_condition}, \ref{ass:drift}, \ref{ass:sigma} and~\ref{ass:sigma_0}, the regime $\kappa \leq \kappa_{N,n}$ and the restriction $N\leq C'\,n$.
One has, uniformly in $\theta\in\Theta(\kappa)$,
\[
\frac{1}{\bar{V}^N} \, \bigg\| \sum_{m=1}^n \EP\big[(\xi^{N,n}_m)^2\mid \calF_{t_{m-1}} \big]\ -\ V^N\ \bigg\|_{L^1} \leq C\,(1+N\,n^{-1/2})\, n^{-1/2}.
\]
\end{lemma}
\smallskip
The rate of convergence in Lemma~\ref{lem:cond_variance} is stated in a particular way to be applied in the proof of Proposition~\ref{prop:clt_joint}.
A more general form is given in its proof.

\begin{lemma}\label{lem:lyapunov}
For all $N \geq 2$, $n \geq 1$ and $\theta \in \Theta(\kappa)$ with $\kappa\leq\kappa_{N,n}$, under the restriction $N\leq C'\,n$,
\[
\sum_{m=1}^n \EP\left[\left(\xi^{N,n}_m\right)^4\right] \leq C\, \big(N^{-4}+\kappa^8\big)\, n^{-1}.
\]
Consequently, under the joint regime condition~\eqref{eq:joint_regime}, the array $\chi^{N,n}_m = \xi^{N,n}_m/\sqrt{\bar{V}^N}$ satisfies the Lindeberg condition \eqref{eq:CLB_condition}.
\end{lemma}

\begin{proof}[Proof of Proposition~\ref{prop:clt_joint}]

We first reduce the uniform statement to a convergence in distribution along sequences of coefficients. 
For every $n\geq1$, the supremum over the coefficient class is bounded by $1$, so there exists $\theta_n=(b_n,\sigma_n,\sigma_{0,n})\in \Theta(\kappa_{N_n,n})$ whose Kolmogorov distance  
\[
\sup_{x\in \R}\big|\PP^{N_n}_{\theta_n}(M^{N_n,n}\leq x) - \Phi(x)\big|
\]
is larger than this supremum minus $1/n$. 
It is therefore enough to prove that, for every such sequence $(\theta_n)_{n\geq1}$, $M^{N_n,n}$ converges in distribution to $\calN(0,1)$ under $\PP^{N_n}_{\theta_n}$. 
Indeed, since $\Phi$ is continuous, this convergence implies that the Kolmogorov distance tends to $0$ \cite[Lemma~2.11]{vanderVaart1998}. 
We fix such a sequence for the rest of the proof. 
Throughout the proof, $N=N_n$, and $\PP^N_{\theta_n}$ and $\E_{\PP^N_{\theta_n}}$ denote the law on $\calC^{N_n}$ of the system with coefficients $\theta_n$ and the corresponding expectation.
The norms $\|\cdot\|_{L^p}$ are those of $L^p(\PP^N_{\theta_n})$, and $\bar{V}^N=\E_{\PP^N_{\theta_n}}[V^N]$. 
The constants of Lemmas~\ref{lem:cons_est_quad_var}, \ref{lem:relative_consistency}, \ref{lem:drift_remainder}, \ref{lem:K_moments}, \ref{lem:cond_variance} and~\ref{lem:lyapunov} depend on the coefficients only through the uniform constants $L$ and $\underline\sigma$.
They therefore apply along $(\theta_n)_{n\geq1}$ with constants independent of $n$.

The proof proceeds in three steps. 
We first expand the off-diagonal products $\Delta^n_mX^i\, \Delta^n_mX^j$ by the It\^o formula and write $\sqrt{n} \,(F^{N,n}-F^N)$ as the sum of a square-integrable martingale difference array $(\xi^{N,n}_m)_{1\leq m\leq n}$ and of a drift remainder $\sqrt{n}\,R^{N,n}$, the latter being negligible after normalisation by $\sqrt{\bar{V}^N}$ by Lemma~\ref{lem:drift_remainder}. 
This is the only place where the condition $N=o(n^{1/2})$ is used, and Remark~\ref{rem:sharpness_N} shows that it cannot be dispensed with in general. 
We then apply the martingale central limit theorem of \cite[Theorem 35.12]{billingsley2012probability} to the normalized array $\chi^{N,n}_m=\xi^{N,n}_m/\sqrt{\bar{V}^N}$.
The conditional variance condition \eqref{eq:N_condition} is verified with $\eta^2=1$ by combining Lemmas~\ref{lem:cond_variance} and~\ref{lem:relative_consistency}--\textit{(i)}, and the Lindeberg condition \eqref{eq:CLB_condition} follows from the Lyapunov estimate of order $4$ of Lemma~\ref{lem:lyapunov}. 
Normalising by the deterministic quantity $\bar{V}^N$ before applying the limit theorem is not a matter of convenience. 
Indeed, under the local alternatives, one has $\bar{V}^N\asymp N^{-2} \to 0$, so that the conditional variance of the unnormalized array degenerates to $0$ in the joint regime and the resulting statement would be void. 
The third step replaces $\bar{V}^N$ by the observable estimator $V^{N,n}$, using Lemma~\ref{lem:relative_consistency}--\textit{(ii)} together with Slutsky's lemma \cite[Lemma~2.8]{vanderVaart1998}.
\smallskip

\textit{Step 1.} 
Recall $\bar{V}^N = \E_{\PP^N_{\theta_n}}[V^N]$ and the scalar triangular array
\[
\chi^{N,n}_m \coloneqq \frac{\xi^{N,n}_m}{\sqrt{\bar{V}^N}}, \qquad \xi^{N,n}_m = \frac{2\sqrt{n}}{N(N-1)} \sum_{i\neq j} \int_{I_m} \left(X^i_s - X^i_{t_{m-1}} \right) \d M^j_s, \qquad m=1,\dots,n.
\]
The integrands are continuous and $\FF$-adapted. 
The conditional It\^o isometry of \textit{Step 2} of the proof of Lemma~\ref{lem:cond_variance}, combined with the moment bounds of Lemmas~\ref{lem:c_increments} and~\ref{lem:K_moments}, shows that they are square integrable with respect to the brackets of the martingales $M^j$ on $I_m$. 
Each stochastic integral over $I_m$ is therefore the increment of a square-integrable martingale.
Consequently, $\xi^{N,n}_m$ is $\calF_{t_m}$-measurable and square integrable, and its conditional expectation given $\calF_{t_{m-1}}$ vanishes. 
Hence $(\xi^{N,n}_m)_{1\leq m\leq n}$ is a square-integrable martingale difference array with respect to the filtration $(\calF_{t_m})_{m=0,\dots,n}$, and we have the exact identity
\begin{equation}\label{eq:selfnorm_decomp}
\sqrt{\frac{n}{\bar{V}^N}} \left(F^{N,n} - F^N\right) = \sum_{m=1}^n \chi^{N,n}_m + \sqrt{\frac{n}{\bar{V}^N}} \, R^{N,n}.
\end{equation}
By Lemma~\ref{lem:drift_remainder} and the lower bound on $\bar{V}^N$ of Lemma~\ref{lem:v_two_sided}, 
\[
\sqrt{\frac{n}{\bar{V}^N}} \ \Big\|R^{N,n}\Big\|_{L^1} \leq C\, \frac{N}{\sqrt{n}} \xrightarrow[n\to\infty]{} 0.
\]
This term therefore converges to $0$ in $\PP^N_{\theta_n}$-probability.
This is the only place where the condition $N=o(n^{1/2})$ is needed.
\smallskip

\textit{Step 2.}
We now show that the martingale part $\sum_{m=1}^n \chi^{N,n}_m$ converges in distribution to $\calN(0,1)$.
We apply the central limit theorem for martingale difference arrays \cite[Theorem~35.12]{billingsley2012probability}, in which the probability space is allowed to vary with $n$.
This is the situation here, since the $n$-th row lives on $\calC^{N_n}$ and is considered under a measure depending on $n$.
In the notation of this theorem, we set $Y_{n1}=0$ and $\calG_{n1}=\calF_{t_0}$, then $Y_{n,m+1}=\chi^{N,n}_m$ and $\calG_{n,m+1}=\calF_{t_m}$ for $m=1,\dots,n$, and finally $Y_{nk}=0$ and $\calG_{nk}=\calF_{t_n}$ for $k>n+1$.
The shift of one index accounts for the fact that the theorem takes the initial $\sigma$-field to be trivial, whereas $\calF_{t_0}$ carries the initial condition.
By Step~1, $(Y_{nk})_{k\geq1}$ is a square-integrable martingale difference sequence with respect to $(\calG_{nk})_{k\geq1}$.
Only finitely many $Y_{nk}$ are nonzero, so that the two series of the theorem are finite sums.
The sum of its conditional variances is the left-hand side of \eqref{eq:N_condition} below.
The theorem therefore yields the convergence in distribution of $\sum_{m=1}^n\chi^{N,n}_m$ to $\calN(0,1)$ under $\PP^N_{\theta_n}$, provided the following two conditions hold.
The conditional variance condition is, in $\PP^N_{\theta_n}$-probability,
\begin{equation}\label{eq:N_condition}
\sum_{m=1}^n \E_{\PP^N_{\theta_n}}\left[(\chi^{N,n}_m)^2 \mid \calF_{t_{m-1}} \right] \xrightarrow[n\to\infty]{} 1,
\tag{N}
\end{equation}
and the Lindeberg condition is, for every $\varepsilon>0$,
\begin{equation}\label{eq:CLB_condition}
\sum_{m=1}^n \E_{\PP^N_{\theta_n}}\left[(\chi^{N,n}_m)^2 \bm{1}_{\{|\chi^{N,n}_m| \geq \varepsilon\}} \right] \xrightarrow[n\to\infty]{} 0.
\tag{L}
\end{equation}
We verify the condition \eqref{eq:N_condition} through the splitting
\begin{equation}\label{eq:split_N_condition}
\sum_{m=1}^n \E_{\PP^N_{\theta_n}}\left[\left(\chi^{N,n}_m\right)^2 \, \middle|\, \calF_{t_{m-1}} \right] = \frac{1}{\bar{V}^N} \left(\sum_{m=1}^n \E_{\PP^N_{\theta_n}}\left[\left(\xi^{N,n}_m\right)^2 \, \middle|\, \calF_{t_{m-1}} \right] - V^N\right) + \frac{V^N}{\bar{V}^N}.
\end{equation}
By Lemma~\ref{lem:cond_variance}, the $L^1(\PP^N_{\theta_n})$-norm of the first term is bounded by $C\,(1+N n^{-1/2})\,n^{-1/2}$, which tends to $0$ under the condition $N=o(n)$. 
By Lemma~\ref{lem:relative_consistency}--\textit{(i)}, the $L^1(\PP^N_{\theta_n})$-distance between the second term and $1$ tends to $0$ since $N\to\infty$. 
By the triangle inequality, the left-hand side of \eqref{eq:split_N_condition} converges to $1$ in $L^1(\PP^N_{\theta_n})$, hence in probability, which is \eqref{eq:N_condition}.

We verify \eqref{eq:CLB_condition} through the Lyapunov condition of order $4$.
Fix $\varepsilon>0$.
Since $x^2\bm{1}_{\{|x|\geq\varepsilon\}} \leq x^4/\varepsilon^2$ for every real $x$, we get
\[
\sum_{m=1}^n \E_{\PP^N_{\theta_n}}\Big[(\chi^{N,n}_m)^2 \bm{1}_{\{|\chi^{N,n}_m| \geq \varepsilon\}}\Big] \leq \frac{1}{\varepsilon^2(\bar{V}^N)^{2}} \sum_{m=1}^n \E_{\PP^N_{\theta_n}}\Big[\big|\xi^{N,n}_m\big|^4\Big].
\]
Since $\theta_n\in\Theta(\kappa_{N,n})$ and $N\leq n$ for $n$ large enough, Lemma~\ref{lem:lyapunov} applies with $\kappa=\kappa_{N,n}$.
Together with the lower bound $\bar{V}^N\geq c\,N^{-2}$ of Lemma~\ref{lem:v_two_sided} and the identity $N^4\kappa_{N,n}^8=n^{-2}$, it bounds the right-hand side by $C\,\varepsilon^{-2}\,(1+n^{-2})\,n^{-1}$, which tends to $0$.
This is \eqref{eq:CLB_condition}.
Theorem~35.12 of \cite{billingsley2012probability} therefore applies with $\eta=1$, and under $\PP^N_{\theta_n}$
\begin{equation*}
    \sum_{m=1}^n\chi^{N,n}_m \xrightarrow[n\to\infty]{\calL} \calN(0,1).
\end{equation*}
Set $\bar M^{N,n} \coloneqq \sqrt{n/\bar{V}^N}\,\big(F^{N,n} - F^N\big)$.
By \eqref{eq:selfnorm_decomp}, Step~1 and Slutsky's lemma \cite[Lemma~2.8]{vanderVaart1998}, $\bar M^{N,n}$ converges in distribution to $\calN(0,1)$ under $\PP^N_{\theta_n}$.
\smallskip

\textit{Step 3.} 
The final step replaces the deterministic normalizer $\bar{V}^N$ by the observable estimator $V^{N,n}$.
Since $\theta_n\in\Theta(\kappa_{N,n})$ and $N=o(n)$, Lemma~\ref{lem:relative_consistency}--\textit{(iii)} gives
\begin{equation}\label{eq:conv_VNn_vN}
\frac{V^{N,n}}{\bar{V}^N} \xrightarrow[n\to\infty]{\PP^N_{\theta_n}} 1.
\end{equation}

On the event $\{V^{N,n} / \bar{V}^N>1/2\}$, the estimator $V^{N,n}$ is positive and the definition of $M^{N,n}$ gives $M^{N,n}=(V^{N,n} / \bar{V}^N)^{-1/2} \,\bar M^{N,n}$. 
Consequently, we have the exact identity on the whole space $\calC^N$,
\begin{equation}\label{eq:final_rescaling}
M^{N,n} = \big(\frac{V^{N,n}}{\bar{V}^N} \vee \frac12\big)^{-1/2} \,\bar M^{N,n} + D^{N,n}, \qquad D^{N,n} \coloneqq \Big(M^{N,n} - \big(\frac{V^{N,n}}{\bar{V}^N} \vee \frac12\big)^{-1/2} \,\bar M^{N,n}\Big)\bm{1}_{\big\{ V^{N,n} / \bar{V}^N \leq 1/2\}}.
\end{equation}
The map $x\mapsto(x\vee\frac12)^{-1/2}$ is continuous on $\R$ and equals $1$ at $x=1$. 
By \eqref{eq:conv_VNn_vN} and the continuous mapping theorem \cite[Theorem~2.3]{vanderVaart1998}, the prefactor in \eqref{eq:final_rescaling} converges to $1$ in probability. 
The variable $D^{N,n}$ vanishes outside the event $\{V^{N,n} / \bar{V}^N \leq1/2\}$, whose probability is bounded by that of $\{|V^{N,n} / \bar{V}^N - 1|\geq1/2\}$ and therefore tends to $0$ by \eqref{eq:conv_VNn_vN}. 
Hence $D^{N,n}$ converges to $0$ in probability. 
Since convergence in probability to a constant is equivalent to convergence in distribution to this constant \cite[Theorem~2.7]{vanderVaart1998}, Slutsky's lemma \cite[Lemma~2.8]{vanderVaart1998} applies to the product and then to the sum in \eqref{eq:final_rescaling}. 
It yields that $M^{N,n}$ converges in distribution to $Z\sim\calN(0,1)$ under $\PP^N_{\theta_n}$, which concludes the proof of Proposition~\ref{prop:clt_joint}.
\end{proof}

\subsection{Proofs of \texorpdfstring{the estimates}{the estimates}}\label{sec:proofs_estimates}

\begin{proof}[Proof of Lemma~\ref{lem:moments_uniforme}]
Fix $N\geq2$, $\theta=(b,\sigma,\sigma_0)\in\Theta$ and $q\in[2,p]$.
Each coefficient $f\in\{b,\sigma,\sigma_0\}$ has linear growth, $|f(t,x,\mu)|\leq|f(t,0,\delta_0)|+|f|_{\Lip}\,\big(|x|+\mathcal W_2(\mu,\delta_0)\big)\leq L\,\big(1+|x|+\mathcal W_2(\mu,\delta_0)\big)$.
For $R>0$, let $\tau_R=\inf\{t\in[0,1] : \max_{1\leq j\leq N}|X^j_t|\geq R\}$, with $\inf\emptyset=1$, and
\[
\varphi_R(t)=\max_{1\leq j\leq N}\Big\|\sup_{s\leq t\wedge\tau_R}\big|X^j_s\big|\Big\|_{L^q}, \qquad t\in[0,1],
\]
which is finite, since $\sup_{s\leq t\wedge\tau_R}|X^j_s|\leq R+|X^j_0|$, and non-decreasing.
The bound \eqref{eq:W_exchangeability} applied to the vector $(\mathbf 1_{\{u\leq\tau_R\}}X^j_u)_{1\leq j\leq N}$ gives $\|\mathbf 1_{\{u\leq\tau_R\}}\mathcal W_2(\mu^N_u,\delta_0)\|_{L^q}\leq\varphi_R(u)$, without any dependence on $N$.
Hence $\|\mathbf 1_{\{u\leq\tau_R\}}f(u,X^i_u,\mu^N_u)\|_{L^q}\leq L\,(1+2\varphi_R(u))$ for every $i$ and every $f\in\{b,\sigma,\sigma_0\}$.
We bound $\sup_{s\leq t\wedge\tau_R}|X^i_s|$ by $|X^i_0|$ plus the three terms of \eqref{eq:particle_system} stopped at $\tau_R$.
The Minkowski inequality for the drift term, and the Burkholder-Davis-Gundy inequality followed by the Minkowski inequality in $L^{q/2}$ for the two stochastic integrals, give
\[
\Big\|\sup_{s\leq t\wedge\tau_R}\big|X^i_s\big|\Big\|_{L^q} \leq \|X^i_0\|_{L^q} + L\int_0^t\big(1+2\varphi_R(u)\big)\,\d u + 2\,C_q\,L\,\Big(\int_0^t\big(1+2\varphi_R(u)\big)^2\,\d u\Big)^{\frac12},
\]
where $C_q$ is the constant of the Burkholder-Davis-Gundy inequality at order $q$.
Since $\|X^i_0\|_{L^q}\leq\|X^1_0\|_{L^p}$, taking the maximum over $i$, squaring and applying the Cauchy-Schwarz inequality to the drift term give
\[
\varphi_R(t)^2\leq C\,\Big(1+\|X^1_0\|_{L^p}^2+\int_0^t\varphi_R(u)^2\,\d u\Big), \qquad t\in[0,1],
\]
with $C$ depending only on $q$ and $L$.
The Gronwall lemma yields $\varphi_R(1)^2\leq C\,(1+\|X^1_0\|_{L^p}^2)\,e^C$.
The paths of $\bm X$ are continuous, so $\tau_R=1$ for $R$ large enough, depending on the path, and the monotone convergence theorem gives the same bound for $\max_i\|\sup_{t\in[0,1]}|X^i_t|\|_{L^q}$.
This bound depends only on $q$, $L$ and $\mu_0$, and not on $N$ or $\theta$.
\end{proof}

\begin{proof}[Proof of Lemma~\ref{lem:moment_bounds}]
Fix the coefficients $\theta=(b, \sigma, \sigma_0) \in \Theta$.
Under Assumptions~\ref{ass:drift},~\ref{ass:sigma} and~\ref{ass:sigma_0}, Lemma~\ref{lem:moments_uniforme} provides the uniform $L^p(\PP^N_\theta)$ bound
\begin{equation*}
     \Big\|\sup_{t \in [0,1]}\left|X^1_t\right|\Big\|_{L^p} \leq C\left(1+\|X^1_0\|_{L^p} \right).
\end{equation*}

\textit{(i)} Decompose 
\[
X^1_t - X^1_s = \int_s^t b(u,X^1_u, \mu^N_u)\, \d u + \int_s^t \sigma(u,X^1_u, \mu^N_u)\, \d B^1_u + \int_s^t \sigma_0(u,X^1_u, \mu^N_u)\, \d B^0_u.
\]
The drift term satisfies 
\[
\bigg\|\int_s^t b(u,X^1_u, \mu^N_u)\, \d u\bigg\|_{L^p} \lesssim |t-s|,
\]
by the linear growth of $b$ (by Assumption~\ref{ass:drift}) and the uniform $L^p$ bound in Lemma~\ref{lem:moments_uniforme}.
For the martingale term, the Burkholder--Davis--Gundy inequality yields
\begin{equation*}
    \EP\left[\left|\int_s^t \sigma(u,X^1_u, \mu^N_u)\, \d B^1_u\right|^p\right] \lesssim \EP\left[\left(\int_s^t \left|\sigma(u,X^1_u, \mu^N_u)\right|^2\, \d u\right)^{p/2} \right] \lesssim |t-s|^{p/2},
\end{equation*}
where the last bound uses the linear growth of $\sigma$, the uniform $L^p$ bound in Lemma~\ref{lem:moments_uniforme}, and Jensen's inequality.
The same argument applies to $\sigma_0$ and completes the proof of \textit{(i)}.
\medskip
    
\textit{(ii)} The first bound follows immediately from~\textit{(i)} applied with $s = t_{m-1}$, $t = t_m$, since $\Delta^n_m X^i = X^i_{t_m} - X^i_{t_{m-1}}$ for $i=1,...,N$.

For the second one, the Cauchy--Schwarz inequality and the first bound at order $2q\leq p$ give, for all $i\neq j$,
\[
\big\|\Delta^n_m X^i\, \Delta^n_m X^j\big\|_{L^q} \leq \big\|\Delta^n_m X^i\big\|_{L^{2q}}\, \big\|\Delta^n_m X^j\big\|_{L^{2q}} \leq C\,n^{-1},
\]
and the triangle inequality over the $N(N-1)$ pairs $i\neq j$ yields $\|g_m\|_{L^q}\leq C\,N(N-1)\,n^{-1}$.
\medskip

\textit{(iii)} Since $c^{ij}_t = \sigma_0(t,X^i_t, \mu^N_t)\, \sigma_0(t,X^j_t, \mu^N_t) + \sigma(t,X^i_t, \mu^N_t)^2\, \delta_{ij}$,
\begin{align*}
\left|c^{ij}_t-c^{ij}_s\right| &\leq \left|\sigma_0(t,X^i_t, \mu^N_t) - \sigma_0(s,X^i_s, \mu^N_s)\right|\,  \left|\sigma_0(t,X^j_t, \mu^N_t)\right| \\
& \quad + \left|\sigma_0(t,X^j_t, \mu^N_t) - \sigma_0(s,X^j_s, \mu^N_s)\right|\,  \left|\sigma_0(s,X^i_s, \mu^N_s)\right| \\
& \quad + \left|\sigma(t,X^i_t, \mu^N_t) - \sigma(s,X^i_s, \mu^N_s)\right|\, \left(\left|\sigma(t,X^i_t, \mu^N_t)\right| +\left|\sigma(s,X^i_s, \mu^N_s)\right|\right)\, \delta_{ij}.
\end{align*}
By the Cauchy--Schwarz inequality,
\begin{align*}
\big\|c^{ij}_t-c^{ij}_s\big\|_{L^q} &\leq \big\|\sigma_0(t,X^i_t, \mu^N_t) - \sigma_0(s,X^i_s, \mu^N_s)\big\|_{L^{2q}} \, \big\|\sigma_0(t,X^j_t, \mu^N_t)\big\|_{L^{2q}} \\
& \quad + \big\|\sigma_0(t,X^j_t, \mu^N_t) - \sigma_0(s,X^j_s, \mu^N_s)\big\|_{L^{2q}} \, \big\|\sigma_0(s,X^i_s, \mu^N_s)\big\|_{L^{2q}} \\
& \qquad + \big\|\sigma(t,X^i_t, \mu^N_t) - \sigma(s,X^i_s, \mu^N_s)\big\|_{L^{2q}} \, \big\|\sigma(t,X^i_t, \mu^N_t) + \sigma(s,X^i_s, \mu^N_s)\big\|_{L^{2q}} \, \delta_{ij}.
\end{align*}
On the right-hand side, the second factor of each term is bounded by a constant $C(L)$ uniformly in $\theta\in \Theta$, by the linear growth of $\sigma\in \calS$ and $\sigma_0\in \calS_0$ (controlled by $L$) combined with Lemma~\ref{lem:moments_uniforme}.
For the first factor of each term, let $f\in\{b,\sigma,\sigma_0\}$.
Assumptions~\ref{ass:drift},~\ref{ass:sigma} and~\ref{ass:sigma_0} yield
\begin{align*}
\left|f(t,X^i_t, \mu^N_t) - f(s,X^i_s, \mu^N_s)\right| &\leq |f|_{\Lip}\left(\left|X^i_t-X^i_s\right| + \mathcal{W}_2(\mu^N_t, \mu^N_s) \right) \\
& \quad + |f|_{1/2}\left(1+\left|X^i_s\right|+\mathcal{W}_2(\mu^N_s,\delta_0)\right) |t-s|^\frac{1}{2}.
\end{align*}
Moreover, \eqref{eq:W_exchangeability} implies
\[
\big\|\mathcal{W}_2(\mu^N_t, \mu^N_s)\big\|_{L^{2q}} \leq \max_{i=1,...,N} \big\|X^i_t -  X^i_s\big\|_{L^{2q}}, \qquad \big\|\mathcal{W}_2(\mu^N_s,\delta_0)\big\|_{L^{2q}} \leq \max_{i=1,...,N} \big\|X^i_s\big\|_{L^{2q}},
\]
and the last quantity is bounded by Lemma~\ref{lem:moments_uniforme}, since $2q\leq p$.
Combining these bounds with~\textit{(i)} yields, for every $f\in\{b,\sigma,\sigma_0\}$,
\[
\big\|f(t,X^i_t, \mu^N_t) - f(s,X^i_s, \mu^N_s)\big\|_{L^{2q}} \leq C\,|t-s|^{1/2}.
\]
Only the cases $f=\sigma$ and $f=\sigma_0$ are needed here, and the case $f=b$ is used in the proofs of Lemmas~\ref{lem:drift_remainder} and~\ref{lem:cond_variance}.
\smallskip
For each result, the constant $C$ does not depend on the coefficient $\theta\in \Theta$.
Taking the supremum in $\theta\in \Theta$ concludes the proof of \textit{(iii)}.
Finally, $g(t)-g(s)=\sum_{i\neq j}(c^{ij}_t-c^{ij}_s)$ for $s,t\in[0,1]$.
The triangle inequality in $L^q$ over the $N(N-1)$ pairs $i\neq j$ and the bound above give $\|g(t)-g(s)\|_{L^q}\leq C\,N(N-1)\,|t-s|^{1/2}$ for every $q\in[2,\tfrac p2]$.
\end{proof}

\begin{proof}[Proof of Lemma~\ref{lem:c_increments}]
By \eqref{eq:def_S0_kappa}, $\sigma_0=\kappa\,\rho$ for some $\rho\in\calS_0$, and we write $\rho^i_s=\rho(s,X^i_s,\mu^N_s)$.
By \eqref{eq:def_vs}, $c^{ii}_s=(\sigma^i_s)^2+\kappa^2(\rho^i_s)^2$ and $c^{ik}_s=\kappa^2\rho^i_s\rho^k_s$ for $i\neq k$.
Since $\theta\in\Theta(\kappa)\subset\Theta$, Lemmas~\ref{lem:moments_uniforme} and~\ref{lem:moment_bounds} apply under $\PP^N_\theta$.
The linear growth of $\sigma$ and $\rho$, Lemma~\ref{lem:moments_uniforme} at order $2q\leq p$ and \eqref{eq:W_exchangeability} give $\|\sigma^i_s\|_{L^{2q}}+\|\rho^i_s\|_{L^{2q}}\leq C$, and the Cauchy-Schwarz inequality yields the first two bounds.
For the increments, $|s-t_{m-1}|\leq 1/n$, and the estimates of the proof of Lemma~\ref{lem:moment_bounds}--\textit{(iii)}, applied to $\sigma$ and $\rho$, give
\[
\big\|\sigma^i_s-\sigma^i_{t_{m-1}}\big\|_{L^{2q}}+\big\|\rho^i_s-\rho^i_{t_{m-1}}\big\|_{L^{2q}}\leq C\,n^{-1/2}.
\]
Writing $\rho^i_s\rho^k_s-\rho^i_{t_{m-1}}\rho^k_{t_{m-1}}=(\rho^i_s-\rho^i_{t_{m-1}})\,\rho^k_s+\rho^i_{t_{m-1}}\,(\rho^k_s-\rho^k_{t_{m-1}})$, and similarly for $(\sigma^i_s)^2$, the Cauchy-Schwarz inequality bounds both differences by $C\,n^{-1/2}$ in $L^q$, for all $i,k$.
Multiplying by $\kappa^2\leq1$ gives the last two bounds, with $C$ independent of $\kappa$ and $\theta$.
\end{proof}

\begin{proof}[Proof of Lemma~\ref{lem:v_two_sided}]
Fix $\kappa\in[0,1]$ and $\theta\in\Theta(\kappa)$, and write $\sigma_0=\kappa\,\rho$ with $\rho\in\calS_0$.
The decomposition \eqref{eq:VN_decomposition} of $V^N$ only uses the form \eqref{eq:def_vs} of $c_t$, so it holds with $\kappa_{N,n}$ replaced by $\kappa$.
Its three terms are nonnegative, and $V^{N,(3)}\geq \underline\sigma^4$ by Assumption~\ref{ass:sigma}.
Hence $V^N\geq 2\,\underline\sigma^4\,N^{-1}(N-1)^{-1}\geq 2\,\underline\sigma^4\,N^{-2}$ almost surely, which gives the lower bound.
For the upper bound, the Cauchy-Schwarz inequality and Lemma~\ref{lem:c_increments} with $q=2$ give $\EP\big[|c^{ik}_t\,c^{jl}_t|\big]\leq C\,\kappa^{2(\mathbf 1_{\{i\neq k\}}+\mathbf 1_{\{j\neq l\}})}$.
In the sum \eqref{eq:def_V^N}, there are $N(N-1)$ quadruples with $i=k$ and $j=l$, at most $2N^3$ with exactly one of these two equalities, and at most $N^4$ with none.
Since $N-1\geq N/2$, this gives
\[
\bar{V}^N\leq \frac{2\,C}{N^2(N-1)^2}\,\big(N^2+N^3\kappa^2+N^4\kappa^4\big)\leq C\,\big(N^{-2}+N^{-1}\kappa^2+\kappa^4\big),
\]
and the upper bound follows from $N^{-1}\kappa^2\leq\frac12\,(N^{-2}+\kappa^4)$.
Finally, if $\kappa\leq\kappa_{N,n}$, then $\kappa^4\leq\kappa_{N,n}^4=N^{-2}n^{-1}\leq N^{-2}$, so that $\bar{V}^N\asymp N^{-2}$.
\end{proof}

\subsection{Proof of Lemma~\ref{lem:cons_est_quad_var}}

\begin{proof}[Proof of Lemma~\ref{lem:cons_est_quad_var}]

\textit{Step 1.} For $i\neq j$, and every $m=1,...,n$,
\[
\Delta_m^n X^i \, \Delta_m^n X^j = \int_{t_{m-1}}^{t_m} \,(X^i_s - X^i_{t_{m-1}})\, \d X^j_s + \int_{t_{m-1}}^{t_m} \,(X^j_s - X^j_{t_{m-1}})\, \d X^i_s + \int_{t_{m-1}}^{t_m} \,c^{ij}_s\, \d s.
\]
Set $e_m = g_m - \int_{t_{m-1}}^{t_m} g(s)\d s$.
By symmetry of the index $i \leftrightarrow j$,
\[
e_m = 2\sum_{i\ne j} \int_{t_{m-1}}^{t_m}(X^i_s - X^i_{t_{m-1}})\, \d X^j_s.
\]
Writing $\d X^j_t = b^j_t\, \d t + \d M^j_t$ where $b^j_t = b(t,X^j_t, \mu^N_t)$ and
\[
M^j_t = \int_0^t \sigma(s,X^j_s, \mu^N_s) \d B^j_s + \int_0^t \sigma_0(s,X^j_s, \mu^N_s) \d B^0_s,
\]
with $\d \langle M^i,M^j \rangle_t = c^{ij}_t\d t$ gives the decomposition $e_m = e_m^{\mathrm{mart}} + e_m^{\mathrm{drift}}$.\smallskip

\textit{Step 2.} Each $e_m^{\mathrm{mart}}$ is a martingale increment w.r.t. $\calF_{t_m}$.
By the Itô isometry, for every $m=1,...,n$,
\[
\EP\left[\left(e_m^{\mathrm{mart}} \right)^2\right] = 4\sum_{(i,j),(k,l)} \EP\left[\int_{t_{m-1}}^{t_m}(X^i_s - X^i_{t_{m-1}})(X^{k}_s - X^{k}_{t_{m-1}})\,c^{jl}_s\, \d s\right].
\]
Cauchy–Schwarz, Lemma~\ref{lem:moment_bounds}--\textit{(i)} with $q=4$, and the $L^2(\PP^N_\theta)$ bound on $c^{jl}_s$ imply 
\[
\EP\left[\left(e_m^{\mathrm{mart}} \right)^2\right] \leq C\,N^2(N-1)^2\, n^{-2}.
\]
The $L^2$--orthogonality of the $e_m^{\mathrm{mart}}$ yields
\[
\EP\left[\left(\sum_{m=1}^n e_m^{\mathrm{mart}} \right)^2\right] = \sum_{m=1}^n \EP\left[\left(e_m^{\mathrm{mart}} \right)^2\right] \leq C\,N^2(N-1)^2\, n^{-1}.
\]
\smallskip

\textit{Step 3.} For each $m=1,...,n$, Cauchy-Schwarz implies $\|e_m^{\mathrm{drift}}\|_{L^2} \leq C\,N(N-1)\,n^{-3/2}$.
Hence, 
\[
\Big\|\sum_{m=1}^n e_m^{\mathrm{drift}} \Big\|_{L^2} \leq C\,N(N-1)\, n^{-1/2}.
\]
Applying the triangle inequality and dividing by $N(N-1)$, we obtain
\begin{equation*}
\begin{aligned}
\big\|F^{N,n} - F^N\big\|_{L^2} & \leq \frac{1}{N(N-1)} \,  \Big\|\sum_{m=1}^n g_m - \int_0^1 g(s)\d s \Big\|_{L^2} \\
& \leq \frac{1}{N(N-1)} \,  \left( \Big\|\sum_{m=1}^n e_m^{\mathrm{drift}} \Big\|_{L^2} + \Big\|\sum_{m=1}^n e_m^{\mathrm{mart}} \Big\|_{L^2} \right) \\
& \leq C\, n^{-1/2},
\end{aligned}
\end{equation*}
where $C$ is independent of $N$.
The right-hand side does not depend on $\theta$, hence the result by taking the supremum.
\end{proof}
\medskip

\medskip

\subsection{Proofs of intermediate results for Theorem~\ref{thm:test_local_alternative}}\label{sec:proofs_results_optimality}

For $t\in[t_{m-1},t_m)$, $m=1,\dots,n$, we define the non-anticipative drift $\bar b_n(t,\bm X)\in \R^N$ by requiring that its $i$-th coordinate be $b(t,X^i_{t_{m-1}},\mu^N_{t_{m-1}})$, that is, the drift of \eqref{eq:particle_system} with state and empirical measure frozen at the last grid point.
We extend the notation of Section~\ref{subsec:statistical_model} to this drift.
For $\theta=(b,\sigma,\sigma_0)\in\Theta_{\mathrm{cst}}$, we denote by $\bar\PP^{N,n}_\theta$ the law on $(\calC^N,\calF)$ of the solution of \eqref{eq:particle_system} with coefficients $\theta$ in which $b(t,X^i_t,\mu^N_t)$ is replaced by the $i$-th coordinate of $\bar b_n(t,\bm X)$, with initial law $\mu_0^{\otimes N}$.
Its existence and uniqueness are established in Step~2 of the proof of Lemma~\ref{lem:euler_reduction}.
We introduce the notation $\mu^N_x =  N^{-1} \sum_{j=1}^N \delta_{x^j}$ for $x\in \R^N$.

\smallskip

\begin{proof}[Proof of Lemma~\ref{lem:LAN}]

We first check that $\Lambda_n$ is a well-defined real random variable, whose exponential is the density of the alternative $\PP^N_{\vartheta_n}$ with respect to the null $\PP^N_{\vartheta^0_n}$ on $\calF^{\,n}_n$. 
The map sending the observations $(\bm X_{m/n})_{0\leq m\leq n}$ to the initial value and the increments $(\bm X_0,\Delta^n_1\bm X,\ldots,\Delta^n_n\bm X)$ is a linear bijection, so both generate $\calF^{\,n}_n$.
With $b \equiv 0$ and constant coefficients, the initial value has law $\mu_0^{\otimes N}$ under both measures and is independent of the increments.
The increments are i.i.d. centered Gaussian vectors, with covariance $n^{-1} \sigma_n^2I_N$ under the null and $n^{-1}(\sigma_n^2I_N + \sigma_{0,n}^2 A_N)$ under the alternative.
Both matrices are positive definite since $\sigma_n^2 \geq \underline\sigma^2 >0$.
The two restrictions to $\calF^{\,n}_n$ are therefore mutually absolutely continuous, with no singular part.

Let $\sigma_0\in\R$ be a constant. 
The matrix $A_N=\bm 1\bm 1^\top$ has eigenvalue $N$ on $\mathrm{span}(\bm 1)$ and $0$ on its orthogonal complement.
Therefore $\sigma_n^2I_N + \sigma_0^2A_N$ has the eigenvalue $\sigma_n^2+N\sigma_0^2$ with multiplicity one and the eigenvalue $\sigma_n^2$ with multiplicity $N-1$, which gives
\[\det\big(\sigma_n^2I_N + \sigma_0^2A_N\big) = \sigma_n^{2(N-1)} \big(\sigma_n^2+N\sigma_0^2\big), \qquad\big(\sigma_n^2I_N + \sigma_0^2A_N\big)^{-1} = \frac{1}{\sigma^2_n}I_N - \frac{\sigma_0^2}{\sigma_n^2(\sigma_n^2 + N\sigma_0^2)}A_N.\]
We apply this with $\sigma_0 = \sigma_{0,n}$ and set $\varepsilon_n \coloneqq N\sigma_{0,n}^2 / \sigma_n^2$.
The factors $n^{-N}$ of the determinants cancel, so we obtain
\[
\Lambda_n = -\frac{n}{2} \log(1+\varepsilon_n) + \frac{\sigma_{0,n}^2}{2n^{-1}\sigma_n^2\big(\sigma_n^2+N\sigma_{0,n}^2\big)} \sum_{m=1}^n\big(\bm 1^\top\Delta^n_m\bm X\big)^2.
\]
Under $\PP^N_{\vartheta^0_n}$, the variables $\bm 1^\top\Delta^n_m\bm X$, $m=1, \dots,n$, are i.i.d. with law $\calN(0,n^{-1}N\sigma_n^2)$.
The variables $w_m \coloneqq (\bm 1^\top\Delta^n_m\bm X)^2 / (n^{-1}N\sigma_n^2)$ are thus i.i.d. with law $\chi^2_1$, and the previous display becomes
\begin{equation}\label{eq:Lambda_exact}
\Lambda_n = -\frac{n}{2} \log(1+\varepsilon_n) + \frac{\varepsilon_n}{2(1+\varepsilon_n)} \sum_{m=1}^n w_m.
\end{equation}
Neither $\varepsilon_n$ nor the law of $(w_1, \dots, w_n)$ depends on $N$, which proves the last assertion of the lemma.

Set $Z_n\coloneqq(2n)^{-1/2} \sum_{m=1}^n(w_m-1)$.
Then \eqref{eq:Lambda_exact} can be rewritten as
\[
\Lambda_n=-\frac n2f(\varepsilon_n) + \sqrt{\frac n2}\,\frac{\varepsilon_n}{1+\varepsilon_n} \, Z_n, \qquad f(\varepsilon) \coloneqq \log(1+\varepsilon) - \frac{\varepsilon}{1+\varepsilon}.
\]
The function $f$ satisfies $f(0)=f'(0)=0$, $f''(0)=1$ and $|f'''|\leq4$ on $[0, \infty)$, so Taylor's formula gives, for every $\varepsilon\geq0$,
\[
|f(\varepsilon) - \varepsilon^2/2| \leq 2\, \varepsilon^3/3.
\]
Since $n\,\varepsilon_n^2 = \rho^4/\sigma_n^4$ and $\sigma_n^2\geq\underline\sigma^2$, the deterministic term equals $-\rho^4/(4\sigma_n^4)+O(n^{-1/2})$, and it converges to $-\gamma^2(\rho)/2$ because $\sigma_n\to\sigma^\star$.
For the same reason, $\varepsilon_n\to0$ and $\sqrt{n/2}\,\varepsilon_n=\rho^2/(\sqrt2\,\sigma_n^2) \to \gamma(\rho)$.
For each $n$, the vector $(w_1, \dots, w_n)$ has law $(\chi^2_1)^{\otimes n}$ under $\PP^N_{\vartheta^0_n}$, whatever the value of $\sigma_n$, so $Z_n$ has the law of the normalized partial sum of a fixed i.i.d. sequence with mean zero and unit variance.
The central limit theorem yields $Z_n\to\calN(0,1)$ in law.
Slutsky's lemma \cite[Lemma~2.8]{vanderVaart1998} then gives, under $\PP^N_{\vartheta^0_n}$,
\[
\Lambda_n \xrightarrow[n\to\infty]{\calL} \calN\Big(-\frac{\gamma^2(\rho)}{2}, \, \gamma^2(\rho)\Big).\hfill \qedhere
\]
\end{proof}
\medskip

\begin{proof}[Proof of Lemma~\ref{lem:power_envelope_gaussian}]
Since $N=N_n$, every object below is indexed by $n$ alone and all limits are taken as $n\to\infty$.
The measures live on the spaces $\calC^{N_n}$, which vary with $n$, as allowed by the framework of \cite[Chapter~6]{vanderVaart1998}.

By Lemma~\ref{lem:LAN}, $\Lambda_n$ converges in law to $\Lambda\sim\calN(-\gamma(\rho)^2/2,\gamma(\rho)^2)$ under $\PP^N_{\vartheta^0_n}$. 
Since the mean of this limit equals minus one half of its variance, we have $\E[e^{\Lambda}]=1$, and Le Cam's first lemma \cite[Lemma~6.4 and Example~6.5]{vanderVaart1998} shows that the restrictions to $\calF^{\,n}_n$ of $\PP^N_{\vartheta_n}$ and $\PP^N_{\vartheta^0_n}$ are mutually contiguous.
By the continuous mapping theorem, $(\Lambda_n,e^{\Lambda_n})$ converges in law to $(\Lambda,e^{\Lambda})$ under $\PP^N_{\vartheta^0_n}$. 
Le Cam's third lemma \cite[Theorem~6.6]{vanderVaart1998} then shows that, under $\PP^N_{\vartheta_n}$, $\Lambda_n$ converges in law to the probability measure $B\mapsto\E[\bm 1_B(\Lambda)\,e^{\Lambda}]$.
Its density is the product of $e^{x}$ and of the density of $\calN(-\gamma(\rho)^2/2,\gamma(\rho)^2)$ at $x$, which is the density of $\calN(\gamma(\rho)^2/2,\gamma(\rho)^2)$.

We compare $\psi_n$ with a likelihood-ratio test in Lagrangian form.
This form is needed because the threshold will not depend on $n$, so that the level of the likelihood-ratio test equals $\alpha$ only in the limit. 
Fix $k>0$ and let $\phi^\star_n$ be the indicator of $\{\Lambda_n>\log k\}$.
The product $(\phi^\star_n-\psi_n)(e^{\Lambda_n}-k)$ is nonnegative everywhere on $\calC^N$.
Indeed, $\phi^\star_n=1$ where the likelihood ratio exceeds $k$, and $\phi^\star_n=0$ elsewhere.
We integrate this product under the null.
Since $e^{\Lambda_n}$ is the density of the alternative and there is no singular part (see proof of Lemma~\ref{lem:LAN}), the integral of $(\phi^\star_n-\psi_n)e^{\Lambda_n}$ under the null equals the expectation of $\phi^\star_n-\psi_n$ under the alternative.
As in the proof of \cite[Theorem~3.2.1-(ii)]{lehmann2005testing}, this yields, for every $n\geq1$,
\begin{equation}\label{eq:NP_lagrange}
\E_{\PP^N_{\vartheta_n}}[\psi_n]-k\,\E_{\PP^N_{\vartheta^0_n}}[\psi_n]\ \leq\ \E_{\PP^N_{\vartheta_n}}[\phi^\star_n]-k\,\E_{\PP^N_{\vartheta^0_n}}[\phi^\star_n].
\end{equation}

Both limit laws of $\Lambda_n$ are continuous since $\gamma(\rho)>0$.
By the Portmanteau lemma \cite[Lemma~2.2]{vanderVaart1998}, as $n\to\infty$,
\begin{equation}\label{eq:limit_level_power_phi_star}
\E_{\PP^N_{\vartheta^0_n}}[\phi^\star_n] \to 1-\Phi((\log k+\gamma(\rho)^2/2)/\gamma(\rho)), \qquad \E_{\PP^N_{\vartheta_n}}[\phi^\star_n] \to 1-\Phi((\log k-\gamma(\rho)^2/2)/\gamma(\rho)).
\end{equation}
We choose the threshold so that the limiting level equals $\alpha$, namely $\log k_\alpha=\gamma(\rho) q_{1-\alpha}-\gamma(\rho)^2/2$.
The resulting $k_\alpha$ is positive and does not depend on $n$ since $\gamma(\rho)$ is computed with $\sigma^\star$.
By \eqref{eq:limit_level_power_phi_star}, the limiting level of $\phi^\star_n$ is then $1-\Phi(q_{1-\alpha}) = \alpha$, and its limiting power is $1-\Phi(q_{1-\alpha}-\gamma(\rho)) = \Phi(\gamma(\rho)-q_{1-\alpha})$.
Rearranging \eqref{eq:NP_lagrange} with $k=k_\alpha$ gives, for every $n\geq1$,
\begin{equation*}
\E_{\PP^N_{\vartheta_n}}[\psi_n]\ \leq\ \E_{\PP^N_{\vartheta_n}}[\phi^\star_n]+k_\alpha\Big(\E_{\PP^N_{\vartheta^0_n}}[\psi_n]-\E_{\PP^N_{\vartheta^0_n}}[\phi^\star_n]\Big).
\end{equation*}
We pass to the upper limit on both sides.
The two terms involving $\phi^\star_n$ converge, the upper limit of a sum with a convergent term is the limit of that term plus the upper limit of the other, and multiplication by $k_\alpha>0$ commutes with the upper limit.
We obtain
\begin{equation*}
\limsup_{n\to\infty} \PP^N_{\vartheta_n}(\psi_n=1)\ \leq\ \Phi(\gamma(\rho)-q_{1-\alpha})+k_\alpha\Big(\limsup_{n\to\infty} \PP^N_{\vartheta^0_n}(\psi_n=1) - \alpha\Big)\ \leq\ \Phi(\gamma(\rho)-q_{1-\alpha}),
\end{equation*}
where the last inequality follows from the level assumption.
The bound obtained is thus exactly the limiting power of $\phi^\star_n$, namely $\Phi(\gamma(\rho)-q_{1-\alpha})$.
\end{proof}
\medskip

\begin{proof}[Proof of Lemma~\ref{lem:euler_reduction}]
Throughout the proof, $\theta=(b,\sigma,\sigma_0)\in\Theta_{\mathrm{cst}}$ is fixed, $\vartheta=(0,\sigma,\sigma_0)$ denotes the associated driftless parameter, and $C$ denotes a positive constant depending only on $L$, $p$, $\underline\sigma$ and $\mu_0$, which may change from line to line.
In particular $\theta\in\Theta$, so that Lemma~\ref{lem:moment_bounds} applies under $\PP^N_\theta$.
Since $\sigma$ and $\sigma_0$ are constant, the matrix $\Sigma$ of \eqref{eq:particle_system_matrix} is constant and $\Sigma\Sigma^\top=\sigma^2I_N+\sigma_0^2A_N$. 
By the spectral decomposition given in the proof of Lemma~\ref{lem:LAN}, its eigenvalues are $\sigma^2$ and $\sigma^2+N\sigma_0^2$, so that $\Sigma\Sigma^\top$ is invertible and
\[
\big|(\Sigma\Sigma^\top)^{-1/2}v\big|\leq\underline\sigma^{-1}|v|, \qquad v\in\R^N,
\]
uniformly in $N$ and $\sigma_0^2\in[0,L^2]$.
With the notation $\mu^N_x$, the integrand in the definition of $T_n$ is the $i$-th coordinate of $\bm b(s,y_{m-1})$, and $\bar b_n(t,\bm X) = \bm b(t,\bm X_{t_{m-1}})$ for $t\in[t_{m-1},t_m)$.
\smallskip

\textit{Step 1.}
For $x,x'\in\R^N$ and $t\in[0,1]$, the Lipschitz property of $b$ and the coupling of $\mu^N_x$ and $\mu^N_{x'}$ index by index give $|\bm b(t,x) - \bm b(t,x')|_\infty\leq2L|x-x'|_\infty$, where $|\cdot|_\infty$ is the sup norm on $\R^N$.
By induction on $m$, $y_m$ is therefore a Lipschitz function of $(x_0,\dots,x_m)$, and $T_n$ is Lipschitz.
The recursion is inverted explicitly by
\[
x_0=y_0, \qquad x_m=x_{m-1}+y_m-y_{m-1}-\int_{t_{m-1}}^{t_m}\bm b(s,y_{m-1})\d s, \quad m=1,\dots,n,
\]
which defines a Lipschitz map by the same argument.
Hence $T_n$ is a bijection with a Lipschitz inverse.
In particular, it is Borel measurable.
\smallskip

\textit{Step 2.} 
Consider a probability space carrying $\bm X_0$ with law $\mu_0^{\otimes N}$ and an independent $(N+1)$-dimensional Brownian motion $\bm B$.
On each $I_m$, the drift $\bar b_n$ depends on the trajectory only through $\bm X_{t_{m-1}}$, so that \eqref{eq:particle_system_matrix} with drift $\bar b_n$ reads
\[
\bm X_t=\bm X_{t_{m-1}}+\int_{t_{m-1}}^t\bm b(s,\bm X_{t_{m-1}})\d s + \Sigma\, (\bm B_t - \bm B_{t_{m-1}}), \qquad t\in I_m,\, m=1,\dots,n.
\]
This recursion on $m$ defines a continuous adapted process which solves the equation.
Conversely, every solution, on any probability space, satisfies this recursion and is thus the same measurable function of $(\bm X_0,\bm B)$. 
This yields existence and uniqueness in law, so that $\bar\PP^{N,n}_\theta$ is well defined. 
With $b\equiv0$, the solution of \eqref{eq:particle_system} is $\bm X_0 + \Sigma \bm B$, whose increment over $I_m$ is $\Sigma\, (\bm B_t - \bm B_{t_{m-1}})$. 
Comparing the above recursion at $t=t_m$ with the definition of $T_n$, an induction on $m$ shows that the grid values of the solution with drift $\bar b_n$ are the image by $T_n$ of those of $\bm X_0+\Sigma \bm B$. 
Taking laws, we obtain for every Borel set $A\subset(\R^N)^{n+1}$
\[
\bar\PP^{N,n}_\theta\big((\bm X_{t_m})_{0\leq m\leq n}\in A\big) = \PP^N_\vartheta\big(T_n\big((\bm X_{t_m})_{0\leq m\leq n}\big)\in A\big).
\]
Since $\{(\bm X_{t_m})_{0\leq m\leq n}\in A\}\in\calF^{\,n}_n$, it remains to bound $|\PP^N_\theta(E) - \bar\PP^{N,n}_\theta(E)|$ uniformly over $E\in\calF^{\,n}_n$.
\smallskip

\textit{Step 3.}
By Step 2, under $\bar\PP^{N,n}_\theta$ the process $\bm X_t-\bm X_0-\int_0^t\bar b_n(s,\bm X)\d s$ has the law of $\Sigma \bm B$. 
It is adapted to $\FF$ and is a martingale for the larger filtration generated by $(\bm X_0, \bm B)$.
Hence it is a continuous $\FF$-martingale with quadratic covariation $\Sigma\Sigma^\top t$. 
Since $\Sigma\Sigma^\top$ is invertible, Lévy's characterisation \cite[Chapter~IV, Theorem~3.6]{revuz2013continuous} shows that its image $\bm W$ by $(\Sigma\Sigma^\top)^{-1/2}$ is an $N$-dimensional $\FF$-Brownian motion, independent of $\bm X_0$.
Consider the stochastic exponential, evaluated at time $1$, of the continuous local martingale
\[
\int_0^\cdot\big(\bm b(s,\bm X_s) - \bar b_n(s,\bm X)\big)^\top(\Sigma\Sigma^\top)^{-1}\big(\d\bm X_s-\bar b_n(s,\bm X)\d s\big) = \int_0^\cdot\big((\Sigma\Sigma^\top)^{-1/2}(\bm b(s,\bm X_s) - \bar b_n(s,\bm X))\big)^\top\d\bm W_s,
\]
whose quadratic variation is 
\[
\int_0^\cdot|(\Sigma\Sigma^\top)^{-1/2}(\bm b(s,\bm X_s) - \bar b_n(s,\bm X))|^2\d s.
\]
The expectation of this stochastic exponential under $\bar\PP^{N,n}_\theta$ equals one.
Indeed, writing $\bm X_t=\bm X_0+\int_0^t\bar b_n(s,\bm X)\d s+(\Sigma\Sigma^\top)^{1/2}\bm W_t$, the bound $|\bm b(t,x)|_\infty\leq L(1+2|x|_\infty)$ and Gronwall's lemma give
\[
\big|(\Sigma\Sigma^\top)^{-1/2}(\bm b(s,\bm X_s) - \bar b_n(s,\bm X))\big|^2\leq C_N\Big(1+|\bm X_0|_\infty^2+\sup_{u\leq 1}|\bm W_u|^2\Big), \qquad s\in[0,1],
\]
where $C_N$ depends only on $N$, $L$ and $\underline\sigma$, and $\sup_{u\leq 1}|\bm W_u|$ has Gaussian tails.
Since $\mu_0$ has only moments of order $p$, we localise on the event $\{|\bm X_0|_\infty\leq R\}\in\calF_0$, for $R>0$.
Applied to the integrand multiplied by $\mathbf 1_{\{|\bm X_0|_\infty\leq R\}}$, this bound makes the criterion of \cite[Corollary~3.5.14]{shreve1991brownian} applicable along any partition of $[0,1]$ of mesh smaller than $1/C_N$, so that the expectation of the stochastic exponential on this event equals its probability.
Letting $R\to\infty$, monotone convergence gives the claim, and Step~4 uses only this identity.
By Girsanov's theorem \cite[Chapter~VIII, Theorem~1.4]{revuz2013continuous}, under the probability measure with this density with respect to $\bar\PP^{N,n}_\theta$ on $\calF_1$, the process $\bm X_t-\bm X_0-\int_0^t\bm b(s,\bm X_s)\d s$ is a continuous local martingale with quadratic covariation $\Sigma\Sigma^\top t$, and $\bm X_0$ keeps the law $\mu_0^{\otimes N}$.
This measure is thus the law of a weak solution of \eqref{eq:particle_system} \cite[Section~5.4.B]{shreve1991brownian}, and by uniqueness in law it coincides with $\PP^N_\theta$.
The above exponential is therefore the density of $\PP^N_\theta$ with respect to $\bar\PP^{N,n}_\theta$ on $\calF_1$.
\smallskip

\textit{Step 4.} 
Under $\PP^N_\theta$, we have $\d\bm X_s=\bm b(s,\bm X_s)\d s+\d\bm M_s$, where $\bm M=(M^1,\dots,M^N)$ is a continuous martingale with quadratic covariation $\Sigma\Sigma^\top t$.
Substituting into the exponent, the logarithm of the density becomes the sum of a stochastic integral against $\bm M$ and of one half of the time integral of $|(\Sigma\Sigma^\top)^{-1/2}(\bm b(s,\bm X_s) - \bar b_n(s,\bm X))|^2$.
The quadratic variation of this stochastic integral is twice the latter term, whose expectation is finite by the bound below.
The stochastic integral is thus a centered square-integrable martingale.
Denoting by $\mathrm{KL}$ the Kullback--Leibler divergence and using the bound on $(\Sigma\Sigma^\top)^{-1/2}$, we obtain
\[
\mathrm{KL}\Big(\PP^N_\theta\big|_{\calF_1}\,\Big\|\,\bar\PP^{N,n}_\theta\big|_{\calF_1}\Big) \leq \frac{1}{2\underline\sigma^2}\sum_{m=1}^n\sum_{i=1}^N\int_{t_{m-1}}^{t_m}\EP\Big[\big|b\big(s,X^i_s,\mu^N_s\big)-b\big(s,X^i_{t_{m-1}},\mu^N_{t_{m-1}}\big)\big|^2\Big]\d s.
\]
Since the time variable is not frozen in $\bar b_n$, only the Lipschitz property of $b$ in $(x,\mu)$ is involved.
Coupling $\mu^N_s$ and $\mu^N_{t_{m-1}}$ index by index, we get for $s\in I_m$
\[
\big|b\big(s,X^i_s,\mu^N_s\big)-b\big(s,X^i_{t_{m-1}},\mu^N_{t_{m-1}}\big)\big|^2 \leq 2\, L^2 \bigg(\big|X^i_s-X^i_{t_{m-1}}\big|^2 + \frac1N\sum_{j=1}^N\big|X^j_s-X^j_{t_{m-1}}\big|^2\bigg).
\]
By Lemma~\ref{lem:moment_bounds}--\textit{(i)}, the expectation of the right-hand side is bounded by $C(s-t_{m-1})\leq C\,n^{-1}$.
Summing over the $N$ particles and integrating over $[0,1]$ yields
\[
\mathrm{KL}\Big(\PP^N_\theta\big|_{\calF_1}\,\Big\|\,\bar\PP^{N,n}_\theta\big|_{\calF_1}\Big)\leq C\,\frac{N}{n}.
\]

\textit{Step 5.}
The density of $\PP^N_\theta$ with respect to $\bar\PP^{N,n}_\theta$ on $\calF^{\,n}_n\subset\calF_1$ is the conditional expectation under $\bar\PP^{N,n}_\theta$ of the density on $\calF_1$ given $\calF^{\,n}_n$.
The conditional Jensen inequality applied to the convex map $x\mapsto x\log x$ shows that the Kullback--Leibler divergence of the restrictions to $\calF^{\,n}_n$ is bounded by $C N\,n^{-1}$ as well.
Pinsker's inequality \cite[Lemma~2.5]{tsybakov2009introduction} then gives, for every $E\in\calF^{\,n}_n$, 
\[
|\PP^N_\theta(E) - \bar\PP^{N,n}_\theta(E)|\leq C\, \sqrt{\frac{N}{n}},
\]
which together with Step 2 proves the bound of the lemma.
As $C$ depends only on $L$, $p$, $\underline\sigma$ and $\mu_0$, this bound is uniform in the coefficients $b\in\calB$, $\sigma^2\in[\underline\sigma^2,L^2]$ and $\sigma_0^2\in[0,L^2]$.

Finally, let $\psi_n$ be an $\calF^{\,n}_n$-measurable test.
By definition of $\calF^{\,n}_n$, there exists a Borel set $A_n\subset(\R^N)^{n+1}$ such that $\{\psi_n=1\}=\{(\bm X_{t_m})_{0\leq m\leq n}\in A_n\}$, and then $\{\psi_n\circ T_n=1\}=\{T_n((\bm X_{t_m})_{0\leq m\leq n})\in A_n\}$.
Applying the bound with $A=A_n$ gives
\[
\sup_{\theta\in\Theta_{\mathrm{cst}}}\Big|\PP^N_\theta(\psi_n=1) - \PP^N_\vartheta(\psi_n\circ T_n=1)\Big|\leq C\, \sqrt{\frac{N}{n}},
\]
where $\vartheta=(0,\sigma,\sigma_0)$ and $T_n$ are associated with $\theta=(b,\sigma,\sigma_0)$.
This bound tends to 0 when $N/n\to0$.
\end{proof}

\subsection{Proofs of preliminary results of Proposition \ref{prop:clt_joint}}\label{sec:proofs_results_clt}

\begin{proof}[Proof of Lemma~\ref{lem:drift_remainder}]
Fix $N\geq 2$, $n\geq1$ and $\theta\in\Theta$.
In this proof, we denote by $C$ constants that may change from line to line and are uniform in $\theta\in \Theta$ and independent of $N$.
Write
\[
R^{N,n} = \sum_{m=1}^n \zeta_m , \quad \zeta_m = \frac{2}{N(N-1)} \sum_{i\neq j} \int_{I_m}(X^i_t - X^i_{t_{m-1}})b^j_t \d t, \, m\in \{1,...,n\}.
\]
If we write $\d X^i_t = b^i_t\d t + \d M^i_t$ and $b^j_t = b^j_{t_{m-1}} + (b^j_t-b^j_{t_{m-1}})$, since $b^j_{t_{m-1}}$ is $\calF_{t_{m-1}}$-measurable, $\EP\left[\zeta_m|\calF_{t_{m-1}} \right]$ can be written as the sum of four terms.
The linear growth of $b$, combined with Lemma~\ref{lem:moments_uniforme}, implies that $b^j_t$ is bounded in $L^2(\PP^N_\theta)$ for every $t\in[0,1]$.
The first term is given by
\[
\frac{2}{N(N-1)} \sum_{i\neq j} b^j_{t_{m-1}} \EP\bigg[\int_{I_m} \int_{t_{m-1}}^tb^i_s \d s \d t \, \big|\, \calF_{t_{m-1}} \bigg].
\]
By the linear growth of $b$ and Lemma~\ref{lem:moment_bounds}, it is bounded by $n^{-2}$ in $L^2(\PP^N_\theta)$ up to a constant factor.
The second term is zero almost surely
\[
\frac{2}{N(N-1)} \sum_{i\neq j} b^j_{t_{m-1}} \EP\bigg[\int_{I_m} (M^i_t - M^i_{t_{m-1}}) \d t \, \big|\, \calF_{t_{m-1}} \bigg] = 0\ \text{a.s.},
\]
since $M^i$ is the martingale part of $X^i$.
The third is the integrated product of the drift increments
\[
\frac{2}{N(N-1)} \sum_{i\neq j} \EP\bigg[\int_{I_m} \int_{t_{m-1}}^t b^i_s (b^j_t-b^j_{t_{m-1}}) \d s\d t \, \big|\, \calF_{t_{m-1}} \bigg].
\]
Similarly, the Cauchy-Schwarz inequality, the linear growth of $b$ and the increment bound on $b$ established in the proof of Lemma~\ref{lem:moment_bounds}--\textit{(iii)} imply that it is of order $n^{-2}$ in  $L^2(\PP^N_\theta)$.
The last term is the integrated product of the increments of the martingale part of $X^i$ and the drift of $X^j$, hence is
\begin{equation}\label{eq:last_term_cond_zeta}
\frac{2}{N(N-1)} \sum_{i\neq j} \EP\bigg[\int_{I_m} (M^i_t - M^i_{t_{m-1}})(b^j_t-b^j_{t_{m-1}}) \d t \, \big|\, \calF_{t_{m-1}} \bigg].
\end{equation}
Again, the Cauchy-Schwarz inequality, Lemma~\ref{lem:moment_bounds}--\textit{(i)} and the same increment bound on $b$ yield the bound $C\,n^{-2}$ in $L^2(\PP^N_\theta)$ for this term.
\smallskip

It remains to control the fluctuation part for each $m=1,...,n$,
\[
\tilde\zeta_m \coloneqq \zeta_m - \EP[\zeta_m \,|\, \calF_{t_{m-1}}].
\]
Since $\zeta_m$ is $\calF_{t_m}$-measurable, $(\tilde\zeta_m)_{1\leq m\leq n}$ is a martingale difference sequence with respect to $(\calF_{t_m})_{0\leq m\leq n}$, and the discrete isometry together with the conditional Jensen inequality gives
\[
\EP\bigg[\bigg(\sum_{m=1}^n \tilde\zeta_m\bigg)^2\bigg] = \sum_{m=1}^n \EP\big[\tilde\zeta_m^2\big] \leq \sum_{m=1}^n \EP\left[\zeta_m^2\right].
\]
We bound each term of the sum.
By Minkowski's inequality over the pairs $i\neq j$ and the time integral, then Cauchy--Schwarz in $L^4(\PP^N_\theta)$,
\[
\big\|\zeta_m\big\|_{L^2} \leq \frac{2}{N(N-1)} \sum_{i\neq j} \int_{I_m} \big\|X^i_t - X^i_{t_{m-1}} \big\|_{L^4} \, \big\|b^j_t\big\|_{L^4} \d t \leq C\, n^{-3/2},
\]
where we used Lemma~\ref{lem:moment_bounds}--\textit{(i)} at exponent $q=4$ and the bound $\sup_{t\in[0,1]} \|b^j_t\|_{L^4} \leq C$, which follows from the linear growth of $b$ and Lemma~\ref{lem:moments_uniforme}.
Therefore
\[
\bigg\|\sum_{m=1}^n \tilde\zeta_m\bigg\|_{L^1} \leq \bigg\|\sum_{m=1}^n \tilde\zeta_m\bigg\|_{L^2} \leq C\, n^{-1}.
\]
Summing over $m\in \{1,...,n\}$ gives the first expected bound
\[
\left\|R^{N,n}\right\|_{L^1} \leq \sum_{m=1}^n \left\|\EP\left[\zeta_m\,|\, \calF_{t_{m-1}} \right]\right\|_{L^2} + \bigg\|\sum_{m=1}^n \tilde\zeta_m\bigg\|_{L^1} \leq C\, n^{-1}.
\]
The second bound follows by combining the first one with $\bar{V}^N \geq 2\,\underline\sigma^4/(N(N-1))$, which gives 
\[
\sqrt{n/\bar{V}^N\,  } \big\|R^{N,n}\big\|_{L^1} \leq C\,N\,n^{-1/2}.\hfill \qedhere
\]
\end{proof}
\medskip

\begin{proof}[Proof of Lemma~\ref{lem:K_moments}]
Fix $\kappa\in[0,1]$, $\theta\in\Theta(\kappa)$, $m\in \{1,...,n\}$ and $j\in \{1,...,N\}$, and let $p\geq8$. 
For $t\in I_m$, each increment decomposes as 
\[
X^i_t - X^i_{t_{m-1}} = \int_{t_{m-1}}^t b^i_s\, \d s + \int_{t_{m-1}}^t \sigma^i_s\, \d B^i_s + \int_{t_{m-1}}^t \sigma^i_{0,s} \, \d B^0_s,
\]
where $b^i_s = b(s,X^i_s, \mu^N_s)$, $\sigma^i_s = \sigma(s,X^i_s, \mu^N_s)$ and $\sigma^i_{0,s} = \sigma_0(s,X^i_s, \mu^N_s)$.
Summing over $i\neq j$ yields $K^j_t = K^{j, \mathrm{dr}}_t + K^{j, \mathrm{mart}}_t$ with
\[
K^{j, \mathrm{dr}}_t = \int_{t_{m-1}}^t \sum_{i\neq j} b^i_s\, \d s, \qquad K^{j, \mathrm{mart}}_t = \sum_{i\neq j} \int_{t_{m-1}}^t \sigma^i_s\, \d B^i_s + \int_{t_{m-1}}^t \Big(\sum_{i\neq j} \sigma^i_{0,s} \Big)\d B^0_s =: K^{j, \perp}_t + K^{j,0}_t.
\]
Throughout, $C = C(L,\mu_0,p)$ may change from line to line.
Since 
\[ 
\mathcal W_2(\mu^N_s, \delta_0) = \Big(\frac1N\sum_{k=1}^N |X^k_s|^2 \Big)^{\frac{1}{2}}, 
\]
Lemma~\ref{lem:moments_uniforme} combined with the linear growth of the coefficients derived from Assumptions~\ref{ass:drift} and~\ref{ass:sigma} on $\calB\times\calS$ gives $\sup_{s,i} \big(\|b^i_s\|_{L^p} + \|\sigma^i_s\|_{L^p} \big)\leq C$.

Minkowski's inequality yields
\[
\|K^{j, \mathrm{dr}}_t\|_{L^p} \leq \int_{t_{m-1}}^{t_m} \sum_{i\neq j} \|b^i_s\|_{L^p} \, \d s \leq C\,N\,n^{-1}.
\]
The process $(K^{j, \perp}_t)_{t\in I_m}$ is a continuous local martingale.
Since the Brownian motions $(B^i)_{i\neq j}$ are independent, the cross brackets vanish and 
\[
\langle K^{j, \perp} \rangle_t = \sum_{i\neq j} \int_{t_{m-1}}^t (\sigma^i_s)^2\d s.
\]
This exact cancellation is the source of the $N^{1/2}$ scaling, whereas bounding the $N-1$ stochastic integrals separately by Minkowski would produce the order $N n^{-1/2}$.
The Burkholder--Davis--Gundy inequality followed by Minkowski in $L^{p/2}$ gives
\[
\|K^{j, \perp}_t\|_{L^p} \leq C\, \big\|\langle K^{j, \perp} \rangle_t\big\|_{L^{\frac{p}{2}}}^{\frac{1}{2}} \leq C \Big(\sum_{i\neq j} \int_{t_{m-1}}^{t_m} \big\|\sigma^i_s\big\|_{L^{p}}^2\, \d s\Big)^\frac{1}{2} \leq C\,N^\frac{1}{2} \,n^{-\frac{1}{2}}.
\]
All the integrands are driven by the same Brownian motion $B^0$, so no orthogonality is available and the amplitudes add up coherently: Minkowski gives $\|\sum_{i\neq j} \sigma^i_{0,s} \|_{L^p} \leq C\, \kappa\, N$ uniformly in $s$.
The BDG and Minkowski inequalities in $L^{p/2}$ yield
\[
\|K^{j,0}_t\|_{L^p} \leq C\Big(\int_{t_{m-1}}^{t_m} \Big\|\sum_{i\neq j} \sigma^i_{0,s} \Big\|_{L^p}^2 \d s\Big)^\frac{1}{2} \leq C\, \kappa\, N \,n^{-\frac{1}{2}}.
\]

The last two bounds give $\|K^{j, \mathrm{mart}}_t\|_{L^p} \leq C\,(N^{\frac12} + \kappa\, N)\,n^{-\frac{1}{2}}$, and
\[
\|K^j_t\|_{L^p} \leq C\,(N n^{-1/2} + N^{1/2} + \kappa N)\,n^{-1/2}.
\]
All the estimates above depend (linearly) on $\theta$ only through $L$ and the uniform moment bound of Lemma~\ref{lem:moments_uniforme}.
Hence the constants are uniform in $j$, $m$, $N$, $n$ and $\theta$.
\end{proof}
\medskip

\begin{proof}[Proof of Lemma~\ref{lem:cond_variance}]
Throughout the proof, $\kappa\in[0,1]$ and $\theta\in\Theta(\kappa)$ are fixed.

\textit{Step 1.} 
Fix $m$ and let $s\in I_m$.
By definition of $K^j$,
\[
\xi^{N,n}_m=\frac{2\sqrt n}{N(N-1)} \sum_{j=1}^N\int_{I_m}K^j_s\, \d M^j_s .
\]
Introduce, for $s\in[0,1]$,
\[
\Gamma^{jl}_s\coloneqq\sum_{i\neq j} \sum_{k\neq l}c^{ik}_s ,
\]
so that, by bilinearity of the bracket and $\d\langle M^j,M^l\rangle_s=c^{jl}_s\, \d s$,
\[
\tr\big(c_s J c_s J\big) = \sum_{i\neq j} \sum_{k\neq l}c^{ik}_s c^{jl}_s=\sum_{j,l=1}^N c^{jl}_s\, \Gamma^{jl}_s .
\]
Moreover $\d\langle  K^j, K^l\rangle_s=\Gamma^{jl}_s \d s$ for $s\in I_m$.
Lemma~\ref{lem:c_increments} and a block count over the four index patterns give the two bounds that drive the whole proof,
\[
\sum_{j,l=1}^N\big\|c^{jl}_s\big\|_{L^4} \leq  C\big(N+N^2\kappa^2\big), \qquad \sum_{j,l=1}^N\big\|\Gamma^{jl}_s\big\|_{L^4} \leq  C\,N^2 \big(N + N^2\kappa^2\big),
\]
and more simply $\|\Gamma^{jl}_s\|_{L^4} \leq C\big(N+N^2\kappa^2\big)$ uniformly in $(j,l)$, since the diagonal block $i=k$ contributes $N$ terms of size $O(1)$ and the off-diagonal block $i\neq k$ contributes $N^2$ terms of size $O(\kappa^2)$. 

\textit{Step 2.} 
The Itô isometry yields
\[
\EP\big[(\xi^{N,n}_m)^2\mid \calF_{t_{m-1}} \big]=\frac{4n}{N^2(N-1)^2} \sum_{j,l=1}^N\int_{I_m} \EP\Big[K^j_s K^l_s\, c^{jl}_s \, \Big|\, \calF_{t_{m-1}} \Big]\d s .
\]
Decompose $c^{jl}_s=c^{jl}_{t_{m-1}}+\big(c^{jl}_s-c^{jl}_{t_{m-1}} \big)$ and write $\sum_{m} \EP[(\xi^{N,n}_m)^2\mid\calF_{t_{m-1}}]=T_1^{\,n}+T_2^{\,n}$ with
\[
T_1^{\,n} \coloneqq\frac{4n}{N^2(N-1)^2} \sum_{m=1}^n\sum_{j,l=1}^Nc^{jl}_{t_{m-1}} \int_{I_m} \EP\big[K^j_sK^l_s\mid\calF_{t_{m-1}} \big]\d s,
\]
\[
T_2^{\,n} \coloneqq\frac{4n}{N^2(N-1)^2} \sum_{m=1}^n\sum_{j,l=1}^N\int_{I_m} \EP\Big[K^j_sK^l_s\big(c^{jl}_s-c^{jl}_{t_{m-1}} \big)\Big|\calF_{t_{m-1}} \Big]\d s,
\]
the factor $c^{jl}_{t_{m-1}}$ in $T_1^{\,n}$ being pulled out by $\calF_{t_{m-1}}$-measurability.

\textit{Step 3.} By the conditional Jensen inequality followed by the Cauchy-Schwarz inequality in $L^2(\PP^N_\theta)$, and then again in $L^4(\PP^N_\theta)$,
\[
\Big\|\EP\big[K^j_sK^l_s\big(c^{jl}_s-c^{jl}_{t_{m-1}} \big)\big|\calF_{t_{m-1}} \big]\Big\|_{L^1} \leq \|K^j_s\|_{L^4} \, \|K^l_s\|_{L^4} \, \|c^{jl}_s-c^{jl}_{t_{m-1}} \|_{L^2}.
\]
By Lemma~\ref{lem:K_moments}, $\|K^j_s\|_{L^4} \|K^l_s\|_{L^4} \leq C(N + N^2\kappa^2 + N^2n^{-1})\,n^{-1}$.
By Lemma~\ref{lem:c_increments} and the block count of \textit{Step 1},
\[
\sum_{j,l=1}^N\|c^{jl}_s-c^{jl}_{t_{m-1}} \|_{L^2} \leq C(N+N^2\kappa^2)\,n^{-1/2}.
\]
We obtain
\[
\|T_2^{\,n} \|_{L^1} \leq  \frac{C\,n}{N^4} \cdot \frac{N + N^2\kappa^2 + N^2n^{-1}}{n} \cdot \left(N + N^2\kappa^2\right)\,n^{-1/2}, 
\]
Finally,
\[
\|T_2^{\,n} \|_{L^1} \leq  C\left(N^{-2} + \kappa^4 + N^{-1}n^{-1} \right)n^{-1/2}.
\]

\textit{Step 4.} Set for every $m=1,...,n$
\[
R^{jl}_m \coloneqq 2n^2\int_{I_m} \EP\big[K^j_sK^l_s\mid\calF_{t_{m-1}} \big]\d s ,
\]
so that
\[
T_1^{\,n} = \frac{2}{N^2(N-1)^2} \, \frac1n\sum_{m=1}^n\sum_{j,l=1}^Nc^{jl}_{t_{m-1}} \,R^{jl}_m , \qquad V^N = \frac{2}{N^2(N-1)^2} \int_0^1\sum_{j,l=1}^Nc^{jl}_s\, \Gamma^{jl}_s\, \d s .
\]
Write $T_1^{\,n}-V^N = 2\,N^{-2}(N-1)^{-2} \, (\widetilde T_1^{\,n}+\widetilde T_2^{\,n})$ with
\[
\widetilde T_1^{\,n} \coloneqq \frac1n\sum_{m=1}^n\sum_{j,l=1}^Nc^{jl}_{t_{m-1}} \big(R^{jl}_m-\Gamma^{jl}_{t_{m-1}} \big), \qquad \widetilde T_2^{\,n} \coloneqq \sum_{m=1}^n\int_{I_m} \sum_{j,l=1}^N\Big(c^{jl}_{t_{m-1}} \Gamma^{jl}_{t_{m-1}}-c^{jl}_s\Gamma^{jl}_s\Big)\d s .
\]

Adding and subtracting $c^{jl}_{t_{m-1}} \Gamma^{jl}_s$, then applying Cauchy-Schwarz in $L^4(\PP^N_\theta)$ and the block count of \textit{Step 1} together with Lemma~\ref{lem:c_increments}, we obtain
\begin{align*}
\|\widetilde T_2^{\,n} \|_{L^1} &\leq  C\, \sup_{m=1,...,n} \Big\{\sum_{j,l=1}^N\|c^{jl}_{t_{m-1}} \|_{L^4} \, \max_{j,l=1,...,N} \, \sup_{s\in I_m} \|\Gamma^{jl}_s-\Gamma^{jl}_{t_{m-1}} \|_{L^4} \Big\} \\ 
& + C\, \sup_{m=1,...,n} \Big\{ \sup_{s\in I_m} \sum_{j,l=1}^N\|c^{jl}_s-c^{jl}_{t_{m-1}} \|_{L^4} \,  \max_{j,l=1,...,N} \|\Gamma^{jl}_s \|_{L^4} \Big\},
\end{align*}
and both products are bounded by $C(N+N^2\kappa^2)^2\, n^{-1/2}$.

We now turn to $\widetilde T_1^{\,n}$.
Split $K^j=K^{j, \mathrm{dr}}+K^{j, \mathrm{mart}}$.
For the martingale part, the conditional Itô isometry gives, for $t\in I_m$,
\[
\EP\left[K^{j, \mathrm{mart}}_tK^{l, \mathrm{mart}}_t\mid\calF_{t_{m-1}} \right]=\EP\Big[\int_{t_{m-1}}^{t} \Gamma^{jl}_s\, \d s\ \big|\ \calF_{t_{m-1}} \Big],
\]
so that
\[
2\, n^2 \int_{I_m} \EP\big[K^{j, \mathrm{mart}}_s\, K^{l, \mathrm{mart}}_s \mid \calF_{t_{m-1}} \big] \d s -\Gamma^{jl}_{t_{m-1}} = 2\,n^2\int_{I_m} \int_{t_{m-1}}^{s} \EP\big[\Gamma^{jl}_u-\Gamma^{jl}_{t_{m-1}} \mid\calF_{t_{m-1}} \big]\, \d u\, \d s,
\]
whose $L^2$--norm is at most  
\[
\sup_{u\in I_m} \|\Gamma^{jl}_u-\Gamma^{jl}_{t_{m-1}} \|_{L^2} \leq C\big(N+N^2\kappa^2\big)n^{-1/2}
\]
by Lemma~\ref{lem:c_increments}.
For the drift-drift part, we have the following bound from Lemma~\ref{lem:K_moments},
\[
\left\|\EP\left[K^{j, \mathrm{dr}}_s\, K^{l, \mathrm{dr}}_s \mid \calF_{t_{m-1}} \right]\right\|_{L^2} \leq  \|K^{j, \mathrm{dr}}_s\|_{L^4} \|K^{l, \mathrm{dr}}_s\|_{L^4} \leq C\, N^2\, n^{-2},
\]
whence a contribution to $R^{jl}_m$ bounded in $L^2(\PP^N_\theta)$ by $N^2\, n^{-1}$ up to a constant factor.

For the drift-martingale cross part, we exchange the time integral defining $K^{j, \mathrm{dr}}_s$ with the conditional expectation and condition on $\calF_u$, which replaces $K^{l, \mathrm{mart}}_s$ by its value $K^{l, \mathrm{mart}}_u$ at the integration time.
We then center the drift by subtracting $b^i_{t_{m-1}}$, whose contribution vanishes since $b^i_{t_{m-1}}$ is $\calF_{t_{m-1}}$-measurable and $K^{l, \mathrm{mart}}$ is a martingale vanishing at $t_{m-1}$.
This gives
\[
\EP\big[K^{j, \mathrm{dr}}_sK^{l, \mathrm{mart}}_s\mid\calF_{t_{m-1}} \big]=\sum_{i\neq j} \int_{t_{m-1}}^{s} \EP\Big[\big(b^i_u-b^i_{t_{m-1}} \big)K^{l, \mathrm{mart}}_u\ \Big|\ \calF_{t_{m-1}} \Big]\d u ,
\]
and by conditional Jensen, Cauchy-Schwarz, the increment bound on $b$ established in the proof of Lemma~\ref{lem:moment_bounds}--\textit{(iii)} and Lemma~\ref{lem:K_moments}, its $L^2$--norm is at most $C\, n^{-2} \big(N^{3/2}+N^2\kappa\big)$, giving a contribution to $R^{jl}_m$ bounded by $N^2\, n^{-1}$.

Collecting the three parts, we obtain
\[
\big\|R^{jl}_m-\Gamma^{jl}_{t_{m-1}} \big\|_{L^2} \leq  C\big(N+N^2\kappa^2\big)n^{-1/2}+C\,N^2 n^{-1}.
\]
Cauchy-Schwarz and the block count $\sum_{j,l=1}^N\|c^{jl}_{t_{m-1}} \|_{L^2} \leq C(N+N^2\kappa^2)$ then yield
\[
\big\|\widetilde T_1^{\,n} \big\|_{L^1} \leq  C\big(N+N^2\kappa^2\big)^2 n^{-1/2}+C\,N^2\big(N+N^2\kappa^2\big)n^{-1}.
\]
\textit{Step 5.} Dividing by $N^2(N-1)^2$ and combining with the $L^1$-bounds on $T_2^{\,n}$ and $T_1^{\,n} - V^N$ obtained in \textit{Steps 3} and \textit{4} gives, under the local alternatives $\kappa\leq \kappa_{N,n}$,
\[
\EP\Big[\Big|\sum_{m=1}^n\EP\big[(\xi^{N,n}_m)^2\mid\calF_{t_{m-1}} \big]-V^N\Big|\Big] \leq C\,N^{-2} \big(n^{-1/2} + N\,n^{-1} \big).
\]
Dividing by $\bar{V}^N$ and using the lower bound $\bar{V}^N\geq 2\,\underline\sigma^4/(N(N-1))$ gives
\begin{equation}\label{eq:B1_final_rate}
\Big\|\frac{1}{\bar{V}^N} \sum_{m=1}^n\EP\big[(\xi^{N,n}_m)^2\mid\calF_{t_{m-1}} \big]-\frac{V^N}{\bar{V}^N} \Big\|_{L^1} \leq C\big(n^{-1/2} + N\, n^{-1} \big).
\end{equation}
Both terms are kept separate on purpose.
The right-hand side of \eqref{eq:B1_final_rate} goes to 0 as soon as $N=o(n)$ under the local alternatives, none of which involves the regime $N=o(n^{1/2})$.
\end{proof}
\medskip

\begin{proof}[Proof of Lemma~\ref{lem:lyapunov}]
Fix $N\geq2$, $n\geq1$, $\kappa\leq\kappa_{N,n}$ and $\theta\in\Theta(\kappa)$.
Since the common Brownian motion $B^0$ couples the martingales $M^j$, one has, for $j\neq k$, 
\[
\d\langle M^j,M^k\rangle_s = \sigma_0(s,X^j_s, \mu^N_s)\, \sigma_0(s,X^k_s, \mu^N_s)\, \d s.
\]
The off-diagonal covariations aggregate into the square $(\sum_j \sigma_0(s,X^j_s, \mu^N_s)K^j_s)^2$. 
For $m\in \{1,...,n\}$ such that $t\in I_m$, set $K^j_t = \sum_{i\neq j}(X^i_t - X^i_{t_{m-1}})$, and define the following martingale $(S_t)_{t\in[0,1]}$
\[
S_t = \int_0^t \sum_{j=1}^N K^j_s\, \d M^j_s, \qquad \langle S\rangle_t = \int_0^t \bigg( \sum_{j=1}^N (K^j_s)^2\, \sigma^2(s,X^j_s, \mu^N_s) + \bigg( \sum_{j=1}^N \sigma_0(s,X^j_s, \mu^N_s)\,K^j_s \bigg)^{2} \bigg)\d s.
\]
Hence, we can write, for every $m=1,...,n$,
\[
\xi^{N,n}_m = \frac{2\sqrt{n}}{N(N-1)} \Delta^n_m S.
\]
For $t\in[0,1]$, write 
\[
Q_t \coloneqq \sum_{j=1}^N (K^j_t)^2\, \sigma^2(t,X^j_t, \mu^N_t) + \Big(\sum_{j=1}^N\sigma_0(t,X^j_t, \mu^N_t)\,K^j_t\Big)^2 \geq 0,
\]
so that $\d\langle S\rangle_t = Q_t \d t$.
The Burkholder-Davis-Gundy inequality at order $4$ gives 
\[
\EP\left[|\Delta^n_m S|^4\right]\leq C\, \EP\left[(\Delta^n_m\langle S\rangle)^2\right],
\]
hence by Cauchy-Schwarz on the interval $I_m$ of length $n^{-1}$,
\[
\EP\left[|\xi^{N,n}_m|^4\right] \leq C\, \frac{n^2}{N^4(N-1)^4} \, \EP\bigg[\Big(\int_{I_m} Q_s\, \d s\Big)^2\bigg] \leq C\, \frac{n}{N^4(N-1)^4} \int_{I_m} \EP\left[Q_s^2\right]\, \d s.
\]
The Cauchy-Schwarz inequality in the particle index and in expectation together with the uniform eighth-order moment bounds on $\sigma$ and $\sigma_0$ (Assumptions~\ref{ass:sigma}, \ref{ass:sigma_0} and Lemma~\ref{lem:moments_uniforme}) implies
\[
\EP[Q_s^2] \leq C\left(N^2 + N^4\kappa^4\right)\, \max_{j=1,...,N} \EP\left[|K^j_s|^8\right]^{1/2}.
\]
For every $m\in \{1,...,n\}$, every $s\in I_m$ and every $j\in \{1,...,N\}$, uniformly in $N$, $n$ and over the coefficient class, we can deduce from Lemmas~\ref{lem:moment_bounds} and~\ref{lem:K_moments} that
\[
\EP\left[|K^j_s|^8\right] \leq C\left(N^4 + N^8\kappa^8 + N^8 n^{-4} \right)\,n^{-4}.
\]
It follows that the fourth moment of $\xi^{N,n}_m$ has the following estimate
\[
\EP[|\xi^{N,n}_m|^4] \leq \frac{C}{N^8} \,(N^2 + N^4\kappa^4)^2\,n^{-2} \leq C\,(N^{-4} + \kappa^8)\,n^{-2}.
\]
Summing over $m=1,...,n$ yields
\begin{equation}\label{eq:estimate_xi}
\sum_{m=1}^n \EP[|\xi^{N,n}_m|^4] \leq C(N^{-4}+\kappa^8)\,n^{-1}.
\end{equation}
Since $x^2\bm{1}_{\{|x|\geq\varepsilon\}} \leq \tfrac{x^4}{\varepsilon^2}$, the lower bound $\bar{V}^N \geq 2\,\underline\sigma^4/(N(N-1))$ then implies
\[
\EP\left[\, \sum_{m=1}^n \EP\left[\left(\chi^{N,n}_m\right)^2 \bm 1_{\{|\chi^{N,n}_m| \geq \varepsilon\}} \,|\, \calF_{t_{m-1}} \right] \right] \leq \frac{1}{\varepsilon^2} \sum_{m=1}^n \frac{\EP\left[(\xi^{N,n}_m)^4\right]}{(\bar{V}^N)^2} \leq \frac{C}{\varepsilon^2} \left(1+N^4\kappa^8\right)n^{-1},
\]
which goes to 0 under the joint regime condition~\eqref{eq:joint_regime} and the local alternative at the rate $n^{-1}$.
\end{proof}
\medskip

\begin{proof}[Proof of Lemma \ref{lem:relative_consistency}]
Throughout the proof, $\theta=(b,\sigma,\sigma_0)\in\Theta(\kappa_{N,n})$ is arbitrary, and all bounds are uniform in $\theta$.
Expectations and norms are taken under $\PP^N_\theta$.

\textit{(i)}
Assumption~\ref{ass:sigma} implies that $\bar{V}^N \geq \tfrac{2\,\underline\sigma^4}{N(N-1)}$ so it is sufficient to show the following convergence uniformly in the coefficients
\begin{equation}\label{cl:conv_L1_VN}
N^2 \| V^N - \bar{V}^N\|_{L^1} \xrightarrow[n\to\infty]{}0.
\end{equation}
Recall that we work under the hypothesis that $\sigma_0\in \calS_0(\kappa)$ with $\kappa \leq \kappa_{N,n}=N^{-1/2}n^{-1/4}$.
Hence, for every $(t,x, \mu)\in[0,1]\times\R\times\PDRR$, $\sigma_0(t,x, \mu)$ is of order $\kappa$ by linear growth. 

We can decompose $V^N$ into three different terms.
The first one derives from the cases $\{i\neq k, j\neq l\}$ and is of order $\kappa^4$.
The second comes from the cases $\{i\neq k, j = l\}$ and $\{i = k, j\neq l\}$.
The fact that $\sigma_0 \in \calS_0(\kappa_{N,n})$ implies that it is of order $N^{-1} \kappa^2$.
The last is the term of interest under the local alternative given by
\[
\frac{2}{N^2(N-1)^2} \sum_{i\neq j} \int_0^1 c^{ii}_t\, c^{jj}_t \d t,
\]
where $c^{ii}_t = \sigma^2(t,X^i_t, \mu^N_t) + \sigma_0^2(t,X^i_t, \mu^N_t)$.
Since $\kappa\leq\kappa_{N,n}$, the first two terms are bounded in $L^1(\PP^N_\theta)$ by $C\,\kappa^4\leq C\,N^{-2}n^{-1}$ and $C\,N^{-1}\kappa^2\leq C\,N^{-2}n^{-1/2}$.
After centering and multiplication by $N^2$, they do not contribute to \eqref{cl:conv_L1_VN}, and it is enough to prove \eqref{cl:conv_L1_VN} for the last term.
Its common-noise part $\sigma_0^2$ is of order $\kappa^2$.
It is not neglected at this stage and is controlled below by the first term of \eqref{eq:sd(ct)_decomposition}.
Moreover, for every $t\in[0,1]$, we can write 
\[
\sum_{i\neq j} c^{ii}_t c^{jj}_t = \Big(\sum_{i=1}^N c^{ii}_t\Big)^2 - \sum_{i=1}^N (c^{ii}_t)^2.
\]
Since $\sigma$ has linear growth, Lemma~\ref{lem:c_increments} entails $\|c^{ii}_t\|_{L^4} \leq C$.
Define $\bar c_t = N^{-1} \sum_i c^{ii}_t$ for $t\in[0,1]$.
Then
\[
\frac{2}{N^2(N-1)^2} \sum_{i\neq j} \int_0^1 c^{ii}_t c^{jj}_t \d t = \frac{2}{(N-1)^2} \int_0^1 \bar c_t^2 \d t + O_{L^2}(N^{-3}).
\]
Hence, it is enough to show that, uniformly in $t\in[0,1]$,
\begin{equation}
\big\|\bar c_t^2 - \EP[|\bar c_t|^2]\big\|_{L^1} \xrightarrow[N\to\infty]{} 0.
\end{equation}
We can decompose, for every $t\in[0,1]$,
\[
\big\|\bar c_t^2 - \EP[|\bar c_t|^2]\big\|_{L^1} \leq \big\|\bar c_t - \EP[\bar c_t]\big\|_{L^2} \, \left(\big\|\bar c_t - \EP[\bar c_t]\big\|_{L^2} + \big\|\bar c_t + \EP[\bar c_t]\big\|_{L^2} \right).
\]
By Lemma~\ref{lem:c_increments}, the term $\bar c_t$ and its mean are bounded in $L^2(\PP^N_\theta)$.
Therefore, the term of interest becomes
\[
\big\|\bar c_t - \EP[\bar c_t]\big\|_{L^2}, \, t\in[0,1].
\]
From now on, we work on the probability space $(\Omega,\mathcal A,\mathbf P)$ of Section~\ref{sec:proof_thm2}, which carries $\bm X$, $\bm Y$ and $\bar Y$.
Until the end of the proof of \textit{(i)}, $\E$, $\Var$ and $\|\cdot\|_{L^p}$ refer to $\mathbf P$.
For functionals of $\bm X$ alone, such as $\bar c_t$, they coincide with those under $\PP^N_\theta$.
The term $\EP[\bar c_t]$ is hardly accessible.
Hence we compare $\bar c_t$ with a proxy whose fluctuations are computable.
We choose the empirical mean of $\sigma^2(t, \bar Y^i_t, \nu_t)$.
Since the mean of a square-integrable random variable $Z$ minimises $a\mapsto\|Z-a\|_{L^2}$ over the constants, one has, for every square-integrable $Z'$,
\[
\big\|Z-\E[Z]\big\|_{L^2} \ \leq\ \big\|Z-\E[Z']\big\|_{L^2} \ \leq\ \big\|Z-Z'\big\|_{L^2}+\Var(Z')^{\frac{1}{2}},
\]
so that no factor is lost in the comparison, and we obtain
\[
\big\|\bar c_t - \EP[\bar c_t]\big\|_{L^2} \leq \Big\|\bar c_t - \frac{1}{N} \sum_{i=1}^N \sigma^2(t, \bar Y^i_t, \nu_t)\Big\|_{L^2} + \Var\Big(\frac{1}{N} \sum_{i=1}^N \sigma^2(t, \bar Y^i_t, \nu_t)\Big)^\frac{1}{2}.
\]
Therefore, we write
\begin{equation}\label{eq:sd(ct)_decomposition}
\begin{aligned}
\Big\|\bar c_t - \EP[\bar c_t]\Big\|_{L^2} &\leq \Big\|\bar c_t - \frac{1}{N} \sum_{i=1}^N \sigma^2(t,X^i_t, \mu^N_t)\Big\|_{L^2} + \Big\| \frac{1}{N} \sum_{i=1}^N \sigma^2(t,X^i_t, \mu^N_t) - \frac{1}{N} \sum_{i=1}^N \sigma^2(t,Y^i_t, \nu^N_t) \Big\|_{L^2} \\ 
&\quad+ \Big\| \frac{1}{N} \sum_{i=1}^N \sigma^2(t,Y^i_t, \nu^N_t) - \frac{1}{N} \sum_{i=1}^N \sigma^2(t, \bar Y^i_t, \nu_t) \Big\|_{L^2} + \Var\Big(\frac{1}{N} \sum_{i=1}^N \sigma^2(t, \bar Y^i_t, \nu_t)\Big)^\frac{1}{2}.
\end{aligned}
\end{equation}
The $\bar Y^i$ are independent because they do not depend on the common noise and the Brownian motions $B^i,i=1,...,N$ are independent.
Moreover, they satisfy a fourth-moment bound similar to that for the $X^i$ (see Lemma~\ref{lem:moments_uniforme}).
Thus the last term is of order $N^{-1/2}$.
By linear growth of the common noise coefficient, we have
\begin{align*}
\Big\|\bar c_t - \frac{1}{N} \sum_{i=1}^N \sigma^2(t,X^i_t, \mu^N_t)\Big\|_{L^2} &= \Big\| \frac{1}{N} \sum_{i=1}^N \sigma_0^2(t,X^i_t, \mu^N_t)\Big\|_{L^2} \\
&\leq C\, \frac{\kappa^2}{N} \sum_{i=1}^N \left(1+ \|X^i_t\|_{L^4} + \|\mathcal{W}_2(\mu^N_t, \delta_0)\|_{L^4} \right)^2,
\end{align*}
where $C$ is a positive constant independent of $N,n$ and $\kappa$.
The estimate in Lemma~\ref{lem:moments_uniforme} implies that the first term of \eqref{eq:sd(ct)_decomposition} satisfies the following bound
\[
\Big\|\bar c_t - \frac{1}{N} \sum_{i=1}^N \sigma^2(t,X^i_t, \mu^N_t)\Big\|_{L^2} \leq C\, \kappa^2,
\]
where $C$ is a positive constant independent of $N,n$ and $\kappa$.
The second and third terms of \eqref{eq:sd(ct)_decomposition} are controlled by comparing the three systems in $L^4$.
For $t\in[0,1]$ and $i\in\{1,\dots,N\}$, set
\[
f^i(t) \coloneqq \Big\|\sup_{s\leq t} \big|X^i_s - Y^i_s\big|\Big\|_{L^4}, \qquad \bar f^i(t) \coloneqq \Big\|\sup_{s\leq t} \big|Y^i_s - \bar Y^i_s\big|\Big\|_{L^4}.
\]
Lemma~\ref{lem:moments_uniforme} applies to $\bm Y$, whose law is $\PP^N_{\theta^0}$ with $\theta^0=(b,\sigma,0)\in\Theta$, and, with the same proof, to the $\bar Y^i$.
Hence the maps $\max_j f^j$ and $\max_j \bar f^j$ are non-negative, non-decreasing and bounded by a constant depending only on $L$ and $\mu_0$.
We work with the maximum over the particles because the dynamics of $X^i-Y^i$ involves all the particles through $\mathcal W_2(\mu^N_s,\nu^N_s)$.
Let $C_4$ be the constant of the Burkholder--Davis--Gundy inequality at order $4$.
For every progressively measurable process $(H_s)_{s\in[0,1]}$ and every Brownian motion $B$, this inequality and the Minkowski inequality in $L^2$ give
\begin{equation*}
\Big\|\sup_{s\leq t}\Big|\int_0^s H_u\,\d B_u\Big|\Big\|_{L^4} \leq C_4\,\Big\|\int_0^t H_u^2\,\d u\Big\|_{L^2}^{1/2} \leq C_4\Big(\int_0^t \|H_u\|_{L^4}^2\,\d u\Big)^{1/2}.
\end{equation*}

\textit{Comparison of $\bm X$ and $\bm Y$.}
The processes $X^i$ and $Y^i$ start from $X^i_0$ and are driven by the same $B^i$, so that
\begin{align}
X^i_t-Y^i_t = &\int_0^t \big(b(s,X^i_s,\mu^N_s)-b(s,Y^i_s,\nu^N_s)\big)\d s + \int_0^t \big(\sigma(s,X^i_s,\mu^N_s)-\sigma(s,Y^i_s,\nu^N_s)\big)\d B^i_s\nonumber\\
&+ \int_0^t\sigma_0(s,X^i_s,\mu^N_s)\,\d B^0_s.\nonumber
\end{align}
By the Lipschitz property of $b$ and $\sigma$ and by \eqref{eq:W_exchangeability}, the two differences of coefficients are bounded in $L^4$ by
\[
L\big(\|X^i_s-Y^i_s\|_{L^4}+\|\mathcal W_2(\mu^N_s,\nu^N_s)\|_{L^4}\big) \leq 2L\max_{1\leq j\leq N} f^j(s).
\]
Since $\sigma_0\in\calS_0(\kappa_{N,n})$, its linear growth, Lemma~\ref{lem:moments_uniforme} and \eqref{eq:W_exchangeability} give $\|\sigma_0(s,X^i_s,\mu^N_s)\|_{L^4}\leq C\,\kappa_{N,n}$.
The Minkowski inequality for the drift term and the above inequality for the two stochastic integrals yield, for every $t\in[0,1]$,
\[
f^i(t) \leq 2L \int_0^t \max_{j} f^j(s)\, \d s + 2\,C_4\,L\Big(\int_0^t \max_{j} f^j(s)^2\, \d s\Big)^\frac{1}{2} + C\,\kappa_{N,n}.
\]
The right-hand side does not depend on $i$, so the same inequality holds for $\max_j f^j(t)$.
Lemma~\ref{lem:a_la_Gronwall} with the constant map $h\equiv C\,\kappa_{N,n}$ then gives
\[
\max_{1\leq j\leq N} f^j(t) \leq C\,\kappa_{N,n}, \qquad t\in[0,1].
\]

\textit{Comparison of $\bm Y$ and $\bar Y$.}
Let $\bar\nu^N_t$ denote the empirical measure of the i.i.d. variables $\bar Y^1_t,\dots,\bar Y^N_t$.
The processes $Y^i$ and $\bar Y^i$ start from $X^i_0$ and are driven by the same $B^i$, so that
\[
Y^i_t-\bar Y^i_t = \int_0^t \big(b(s,Y^i_s,\nu^N_s)-b(s,\bar Y^i_s,\nu_s)\big)\d s + \int_0^t \big(\sigma(s,Y^i_s,\nu^N_s)-\sigma(s,\bar Y^i_s,\nu_s)\big)\d B^i_s.
\]
The triangle inequality $\mathcal W_2(\nu^N_s,\nu_s)\leq\mathcal W_2(\nu^N_s,\bar\nu^N_s)+\mathcal W_2(\bar\nu^N_s,\nu_s)$ and \eqref{eq:W_exchangeability} bound the two differences of coefficients in $L^4$ by
\[
L\big(\|Y^i_s-\bar Y^i_s\|_{L^4}+\|\mathcal W_2(\nu^N_s,\nu_s)\|_{L^4}\big) \leq 2L\max_{1\leq j\leq N} \bar f^j(s) + L\sup_{u\in[0,1]}\big\|\mathcal W_2(\bar\nu^N_u,\nu_u)\big\|_{L^4}.
\]
As above, for every $t\in[0,1]$,
\[
\max_j\bar f^j(t) \leq 2L \int_0^t \max_{j} \bar f^j(s)\, \d s + 2\,C_4\,L\Big(\int_0^t \max_{j} \bar f^j(s)^2\, \d s\Big)^\frac{1}{2} + L\,(1+C_4)\sup_{u\in[0,1]}\big\|\mathcal W_2(\bar\nu^N_u,\nu_u)\big\|_{L^4},
\]
and Lemma~\ref{lem:a_la_Gronwall} with a constant map $h$ gives
\[
\max_{1\leq j\leq N} \bar f^j(t) \leq C\sup_{u\in[0,1]}\big\|\mathcal W_2(\bar\nu^N_u,\nu_u)\big\|_{L^4}, \qquad t\in[0,1].
\]

\textit{Empirical measure of the i.i.d. particles.}
Fix $u\in[0,1]$.
The variables $\bar Y^1_u,\dots,\bar Y^N_u$ are i.i.d. with law $\nu_u$, and $\int_\R|x|^8\,\nu_u(\mathrm{d}x)=\E\big[|\bar Y^1_u|^8\big]\leq C$ by the moment bounds on $\bar Y^1$, since $p\geq8$.
Applied in dimension $1$ to the Wasserstein distance of order $2$ with the moment of order $8$, \cite[Theorem~1]{fournier2015rate} gives
\[
\E\big[\mathcal W_2(\bar\nu^N_u,\nu_u)^2\big] \leq C\,\Big(\int_\R|x|^8\,\nu_u(\mathrm{d}x)\Big)^{1/4}\big(N^{-1/2}+N^{-3/4}\big) \leq C\,N^{-1/2},
\]
where the constant of \cite[Theorem~1]{fournier2015rate} is numerical.
Moreover, $\mathcal W_2(\bar\nu^N_u,\nu_u)\leq\mathcal W_2(\bar\nu^N_u,\delta_0)+\mathcal W_2(\nu_u,\delta_0)$ is bounded in $L^8$ by \eqref{eq:W_exchangeability} and the same moment bounds.
The interpolation inequality $\|Z\|_{L^4}\leq\|Z\|_{L^2}^{1/3}\,\|Z\|_{L^8}^{2/3}$ then shows that $\sup_{u\in[0,1]}\big\|\mathcal W_2(\bar\nu^N_u,\nu_u)\big\|_{L^4}$ tends to $0$ as $N\to\infty$, uniformly in $(b,\sigma)$.

\textit{Conclusion.}
By the Lipschitz property and the linear growth of $\sigma$, the Cauchy--Schwarz inequality, Lemma~\ref{lem:moments_uniforme} and \eqref{eq:W_exchangeability}, for every $i$ and every $t\in[0,1]$,
\[
\begin{aligned}
\big\|\sigma^2(t,X^i_t, \mu^N_t) - \sigma^2(t,Y^i_t, \nu^N_t)\big\|_{L^2} &\leq C\max_{1\leq j\leq N} f^j(t) \leq C\,\kappa_{N,n}, \\
\big\|\sigma^2(t,Y^i_t, \nu^N_t) - \sigma^2(t,\bar Y^i_t, \nu_t)\big\|_{L^2} &\leq C\Big(\max_{1\leq j\leq N} \bar f^j(t)+\sup_{u\in[0,1]}\big\|\mathcal W_2(\bar\nu^N_u,\nu_u)\big\|_{L^4}\Big) \\
&\leq C\sup_{u\in[0,1]}\big\|\mathcal W_2(\bar\nu^N_u,\nu_u)\big\|_{L^4}.
\end{aligned}
\]
By the Minkowski inequality, the second and third terms of \eqref{eq:sd(ct)_decomposition} are bounded by $C\,\kappa_{N,n}$ and $C\sup_{u\in[0,1]}\big\|\mathcal W_2(\bar\nu^N_u,\nu_u)\big\|_{L^4}$, where $C$ depends only on $L$ and $\mu_0$, and neither on $t$ nor on $\theta$.
Both bounds tend to $0$, uniformly in $\theta\in\Theta(\kappa_{N,n})$.
Therefore, we can deduce that
\[
\Big\|\bar c_t - \EP[\bar c_t]\Big\|_{L^2} \xrightarrow[n\to\infty]{} 0.
\]
The first step of the proof implies that the last inequality concludes the proof of Lemma~\ref{lem:relative_consistency}--\textit{(i)}.
\medskip

\textit{(ii)}
Throughout the proof of \textit{(ii)}, we assume that $N\leq n$.
Expectations and norms are taken under $\PP^N_\theta$ with $\sigma_0\in\calS_0(\kappa_{N,n})$, and $C$ denotes a constant depending only on $L$, $\underline\sigma$ and $\mu_0$, whose value may change from line to line.
Since $\bar{V}^N\geq c\,N^{-2}$ by Lemma~\ref{lem:v_two_sided}, it is enough to prove that $\|V^{N,n}-V^N\|_{L^1}\leq C\,N^{-2}(N/n)^{1/2}$.
The idea is to express $V^{N,n}$ in terms of the martingale difference array $(\xi^{N,n}_m)_{1\leq m\leq n}$ of Section~\ref{sec:proof_clt}, whose conditional variances and fourth moments are controlled by Lemmas~\ref{lem:cond_variance} and~\ref{lem:lyapunov}.

\smallskip
\textit{Step 1.}
We first rewrite $V^{N,n}$.
Recall the expression of $g_m$ obtained from the It\^o formula at the beginning of Section~\ref{sec:proof_clt}, and recall that $K^j_s=\sum_{i\neq j}(X^i_s-X^i_{t_{m-1}})$ for $s\in I_m$.
Writing $\d X^j_s=b^j_s\,\d s+\d M^j_s$ and exchanging the sums over $i$ and $j$, we get, for every $m=1,\dots,n$,
\[
g_m = 2\sum_{j=1}^N\int_{I_m}K^j_s\,\d M^j_s + 2\sum_{j=1}^N\int_{I_m}K^j_s\,b^j_s\,\d s + \int_{I_m}g(s)\,\d s.
\]
By definition of $\xi^{N,n}_m$, the first term on the right-hand side equals $N(N-1)\,n^{-1/2}\,\xi^{N,n}_m$.
Hence
\begin{equation}\label{eq:gm_xi_r}
\frac{\sqrt n}{N(N-1)}\,g_m = \xi^{N,n}_m + r^{N,n}_m, \qquad r^{N,n}_m \coloneqq \frac{\sqrt n}{N(N-1)}\bigg(2\sum_{j=1}^N\int_{I_m}K^j_s\,b^j_s\,\d s + \int_{I_m}g(s)\,\d s\bigg).
\end{equation}
Plugging \eqref{eq:gm_xi_r} into the expression \eqref{eq:def_VN_matrix_form} of $V^{N,n}$, we obtain
\[
V^{N,n} = \sum_{m=1}^{n-1}\big(\xi^{N,n}_m + r^{N,n}_m\big)\big(\xi^{N,n}_m+r^{N,n}_m-\xi^{N,n}_{m+1}-r^{N,n}_{m+1}\big).
\]
We expand the products, we add the term $m=n$ to the sum of the squares $(\xi^{N,n}_m)^2$, and we add and subtract the conditional expectations of these squares.
This yields
\begin{equation}\label{eq:VNn_decomp}
V^{N,n} - V^N = \calR_1 + \calR_2 - \calR_3 - \calR_4 + \calR_5,
\end{equation}
where
\begin{align*}
\calR_1 &\coloneqq \sum_{m=1}^{n}\Big(\big(\xi^{N,n}_m\big)^2-\EP\big[\big(\xi^{N,n}_m\big)^2\mid\calF_{t_{m-1}}\big]\Big), \qquad \calR_2 \coloneqq \sum_{m=1}^{n}\EP\big[\big(\xi^{N,n}_m\big)^2\mid\calF_{t_{m-1}}\big]-V^N, \\
\calR_3 &\coloneqq \big(\xi^{N,n}_n\big)^2, \qquad \calR_4 \coloneqq \sum_{m=1}^{n-1}\xi^{N,n}_m\,\xi^{N,n}_{m+1}, \\
\calR_5 &\coloneqq \sum_{m=1}^{n-1}\Big(2\,\xi^{N,n}_m\,r^{N,n}_m+\big(r^{N,n}_m\big)^2-\xi^{N,n}_m\,r^{N,n}_{m+1}-r^{N,n}_m\,\xi^{N,n}_{m+1}-r^{N,n}_m\,r^{N,n}_{m+1}\Big),
\end{align*}
with the convention that a sum over an empty set of indices vanishes.
We bound the $L^1$-norm of each of these five terms.

\smallskip
\textit{Step 2.}
We collect the moment bounds on $\xi^{N,n}_m$ and $r^{N,n}_m$.
Recall from the proof of Lemma~\ref{lem:lyapunov} that $\xi^{N,n}_m=2\sqrt n\,(N(N-1))^{-1}\Delta^n_mS$, where $S$ is a continuous $\FF$-martingale, and that $\xi^{N,n}_m$ has a finite fourth moment.
In particular, $\xi^{N,n}_m$ is $\calF_{t_m}$-measurable and $\EP[\xi^{N,n}_m\mid\calF_{t_{m-1}}]=0$.
Lemma~\ref{lem:lyapunov}, applied with $\kappa=\kappa_{N,n}$, and the identity $\kappa_{N,n}^8=N^{-4}n^{-2}$ give
\begin{equation}\label{eq:xi_fourth}
\sum_{m=1}^n\EP\big[\big(\xi^{N,n}_m\big)^4\big]\leq C\,N^{-4}\,n^{-1}.
\end{equation}
By Jensen's inequality and the Cauchy--Schwarz inequality for sums, we deduce
\begin{equation}\label{eq:xi_second}
\sum_{m=1}^n\EP\big[\big(\xi^{N,n}_m\big)^2\big]\leq\sum_{m=1}^n\EP\big[\big(\xi^{N,n}_m\big)^4\big]^{1/2}\leq n^{1/2}\bigg(\sum_{m=1}^n\EP\big[\big(\xi^{N,n}_m\big)^4\big]\bigg)^{1/2}\leq C\,N^{-2}.
\end{equation}
We turn to $r^{N,n}_m$.
Lemma~\ref{lem:K_moments} with $q=4$ and $\kappa=\kappa_{N,n}$ gives $\|K^j_s\|_{L^4}\leq C\,(N n^{-1/2}+N^{1/2}+N\kappa_{N,n})\,n^{-1/2}$ for every $s\in I_m$.
Since $N\kappa_{N,n}=N^{1/2}n^{-1/4}\leq N^{1/2}$ and $N n^{-1/2}\leq N^{1/2}$, this reads $\|K^j_s\|_{L^4}\leq C\,N^{1/2}n^{-1/2}$.
Moreover, $\sup_{t\in[0,1]}\|b^j_t\|_{L^4}\leq C$ by the linear growth of $b$ and Lemma~\ref{lem:moments_uniforme}, as in the proof of Lemma~\ref{lem:drift_remainder}.
Since $I_m$ has length $n^{-1}$, the Minkowski and Cauchy--Schwarz inequalities yield
\[
\bigg\|\sum_{j=1}^N\int_{I_m}K^j_s\,b^j_s\,\d s\bigg\|_{L^2}\leq\sum_{j=1}^N\int_{I_m}\big\|K^j_s\big\|_{L^4}\,\big\|b^j_s\big\|_{L^4}\,\d s\leq C\,N^{3/2}\,n^{-3/2}.
\]
Lemma~\ref{lem:c_increments} with $q=2$ and $\kappa=\kappa_{N,n}$ gives $\|c^{ik}_s\|_{L^2}\leq C\,\kappa_{N,n}^2$ for $i\neq k$.
Since $g(s) = \sum_{i\neq k}c^{ik}_s$, we get $\|g(s)\|_{L^2} \leq C\,N^2\kappa_{N,n}^2=C\,N\,n^{-1/2}$, so that $\|\int_{I_m}g(s)\,\d s\|_{L^2}\leq C\,N\,n^{-3/2}\leq C\,N^{3/2}\,n^{-3/2}$.
Since $N(N-1)\geq N^2/2$, the definition \eqref{eq:gm_xi_r} of $r^{N,n}_m$ and the last two bounds give $\|r^{N,n}_m\|_{L^2}\leq C\,N^{-1/2}\,n^{-1}$ for every $m=1,\dots,n$, and therefore
\begin{equation}\label{eq:r_second}
\sum_{m=1}^n\big\|r^{N,n}_m\big\|_{L^2}^2\leq C\,N^{-1}\,n^{-1}=C\,N^{-2}\,\frac{N}{n}.
\end{equation}

\smallskip
\textit{Step 3.}
We bound the martingale terms $\calR_1$ and $\calR_4$.
The summands of $\calR_1$ are square integrable by \eqref{eq:xi_fourth}, and they form a martingale difference sequence with respect to $(\calF_{t_m})_{0\leq m\leq n}$.
They are therefore orthogonal in $L^2$.
Since the conditional variance of $(\xi^{N,n}_m)^2$ given $\calF_{t_{m-1}}$ is bounded by its conditional second moment, we obtain
\[
\EP\big[\calR_1^2\big]=\sum_{m=1}^n\EP\Big[\Big(\big(\xi^{N,n}_m\big)^2-\EP\big[\big(\xi^{N,n}_m\big)^2\mid\calF_{t_{m-1}}\big]\Big)^2\Big]\leq\sum_{m=1}^n\EP\big[\big(\xi^{N,n}_m\big)^4\big]\leq C\,N^{-4}\,n^{-1}.
\]
For $\calR_4$, the product $\xi^{N,n}_m\,\xi^{N,n}_{m+1}$ is $\calF_{t_{m+1}}$-measurable and square integrable by the Cauchy--Schwarz inequality and \eqref{eq:xi_fourth}.
Moreover, since $\xi^{N,n}_m$ is $\calF_{t_m}$-measurable,
\[
\EP\big[\xi^{N,n}_m\,\xi^{N,n}_{m+1}\mid\calF_{t_m}\big]=\xi^{N,n}_m\,\EP\big[\xi^{N,n}_{m+1}\mid\calF_{t_m}\big]=0.
\]
The summands of $\calR_4$ thus form a square-integrable martingale difference sequence with respect to $(\calF_{t_{m+1}})_{0\leq m\leq n-1}$, and they are orthogonal in $L^2$.
The Cauchy--Schwarz inequality and the inequality $2xy\leq x^2+y^2$ then give
\begin{align*}
\EP\big[\calR_4^2\big]=\sum_{m=1}^{n-1}\EP\big[\big(\xi^{N,n}_m\big)^2\big(\xi^{N,n}_{m+1}\big)^2\big]&\leq\sum_{m=1}^{n-1}\EP\big[\big(\xi^{N,n}_m\big)^4\big]^{1/2}\,\EP\big[\big(\xi^{N,n}_{m+1}\big)^4\big]^{1/2} \\
&\leq\sum_{m=1}^{n}\EP\big[\big(\xi^{N,n}_m\big)^4\big]\leq C\,N^{-4}\,n^{-1}.
\end{align*}
Consequently, $\|\calR_1\|_{L^1}+\|\calR_4\|_{L^1}\leq\|\calR_1\|_{L^2}+\|\calR_4\|_{L^2}\leq C\,N^{-2}\,n^{-1/2}$.

\smallskip
\textit{Step 4.}
We bound $\calR_2$ and $\calR_3$.
Since $\sigma_0\in\calS_0(\kappa_{N,n})$ and $N\leq n$, Lemma~\ref{lem:cond_variance} gives $\|\calR_2\|_{L^1}\leq C\,\bar{V}^N\,(n^{-1/2}+N\,n^{-1})$.
By Lemma~\ref{lem:v_two_sided} with $\kappa=\kappa_{N,n}$ and the identity $\kappa_{N,n}^4=N^{-2}n^{-1}$, we have $\bar{V}^N\leq C\,N^{-2}$, hence $\|\calR_2\|_{L^1}\leq C\,N^{-2}\,(n^{-1/2}+N\,n^{-1})$.
For the boundary term, Jensen's inequality and \eqref{eq:xi_fourth} give
\[
\|\calR_3\|_{L^1}=\EP\big[\big(\xi^{N,n}_n\big)^2\big]\leq\EP\big[\big(\xi^{N,n}_n\big)^4\big]^{1/2}\leq C\,N^{-2}\,n^{-1/2}.
\]

\smallskip
\textit{Step 5.}
We bound $\calR_5$ and conclude.
By the Cauchy--Schwarz inequality in expectation and then for sums, together with \eqref{eq:xi_second} and \eqref{eq:r_second},
\[
\sum_{m=1}^{n}\big\|\xi^{N,n}_m\,r^{N,n}_m\big\|_{L^1}\leq\bigg(\sum_{m=1}^n\EP\big[\big(\xi^{N,n}_m\big)^2\big]\bigg)^{1/2}\bigg(\sum_{m=1}^n\big\|r^{N,n}_m\big\|_{L^2}^2\bigg)^{1/2}\leq C\,N^{-2}\,\sqrt{\frac{N}{n}}.
\]
The same argument applies to the sums of $\|\xi^{N,n}_m\,r^{N,n}_{m+1}\|_{L^1}$ and of $\|r^{N,n}_m\,\xi^{N,n}_{m+1}\|_{L^1}$ over $m=1,\dots,n-1$, with the same bound.
Finally, the inequality $2xy\leq x^2+y^2$ and \eqref{eq:r_second} show that the sums of $\|(r^{N,n}_m)^2\|_{L^1}$ and of $\|r^{N,n}_m\,r^{N,n}_{m+1}\|_{L^1}$ are both bounded by $C\,N^{-2}\,N\,n^{-1}$.
We obtain $\|\calR_5\|_{L^1}\leq C\,N^{-2}\,\big((N/n)^{1/2}+N/n\big)$.
Gathering this bound with those of Steps~3 and~4 in \eqref{eq:VNn_decomp}, we get
\[
\big\|V^{N,n}-V^N\big\|_{L^1}\leq C\,N^{-2}\,\Big(n^{-1/2}+\frac{N}{n}+\sqrt{\frac{N}{n}}\Big).
\]
Since $N\geq2$, we have $n^{-1/2}\leq(N/n)^{1/2}$, and since $N\leq n$, we have $N/n\leq(N/n)^{1/2}$.
The right-hand side is therefore bounded by $C\,N^{-2}\,(N/n)^{1/2}$.
Dividing by $\bar{V}^N\geq c\,N^{-2}$ gives the result \textit{(ii)}.
\medskip

\textit{(iii)}
By the triangle inequality, $\|V^{N,n}/\bar{V}^N-1\|_{L^1}\leq\|(V^{N,n}-V^N)/\bar{V}^N\|_{L^1}+\|V^N/\bar{V}^N-1\|_{L^1}$.
The supremum of the right-hand side over the class tends to $0$ by \textit{(i)}, \textit{(ii)} and $N=o(n)$.
Moreover, since $\bar{V}^N>0$, we have $\{V^{N,n}\leq0\}\subset\{|V^{N,n}/\bar{V}^N-1|\geq1\}$, and Markov's inequality bounds the probability of this event by $\|V^{N,n}/\bar{V}^N-1\|_{L^1}$.
This gives the second assertion.
\medskip

\textit{(iv)}
Fix $\varepsilon>0$, and set $A=V^N/\bar{V}^N$ and $B=V^{N,n}/\bar{V}^N$.
On $\{|B-1|\leq1/2\}$, we have $B\geq 1/2$, hence $V^{N,n}>0$ and
\[
\Big|\frac{V^N}{V^{N,n}}-1\Big| = \frac{|A-B|}{B} \leq 2\big(|A-1|+|B-1|\big).
\]
The event of the claim is therefore contained in $\{|B-1|>1/2\}\cup\{|A-1|+|B-1|>\varepsilon/2\}$, and Markov's inequality bounds its probability by $(2+2/\varepsilon)\,(\|A-1\|_{L^1}+\|B-1\|_{L^1})$.
The supremum of this bound over the class tends to $0$ by \textit{(i)} and \textit{(iii)}.
\end{proof}

\medskip

\bigskip 

\section*{Declaration of generative AI use}
During the preparation of this work, the authors used Claude (Anthropic) to help reorganise and edit the text, to write parts of the code for the numerical experiments, and to obtain feedback on drafts.
The authors also used open-weight large language models to check the proofs.
The authors checked all mathematical statements, proofs and numerical results, and take full responsibility for the content of the publication.

\appendix

\section{Finite-sample checks on simulated data}\label{sec:appendix_clt}

This appendix complements Section~\ref{sec:simulated}.
We check the detection scale $\kappa_{N,n}$ of Theorem~\ref{thm:test_local_alternative}, then the Gaussian approximation of Proposition~\ref{prop:clt_joint}, and we illustrate Remark~\ref{rem:sharpness_N}.
Throughout, the \emph{empirical level} is the rejection rate of the test under $H_0$.

\subsubsection*{Detection scale $\kappa_{N,n}$ and detection threshold.}
We first derive the prediction~\eqref{eq:threshold_closed_form} used in Section~\ref{sec:simulated}.
For constant coefficients, a direct computation gives $F^N = \sigma_0^2$ and
\begin{equation}\label{eq:V_explicit}
V^N = 2\sigma_0^4 + \frac{4\, \sigma_0^2\, \sigma^2}{N} + \frac{2\, \sigma^4}{N(N-1)}.
\end{equation}
Along the local alternatives $\sigma_0=\rho\,\kappa_{N,n}$, the three terms of~\eqref{eq:V_explicit} are of order $N^{-2}n^{-1}$, $N^{-2}n^{-1/2}$ and $N^{-2}$ respectively, so the last one dominates.
This dominant term is exactly the value of $V^N$ under $H_0$.
Under the alternative, Slutsky's lemma combined with Proposition~\ref{prop:clt_joint} implies that $U^{N,n}$ has approximately the same distribution as $S^{N,n} + Z$ with $Z\sim\calN(0,1)$, so that
\begin{equation}\label{eq:typeII-formula}
\PP^N_\theta\! \left(U^{N,n} \leq q_{1-\alpha} \right) \approx \Phi\!\left(q_{1-\alpha} - S^{N,n}\right).
\end{equation}
This is the approximate probability that the test does not reject $H_0$, so that its power is approximately $\Phi(S^{N,n}-q_{1-\alpha})$.
Using $V^N \sim 2\sigma^4/N(N-1)$, the power equals $1/2$ when $S^{N,n}=q_{1-\alpha}$, that is, when
\begin{equation}\label{eq:threshold_closed_form}
\sigma_0^2\sim q_{1-\alpha} \, \sigma^2\sqrt{\frac{2}{n\,N(N-1)}} \sim \sqrt2\, q_{1-\alpha}\,\sigma^2\,\kappa_{N,n}^2.
\end{equation}
Equivalently, $\gamma(\rho)=q_{1-\alpha}$, which is the point where the limiting power $\Phi(\gamma(\rho)-q_{1-\alpha})$ of Theorem~\ref{thm:test_local_alternative}--\textit{(i)} equals $1/2$.
For $\alpha=0.05$ and $\sigma=1$, this gives $\rho^2\approx2.33$.
In other words, the test detects with probability $1/2$ a common noise of variance about $2.33\,\kappa_{N,n}^2$.
The probability $1/2$ is a convention, chosen because the threshold then has the simple form~\eqref{eq:threshold_closed_form}.
Any other power level in $(\alpha,1)$ only changes the constant in front of $\kappa_{N,n}^2$ in~\eqref{eq:threshold_closed_form}, not the rate.

To check this prediction, we use the model~\eqref{eq:MKV_sim}.
Its drift has a non-zero empirical mean, which is the unfavourable case for the level (Remark~\ref{rem:sharpness_N}), so we stay in the joint regime~\eqref{eq:joint_regime}.
We take $N=\lfloor n^{0.3}\rfloor$ and $N=\lfloor n^{0.4}\rfloor$, for $n\in\{1000,2000,4000,8000,16000,32000\}$.
This gives $N$ from $7$ to $63$ and $N/\sqrt n\leq0.48$ in all configurations.
For each configuration, we use $2000$ replications and the local alternatives $\sigma_0=\rho\,\kappa_{N,n}$ with $\rho^2\in[0,6]$, with the same random numbers for all values of $\rho$.
The empirical level lies between $0.048$ and $0.058$ for $\alpha=0.05$, in line with the constant-drift approximation of Remark~\ref{rem:sharpness_N}, between $0.052$ and $0.059$.

\begin{figure}[h]
    \centering
    \begin{subfigure}[t]{0.49\textwidth}
        \centering
        \includegraphics[width=\textwidth]{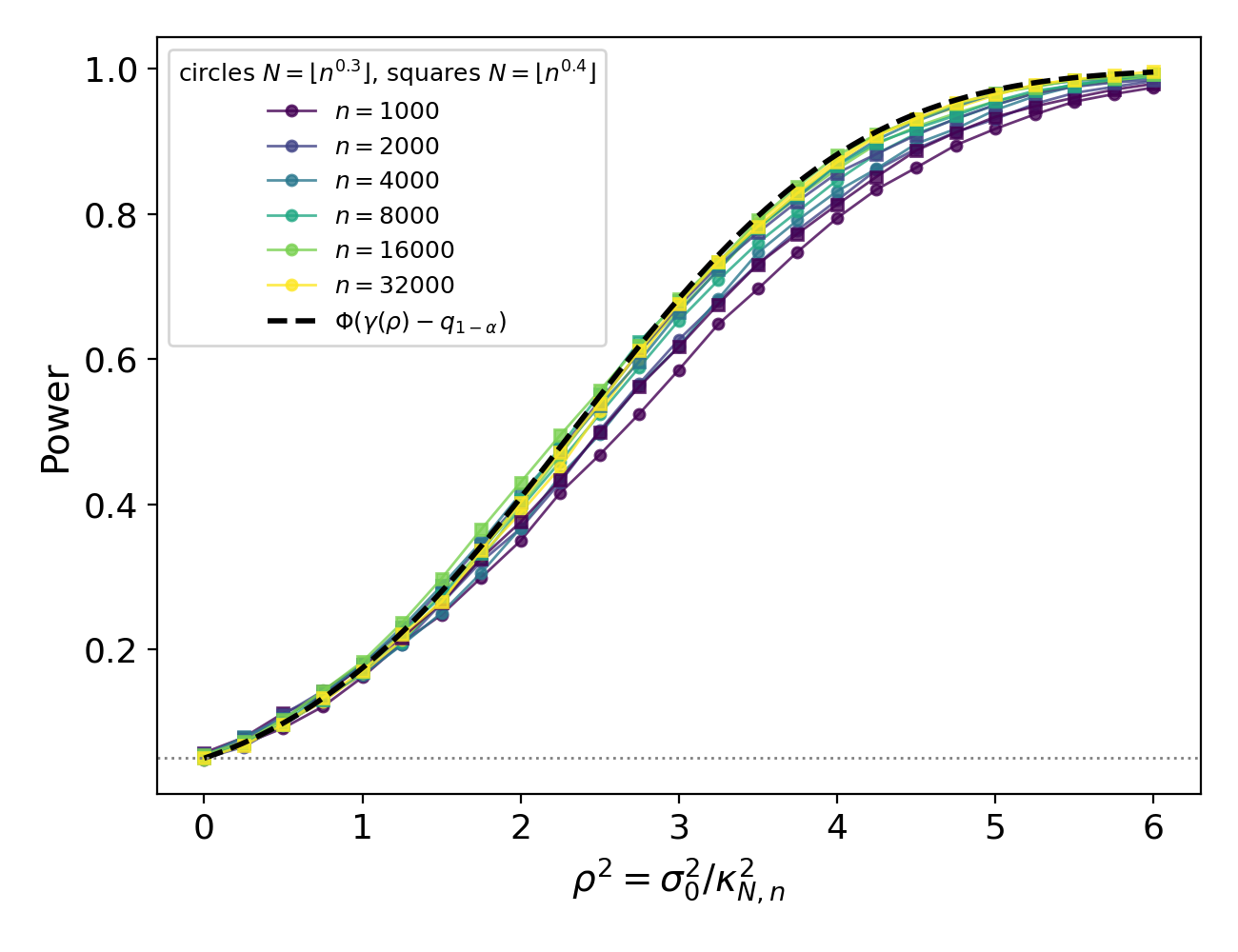}
        \subcaption{Power as a function of $\rho^2=\sigma_0^2/\kappa_{N,n}^2$, with the limiting power $\Phi(\gamma(\rho)-q_{1-\alpha})$ (dashed).}
        \label{fig:power}
    \end{subfigure} \hfill
    \begin{subfigure}[t]{0.49\textwidth}
        \centering
        \includegraphics[width=\textwidth]{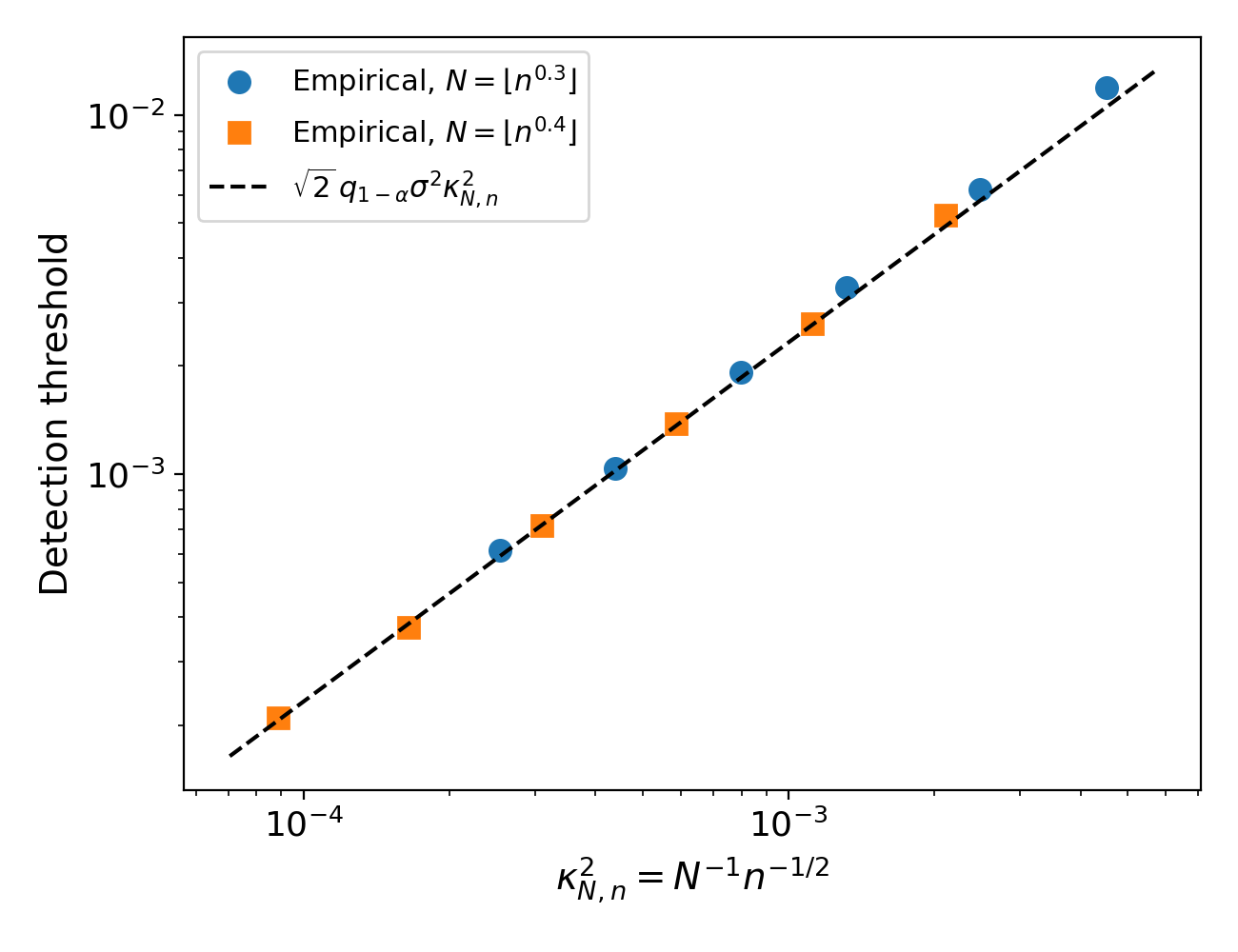}
        \subcaption{Detection threshold against $\kappa_{N,n}^2$ on a log-log scale, with the line~\eqref{eq:threshold_closed_form} (dashed).}
        \label{fig:threshold}
    \end{subfigure}
    \caption{The test detects a common noise at the scale $\kappa_{N,n}=N^{-1/2}n^{-1/4}$.
Circles correspond to $N=\lfloor n^{0.3}\rfloor$ and squares to $N=\lfloor n^{0.4}\rfloor$, for $n$ from $1000$ to $32000$ ($b(t,x,\mu)=1/2-(x-\int y\,\mu(\mathrm{d}y))$, $\sigma=1$, $2000$ replications, $\alpha=0.05$).}
    \label{fig:power-threshold}
\end{figure}

Figure~\ref{fig:power-threshold} compares the prediction with the simulations.
The left panel displays the power as a function of $\rho^2$.
The curves of all configurations collapse onto the limiting power $\Phi(\gamma(\rho)-q_{1-\alpha})$, and the agreement improves as $n$ grows.
The small gap at $n=1000$ is consistent with the middle term of~\eqref{eq:V_explicit}, which lowers the signal-to-noise ratio when $n$ is small.
The right panel displays, on a log-log scale, the empirical detection threshold, estimated by linear interpolation of the power curve, against $\kappa_{N,n}^2$.
The points lie on the line~\eqref{eq:threshold_closed_form}, with a fitted slope of $1.03$, and the two families of points, which correspond to two growth rates of $N$, lie on the same line.
The corresponding values of $\rho^2$ range from $2.64$ at $n=1000$ to between $2.27$ and $2.41$ for $n\geq8000$, against the predicted value $2.33$.

\emph{Details on Figure~\ref{fig:power_vs_N}.}
In this experiment, $n=90000$ and $N\in\{2,5,10,30,100,300\}$.
The solid lines are the approximation $\Phi(S^{N,n}-q_{1-\alpha})$ of the power deduced from~\eqref{eq:typeII-formula}, with $S^{N,n}$ replaced by $\sqrt{n/V^N}\,F^N$ and $V^N$ given by~\eqref{eq:V_explicit}.
From $N=2$ to $N=300$, the detection threshold decreases by a factor $234$, while the first expression in~\eqref{eq:threshold_closed_form} predicts $\sqrt{300\cdot299/2}\approx212$.
At $N=300$, $N/\sqrt n=1$, and the slightly lower threshold is consistent with the upward shift of the statistic caused by a non-zero average drift (Remark~\ref{rem:sharpness_N}).

\subsubsection*{Distribution of $U^{N,n}$.}
We use the model~\eqref{eq:MKV_sim}, $N=27$ and $n=4000$, so that $N=\lfloor n^{0.4}\rfloor$, and $2000$ independent replications.
Table~\ref{tab:moments} reports the empirical moments and rejection rates, under $H_0$ and under the fixed alternative $\sigma_0 = 1$.
Under $H_0$, the four moments are in close agreement with those of a standard Gaussian variable, and the empirical level matches the nominal value $\alpha = 0.05$.
Under the alternative, the statistic is shifted to the right, and the rejection rate equals one, in line with the consistency of Theorem~\ref{thm:test_level_alpha}--\textit{(ii)}.

\begin{table}[h]
\centering
\begin{tabular}{lccc}
\toprule
 & $H_0$ & Alternative & $\calN(0,1)$ \\
\midrule
Mean & 0.04 & 43.16 & 0 \\
Variance & 0.99 & 0.82 & 1 \\
Skewness & -0.05 & -0.07 & 0 \\
Excess kurtosis & 0.06 & 0.13 & 0 \\
Rejection rate ($\alpha=0.05$) & 0.054 & 1 & 0.05 \\
\bottomrule
\end{tabular}
\caption{Empirical moments of $U^{N,n}$ under $H_0$ and under the alternative $\sigma_0 = 1$, compared with the standard normal reference ($N=27$, $n=4000$, $2000$ replications).}
\label{tab:moments}
\end{table}

\begin{figure}[h]
    \centering
    \begin{subfigure}[t]{0.45\textwidth}
        \centering
        \includegraphics[width=\textwidth]{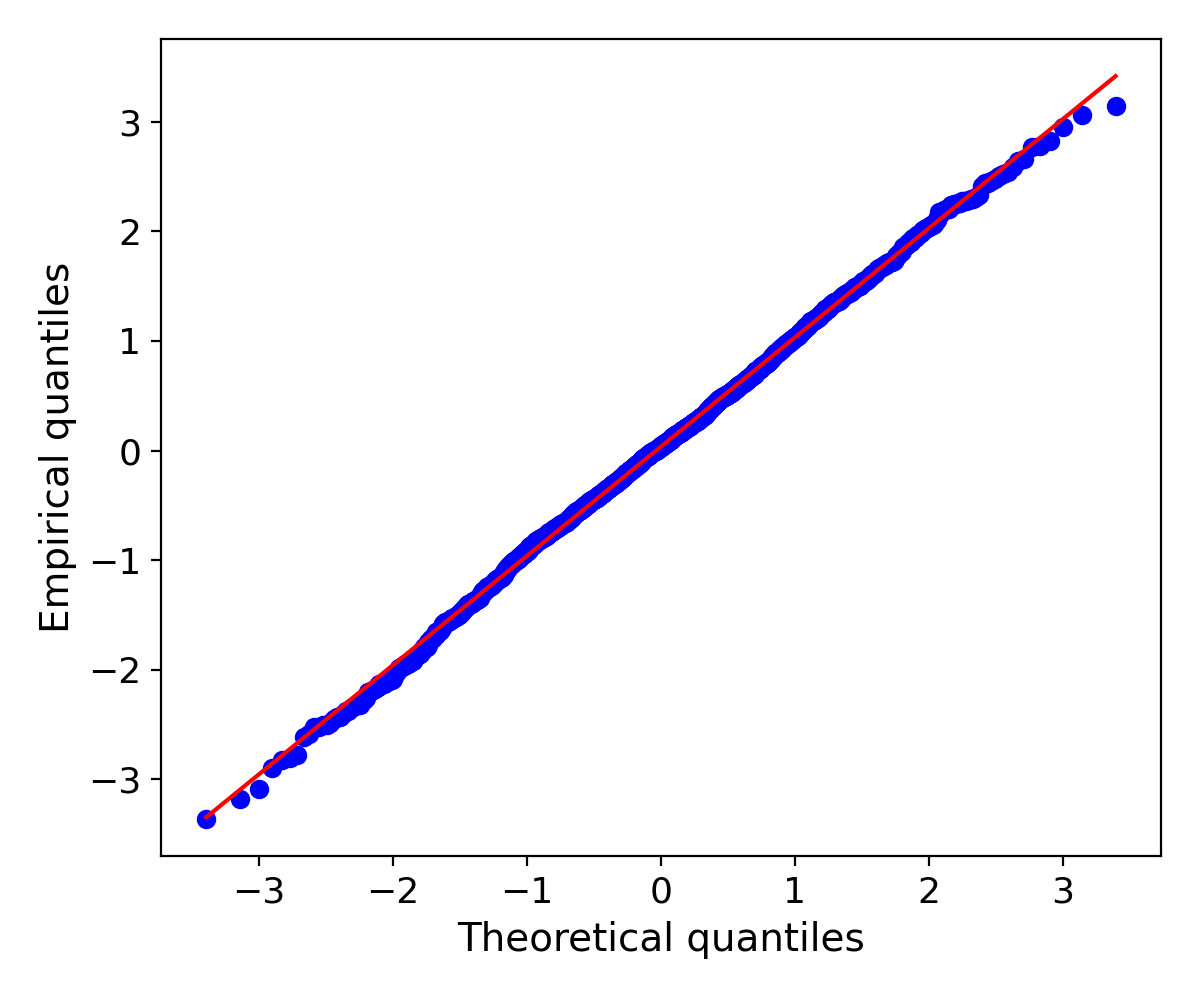}
        \subcaption{QQ-plot under $H_0$.}
        \label{fig:qq_H0}
    \end{subfigure} \hfill
    \begin{subfigure}[t]{0.45\textwidth}
        \centering
        \includegraphics[width=\textwidth]{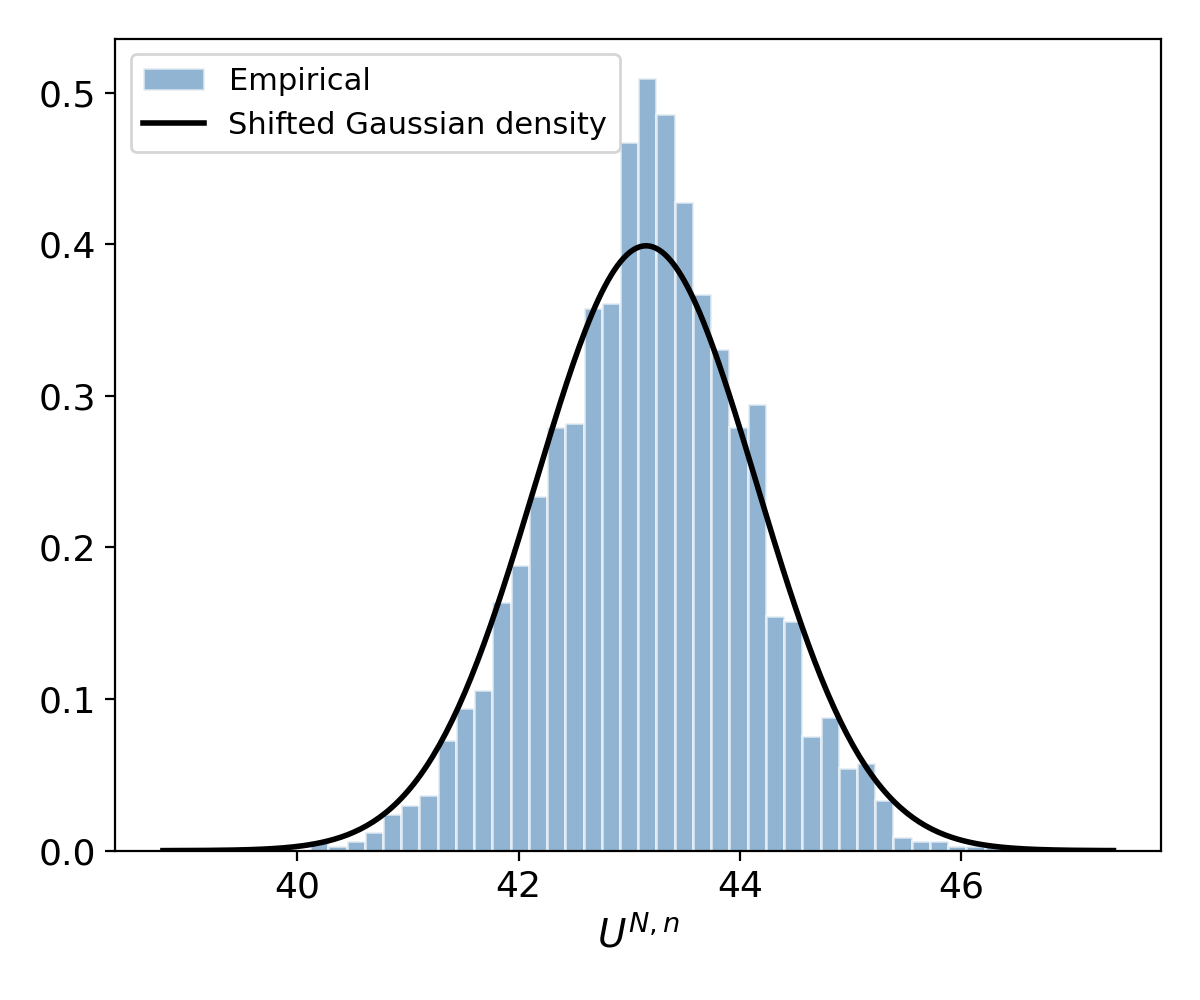}
        \subcaption{Empirical histogram under the alternative, overlaid with a unit-variance Gaussian density centered at the average of $S^{N,n}$.}
        \label{fig:hist_H1}
    \end{subfigure}
    \caption{Finite-sample distribution of $U^{N,n}$ ($N = 27$, $n = 4000$, $2000$ replications).
The QQ-plot confirms the Gaussian limit under $H_0$, and the histogram shows the shift by $S^{N,n}$ under the alternative, as a heuristic benchmark.}
    \label{fig:CLT_check}
\end{figure}

Figure~\ref{fig:CLT_check} complements the table graphically.
The left panel shows the QQ-plot of $U^{N,n}$ against $\calN(0,1)$ under $H_0$.
The right panel displays the empirical histogram of $U^{N,n}$ under the alternative, with a unit-variance Gaussian density centered at the Monte Carlo average of the signal term $S^{N,n} = \sqrt{n/V^{N,n}} \, F^N$ defined in~\eqref{eq:def_MNn_SNn}.
This density is only a heuristic benchmark, since Proposition~\ref{prop:clt_joint} is proved along local alternatives only.
The location is well captured, while the empirical variance, $0.82$, is smaller than one.
This is expected under a fixed alternative.
There, $S^{N,n}$ is of order $\sqrt n$, so the fluctuations of $V^{N,n}$, which are positively correlated with those of $F^{N,n}$, contribute to $U^{N,n}$ at order one.
For instance, in the limiting case where the increments reduce to the common noise, a direct simulation with $n=4000$ gives a variance of $U^{N,n}$ close to $0.84$.
Under $H_0$, which is what matters for the level, $U^{N,n}$ is thus already close to $\calN(0,1)$ for $N=27$ and $n=4000$.

\subsubsection*{Role of the condition $N=o(n^{1/2})$.}
\begin{figure}[h]
    \centering
    \includegraphics[width=0.6\textwidth]{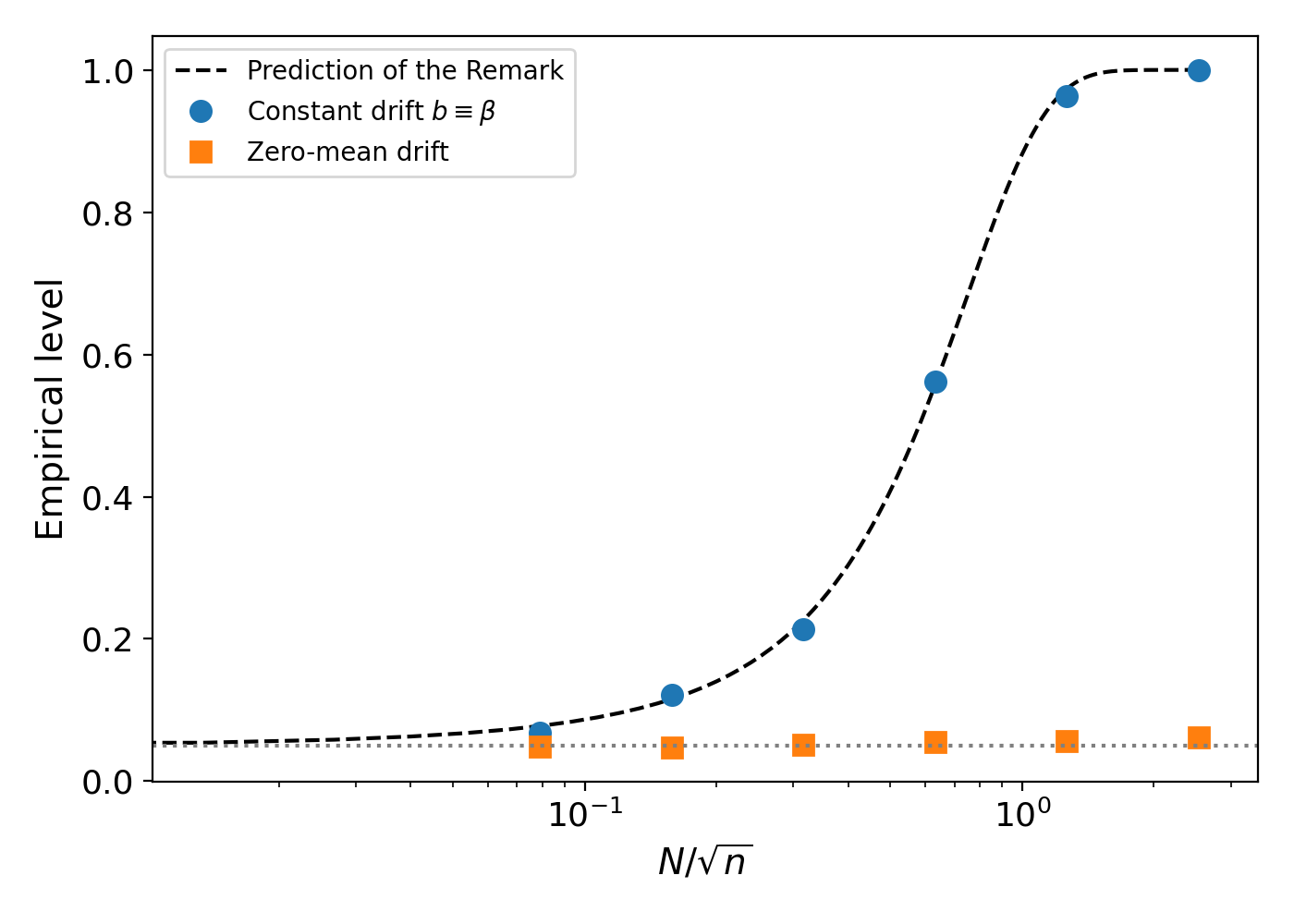}
    \caption{Empirical level as a function of $N/\sqrt n$ ($n=16000$, $1000$ replications, $\alpha=0.05$), for the constant drift $b\equiv2$ (circles) and for the zero-mean drift (squares).
The dashed line is the prediction of Remark~\ref{rem:sharpness_N}.}
    \label{fig:level_sharpness}
\end{figure}

We consider the model of Remark~\ref{rem:sharpness_N}, with constant drift $b\equiv\beta$, $\beta=2$, $\sigma=1$ and $\sigma_0=0$, for $n=16000$, $N\in\{10,20,40,80,160,320\}$ and $1000$ replications.
By Remark~\ref{rem:sharpness_N}, $U^{N,n}$ is then approximately Gaussian with unit variance and mean $\beta^2\sqrt{N(N-1)}/(\sqrt2\,\sigma^2\sqrt n)$, and the empirical level is approximately $\Phi$ evaluated at this mean minus $q_{1-\alpha}$.
For comparison, we use the same $(N,n)$ with the zero-mean drift $b(t,x,\mu)=-\left(x-\int y\,\mu(\mathrm{d}y)\right)$, for which $\sum_{i=1}^N b(t,X^i_t,\mu^N_t)=0$.
Figure~\ref{fig:level_sharpness} shows that, with constant drift, the empirical level follows this prediction, from $0.068$ at $N/\sqrt n\approx0.08$ to $1$ at $N/\sqrt n\approx2.5$.
With the zero-mean drift, the empirical level stays between $0.047$ and $0.062$.
In these two models, the level distortion is thus driven by the empirical mean of the drifts.
The experiments of Section~\ref{sec:simulated} and of this appendix deliberately use a drift with non-zero mean, which is the unfavourable case.
With $\beta=1/2$, the constant-drift approximation of Remark~\ref{rem:sharpness_N} then gives a level of at most $0.059$ for the configurations of the detection-scale check above, where $N/\sqrt n\leq0.48$, and of about $0.071$ for $N=300$ and $n=90000$, where $N/\sqrt n=1$.

\section{Diffusivity diagnostics}\label{sec:appendix_diffusivity}

Our theoretical framework assumes a continuous It\^o semimartingale structure for the particle dynamics.
Daily equity returns, however, are known to contain occasional jumps.
This appendix reports three diagnostics on the S\&P~500 panel of Section~\ref{sec:financial}, with $N=477$ assets and $n=1758$ daily increments.

\subsubsection*{Heavy tails: jumps or time-varying volatility.}
\begin{figure}[h]
    \centering
    \includegraphics[width=\textwidth]{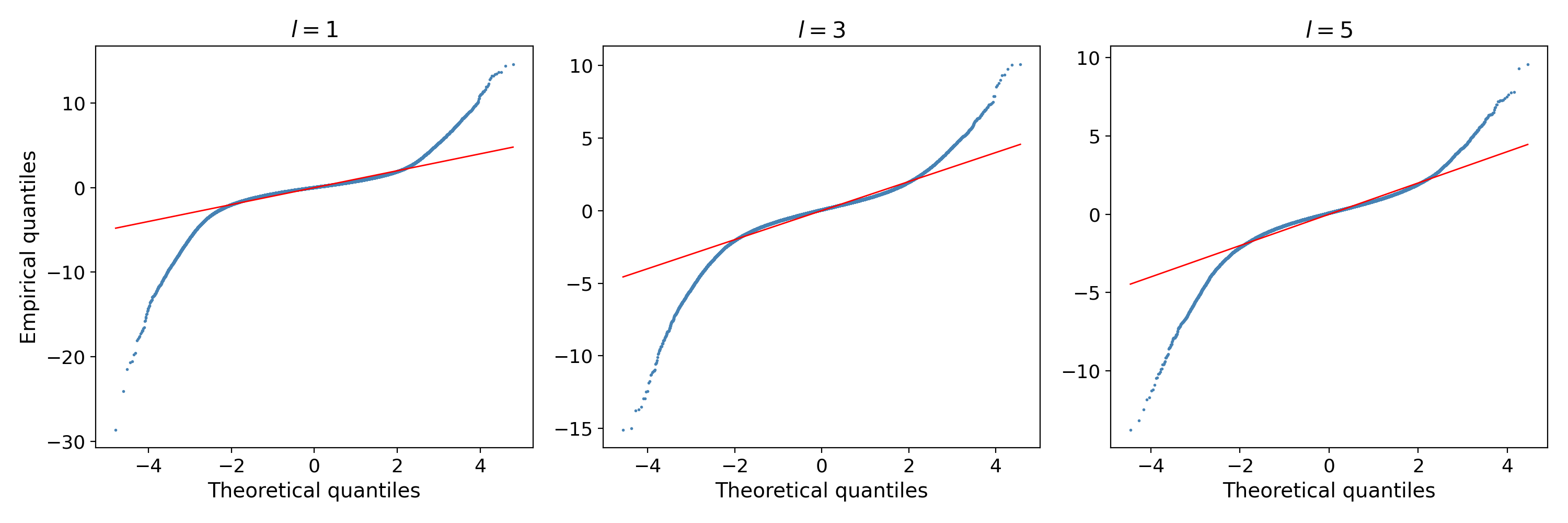}
    \caption{QQ-plots of pooled normalized log-returns against $\calN(0,1)$ for aggregation scales $l = 1, 3, 5$ ($N=477$, $n=1758$).}
    \label{fig:qqplot}
\end{figure}

\begin{figure}[h]
    \centering
    \includegraphics[width=\textwidth]{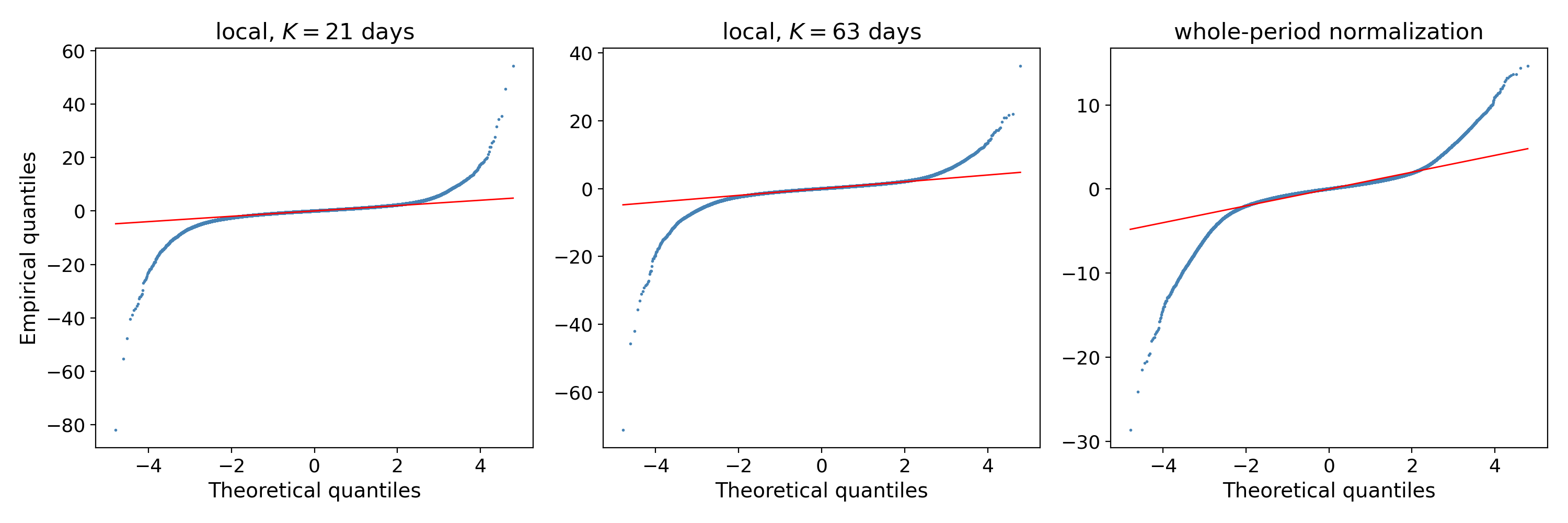}
    \caption{QQ-plots of pooled daily log-returns against $\calN(0,1)$, standardized by a local bipower volatility on the $21$ (left) or $63$ (middle) previous trading days, and by the realized variance over the whole period (right).}
    \label{fig:qq_local}
\end{figure}

For each asset $i$, we normalize the increments by the realized volatility:
\[
\widetilde{\Delta}_m X^i = \sqrt{\frac{n}{\widehat{QV}^i}} \, \Delta^n_m X^i , \qquad \widehat{QV}^i = \sum_{m=1}^{n-1} (\Delta^n_m X^i)^2.
\]
At the aggregation scale $l$, the sums of $l$ consecutive increments are normalized in the same way, with an additional factor $l^{-1/2}$.
Under a pure diffusion model with constant volatility, the normalized increments are approximately $\calN(0,1)$.
Figure~\ref{fig:qqplot} shows that their tails are much heavier than Gaussian, for the aggregation scales $l=1,3,5$.
The frequency of normalized increments larger than $4$ in absolute value stays between $0.56\%$ and $0.72\%$, against $0.006\%$ for a Gaussian variable.
This normalisation, however, uses the realized variance over the whole period, so a continuous model with time-varying volatility, which our framework allows, also produces heavy tails.
To separate jumps from the time variation of the volatility, we divide each daily return by a local volatility, estimated by bipower variation on the $21$ previous trading days, the current day being excluded.
Under a continuous model with slowly varying volatility, the locally standardized returns are approximately $\calN(0,1)$, so the remaining heavy tails are attributable to jumps.
Figure~\ref{fig:qq_local} shows that the tails remain much heavier than Gaussian, with a window of $21$ or $63$ days.
With the $21$-day window, about $1\%$ of the standardized returns exceed $4$ in absolute value, which corresponds to about $2.5$ events per asset and per year.
About $23\%$ of these events occur on days where at least $5\%$ of the assets have such a return, such as early April~2025, 9~November~2020, 6~November~2024 and 9~March~2020.
This suggests that the panel contains both idiosyncratic and common jumps.

\subsubsection*{Bipower-to-realized variation ratio.}
Under a pure diffusion model, both bipower variation $\widehat{BPV}^i$ and realized quadratic variation $\widehat{QV}^i$ converge to $\int_0^1 c^{ii}_s\,\d s$ as $n \to \infty$~\cite{barndorff2006econometrics}, so their ratio concentrates around $1$.
In the presence of jumps, the two estimators diverge: $\widehat{QV}^i$ includes the contribution of jumps, while $\widehat{BPV}^i$ remains robust to them and estimates the integrated volatility alone.
The ratio $\widehat{BPV}^i / \widehat{QV}^i$ therefore quantifies the share of total realized variation attributable to the continuous component: values close to $1$ indicate a predominantly diffusive behaviour, whereas values substantially below $1$ signal a non-negligible jump contribution.
Unlike the QQ-plots of Figure~\ref{fig:qqplot}, this ratio compares two estimators of the same integrated volatility for each asset, so it is not driven by the time variation of the volatility.
Ratios above $1$ can still occur at finite $n$, due to the sample fluctuations of both estimators and the finite-sample bias of $\widehat{BPV}^i$ under volatility clustering.

\begin{figure}[ht]
    \centering
    \includegraphics[width=0.65\textwidth]{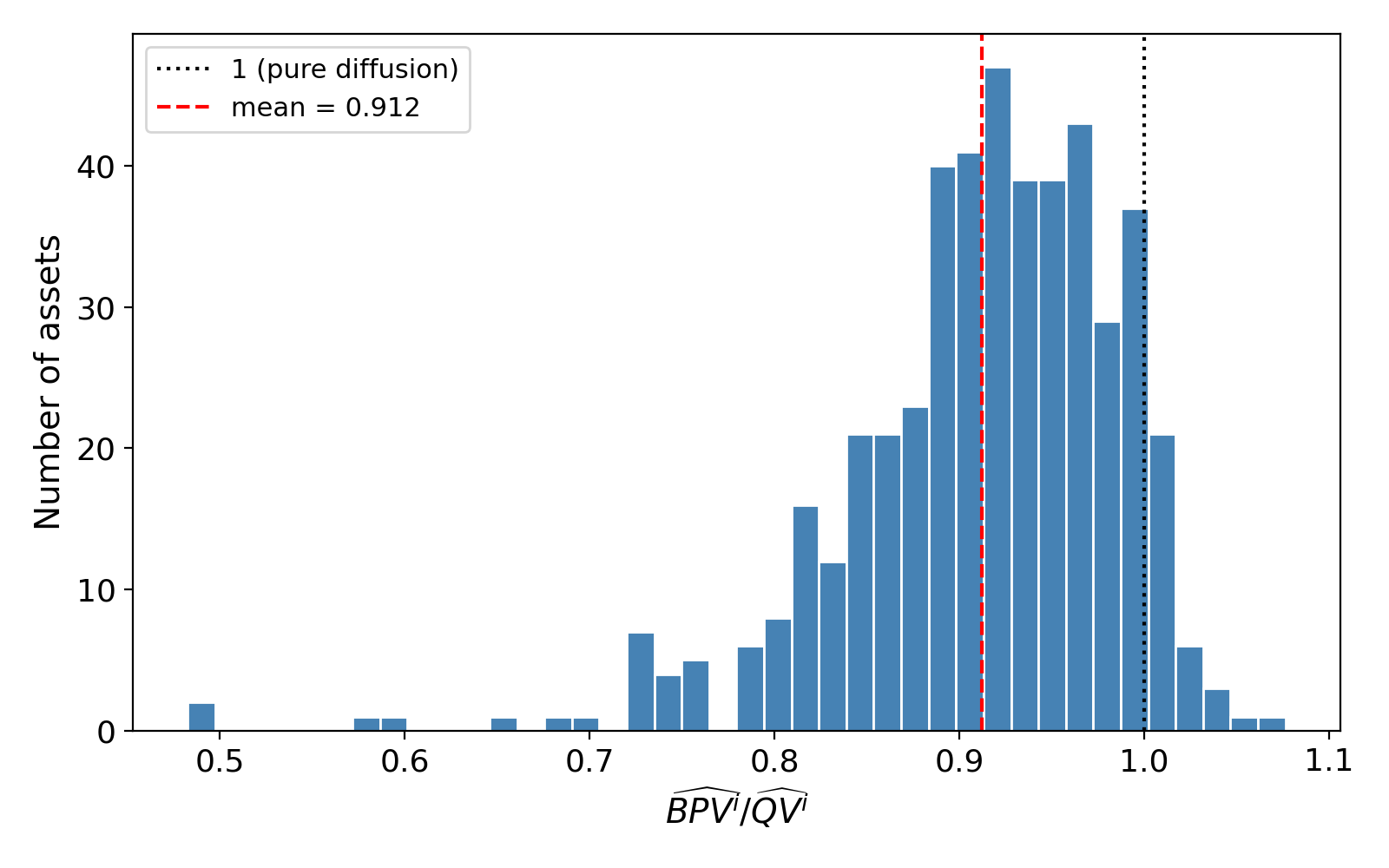}
    \caption{Empirical distribution of the ratio $\widehat{BPV}^i / \widehat{QV}^i$ across the $N = 477$ assets.
The dotted vertical line marks the asymptotic value $1$ under a pure diffusion model, the dashed line the panel mean $\bar R \approx 0.912$.}
    \label{fig:bpv_qv}
\end{figure}

Figure~\ref{fig:bpv_qv} displays the empirical distribution of this ratio across the $N = 477$ assets.
The bulk is concentrated between $0.7$ and $1.05$, with $98\%$ of the assets in this range and a mean of $\bar R \approx 0.912$.
This indicates that approximately $91\%$ of total realized variation is attributable to the continuous component on a typical asset.
Four assets display ratios below $0.6$, corresponding to stocks whose price history over the period contains a substantial jump component.

\subsubsection*{Robustness of the test statistic to jumps.}
Since the panel contains jumps, we check whether they drive the values of $U^{N,n}$ reported in Section~\ref{sec:financial}.
We flag as jumps the returns whose locally standardized value, with the $21$-day window, exceeds a threshold in absolute value.
We then recompute $U^{N,n}$ on the full panel, over the $1737$ days for which this local volatility is available, after removing the common jump days, or after setting the flagged returns to zero.
When the $37$ common jump days are removed, the $1700$ remaining increments are put end to end, so that $n=1700$ and two increments separated by a removed day are treated as consecutive in~\eqref{eq:def_Vn}.
Over these days, $U^{N,n}$ equals $11.5$ before removing the jumps, instead of $11.6$ over all $1758$ increments.
Table~\ref{tab:jumps} shows that $U^{N,n}$ increases in all cases, from $11.5$ to between $13.9$ and $15.1$.
The jumps thus inflate the estimated variance $V^{N,n}$ more than the statistic $F^{N,n}$, and the rejection of $H_0$ is not driven by them.

\begin{table}[h]
\centering
\begin{tabular}{lc}
\toprule
Variant & $U^{N,n}$ \\
\midrule
Full panel & 11.47 \\
Without the $37$ common jump days (at least $24$ assets above $4$) & 13.86 \\
Returns above $4$ set to zero & 14.15 \\
Returns above $3$ set to zero & 15.05 \\
\bottomrule
\end{tabular}
\caption{Statistic $U^{N,n}$ on the full panel ($N=477$) after removing jumps, over the $1737$ days for which the $21$-day local volatility is available.
Thresholds refer to the absolute value of the locally standardized returns.}
\label{tab:jumps}
\end{table}

Taken together, these diagnostics indicate that the continuous component accounts for most of the realized variation at the daily scale, while the panel appears to contain both idiosyncratic and common jumps.
These jumps are not covered by our continuous framework, but removing them strengthens rather than weakens the evidence for a common noise.

\section{Common noise beyond the market factor}\label{sec:appendix_residuals}

This appendix complements Section~\ref{sec:financial}.
We apply the test after removing a market factor from the returns.
We split the $477$ assets at random into two halves.
Within each window, the increments of each asset of the second half are regressed, with an intercept, on the average increment of the first half, and the test is applied to random subpanels of the residuals.
The market proxy is thus built from a disjoint set of assets, and does not depend on $N$.

\begin{figure}[ht]
    \centering
    \includegraphics[width=0.75\textwidth]{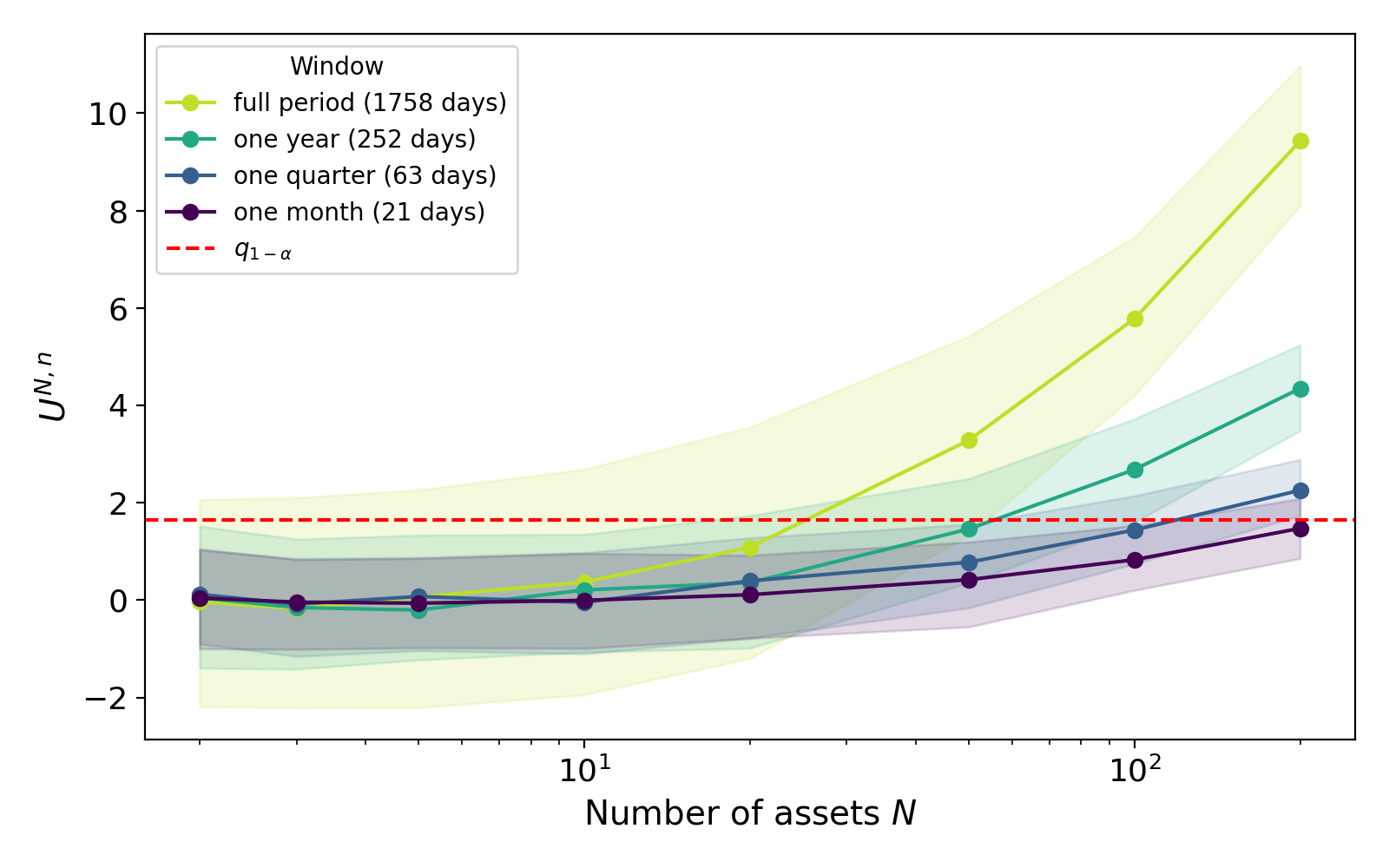}
    \caption{Median of $U^{N,n}$ on the residuals of a regression on the market, as a function of $N$, with an interquartile band, over non-overlapping windows of one month, one quarter or one year, and over the full period (about $600$ random subpanels per value of $N$ and per window length).
Dashed red line: critical value $q_{1-\alpha}$ ($\alpha=0.05$).}
    \label{fig:U_vs_N_resid}
\end{figure}

Figure~\ref{fig:U_vs_N_resid} shows that, for every window length, the median of $U^{N,n}$ stays below $q_{1-\alpha}$ up to $N=20$.
Over the full period, it reaches $3.3$ for $N=50$ and $9.4$ for $N=200$.

These values are descriptive.
The experiments are even further from the joint regime~\eqref{eq:joint_regime}, with $\sqrt n\approx4.6$ for windows of one month.
The residuals are not exactly a particle system of the form~\eqref{eq:particle_system}, since the regression coefficients are estimated and the market proxy is built from half of the assets only.
For small $N$, the dispersion of $U^{N,n}$ on the residuals is also larger than that of a standard Gaussian variable.

\section{Notation}\label{sec:appendix_notation}

This section gathers the notation used throughout the paper.
Symbols introduced inside a single proof are local to that proof and are not listed.
Unless stated otherwise, all random quantities are considered under the measure $\PP^N_\theta$ in force, and $\|\cdot\|_{L^p}$ denotes the $L^p$ norm under this measure.

{\renewcommand{\arraystretch}{1.25}
\begin{longtable}{p{0.27\textwidth} p{0.67\textwidth}}
\multicolumn{2}{l}{\textbf{General conventions}} \\[2pt]
$[0,1]$ & Time interval. \\
$N\geq2$ & Number of particles. Along the asymptotic regime, $N=N_n$ is a function of $n$. \\
$n$ & Number of observation steps on $[0,1]$. \\
$h_n$, $t_m$ & Mesh $h_n=1/n$ and observation times $t_m=m\,h_n$, $m=0,\ldots,n$. \\
$I_m$ & Observation interval $[t_{m-1},t_m)$, $m=1,\ldots,n$. \\
$\Delta^n_m Y$ & Increment $Y_{t_m}-Y_{t_{m-1}}$ of a process $Y$. For the system, $\Delta^n_m\bm X=(\Delta^n_mX^1,\ldots,\Delta^n_mX^N)^\top\in \R^N$. \\
$|\cdot|$ & Euclidean norm on $\R$ or $\R^N$. \\
$\|\cdot\|_F$, $\langle\cdot,\cdot\rangle_F$ & Frobenius norm and Frobenius inner product $\langle A,B\rangle_F=\tr(A^\top B)$ on $\R^{N\times N}$. \\
$\mathbf 1$, $I_N$ & All-ones vector $(1,\ldots,1)^\top\in \R^N$ and identity matrix of $\R^{N\times N}$. \\
$J$ & Off-diagonal matrix $J=\mathbf 1\mathbf 1^\top-I_N$. \\
$\mathds 1_A$ & Indicator function of a set $A$. \\
$\delta_x$ & Dirac mass at $x\in \R$. \\
$C$ & Positive constant depending only on $(L,\underline\sigma,\mu_0)$ and on the moment orders involved, in particular independent of $N$, $n$, $\kappa$ and $\theta\in \Theta$. Its value may change from line to line. \\
$\calN(a,s^2)$, $\Phi$, $q_{1-\alpha}$ & Gaussian law with mean $a$ and variance $s^2$, standard Gaussian distribution function, and its quantile of order $1-\alpha$. \\
$\xrightarrow{\PP}$, $\xrightarrow{\calL}$ & Convergence in probability and in law under the measure in force, see \cite[Chapter~2]{vanderVaart1998}. Along a sequence $(\theta_n)_{n\geq1}$, the measure $\PP^N_{\theta_n}$ and the space $\calC^{N_n}$ vary with $n$. \\[6pt]
\multicolumn{2}{l}{\textbf{Measures and regularity}} \\[2pt]
$p\geq8$ & Integrability index of Assumption~\ref{ass:initial_condition}, fixed throughout. \\
$\PPRR$ & Probability measures on $\R$ with a finite moment of order $p$. \\
$\Pi(\mu,\nu)$ & Probability measures on $\R\times\R$ with marginals $\mu$ and $\nu$. \\
$\mathcal W_2$ & Wasserstein distance of order $2$, see \eqref{eq:def_wasserstein_distance}. \\
$|f|_{\Lip}$ & For $f:[0,1]\times\R\times\PDRR\to\R$, smallest $C\geq0$ such that $|f(t,x,\mu)-f(t,y,\nu)|\leq C\,(|x-y|+\mathcal W_2(\mu,\nu))$ for all $t\in[0,1]$, $x,y\in \R$ and $\mu,\nu\in \PDRR$, with $|f|_{\Lip}=+\infty$ if no such constant exists. \\
$|f|_{1/2}$ & For $f:[0,1]\times\R\times\PDRR\to\R$, smallest $C\geq0$ such that $|f(t,x,\mu)-f(s,x,\mu)|\leq C\,(1+|x|+\mathcal W_2(\mu,\delta_0))\,|t-s|^{1/2}$ for all $s,t\in[0,1]$, $x\in \R$ and $\mu\in \PDRR$, with $|f|_{1/2}=+\infty$ if no such constant exists. \\
$\mu_0$ & Initial law of each particle, $\calL(X^1_0,\ldots,X^N_0) = \mu_0^{\otimes N}$. \\
$\mu^N_t$, $\mu^N_x$ & Empirical measure $N^{-1} \sum_{i=1}^N\delta_{X^i_t}$ of the system at time $t$, and $N^{-1} \sum_{i=1}^N\delta_{x^i}$ for $x=(x^1,\ldots,x^N)\in \R^N$. \\[6pt]

\multicolumn{2}{l}{\textbf{Parameters}} \\[2pt]
$L$, $\underline\sigma$ & Uniform Lipschitz, Hölder and anchoring bound, and ellipticity constant, fixed throughout. \\
$\calB$, $\calS$, $\calS_0$ & Classes of drifts, idiosyncratic coefficients and common-noise coefficients satisfying Assumptions~\ref{ass:drift}, \ref{ass:sigma} and \ref{ass:sigma_0} respectively, with Lipschitz, Hölder and anchoring constants bounded by $L$. \\
$\Theta$, $\theta$ & Parameter space $\Theta=\calB\times\calS\times\calS_0$ and its generic element $\theta=(b,\sigma,\sigma_0)$. \\
$\Theta(\kappa)$ & $\calB\times\calS\times\calS_0(\kappa)$ for $\kappa\in[0,1]$, so that $\Theta(1)=\Theta$. \\
$\theta^0$ & Parameter $(b,\sigma,0)$ associated with $\theta=(b,\sigma,\sigma_0)$. A superscript $0$ on a parameter indicates that its common-noise coefficient vanishes identically. \\
$\calS_0^0$, $\calS_0^1$ & Common-noise coefficients that vanish identically, and that are positive everywhere on $[0,1]\times\R\times\PDRR$. \\
$\Theta^k$ & $\calB\times\calS\times\calS_0^k$, $k\in \{0,1\}$. In particular $\Theta^0=\Theta(0)=\{\theta^0, \, \theta\in\Theta\}$. \\
$H_0$, $H_1$ & Null hypothesis $\sigma_0\in\calS_0^0$ and alternative hypothesis $\sigma_0\in\calS_0^1$. \\
$\kappa$, $\calS_0(\kappa)$ & Amplitude of the common noise, possibly depending on $(N,n)$, and calibrated class of \eqref{eq:def_S0_kappa}, $\kappa\in[0,1]$. \\
$\kappa_{N,n}$ & Detection scale $N^{-1/2}n^{-1/4}$, see \eqref{eq:joint_regime}. \\
$\rho\in \calS_0$ & Direction of the local alternative. A constant $\rho$ with $\rho^2\in(0,L^2]$ is identified with the corresponding constant function. \\
$\sigma_{0,n}$, $\theta_n$ & Local alternative $\sigma_{0,n} = \kappa_{N,n} \, \rho$ and associated parameter $\theta_n=(b,\sigma,\sigma_{0,n})$, for a nuisance $(b,\sigma)\in\calB\times\calS$. \\
$\Theta_{\mathrm{cst}}$, $\Theta^0_{\mathrm{cst}}$ & Parameters $(b,\sigma,\sigma_0)\in\Theta$ with constant $\sigma^2\in[\underline\sigma^2,L^2]$ and constant $\sigma_0$ with $\sigma_0^2\in[0,L^2]$, and $\Theta^0_{\mathrm{cst}}=\Theta_{\mathrm{cst}}\cap\Theta^0$. \\
Joint regime & $N\to\infty$, $N=o(n^{1/2})$ and $\sigma_0\in \calS_0(\kappa)$ with $\kappa\leq\kappa_{N,n}$, stated in~\eqref{eq:joint_regime}. \\[6pt]
\multicolumn{2}{l}{\textbf{Canonical space and statistical model}} \\[2pt]
$\calC^N$, $\calF$ & Space $\CTN$ endowed with the topology of uniform convergence, and its Borel $\sigma$-field. \\
$\bm X=(X^1,\ldots,X^N)$ & Canonical process on $\calC^N$, $X^i_t(\omega) = \omega^i_t$. \\
$\FF=(\calF_t)_{t\in[0,1]}$ & Natural filtration of $\bm X$. \\
$\calF^{\,n}_m$ & Observation $\sigma$-field $\sigma(\bm X_{t_k},\,0\leq k\leq m)$, $m=0,\ldots,n$. \\
$\PP^N_\theta$, $\E_{\PP^N_\theta}$ & Law on $(\calC^N,\calF)$ of the unique weak solution of \eqref{eq:particle_system} with $N$ particles and coefficients $\theta=(b,\sigma,\sigma_0)$, and the corresponding expectation. For a sequence $(\theta_n)_{n\geq1}$ and $N=N_n$, $\PP^N_{\theta_n}$ is a measure on $\calC^{N_n}$. \\
$\calE_n$ & Statistical experiment \eqref{eq:experiment}. \\[6pt]

\multicolumn{2}{l}{\textbf{Dynamics}} \\[2pt]
$B^1,\ldots,B^N$, $B^0$ & Idiosyncratic and common Brownian motions, and $\bm B = (B^1,\ldots,B^N,B^0)$. \\
$b^i_t$, $\sigma^i_t$, $\sigma^i_{0,t}$ & Coefficients along the trajectory, $b(t,X^i_t,\mu^N_t)$, $\sigma(t,X^i_t,\mu^N_t)$ and $\sigma_0(t,X^i_t,\mu^N_t)$. \\
$\bm M, M^i$ & Martingale part $\bm M = (M^1,...,M^N)$ with $\d M^i_t = \sigma^i_t \d B^i_t + \sigma^i_{0,t} \d B^0_t $ of $X^i$, so that $\d X^i_t = b^i_t\d t + \d M^i_t$. \\
$\bm b$, $\Sigma$ & Drift vector and diffusion matrix of the matrix form \eqref{eq:particle_system_matrix}. \\
$c^{ij}_t$, $c_t$ & Instantaneous covariations \eqref{eq:def_vs}, which satisfy $\d\langle M^i,M^j\rangle_t=c^{ij}_t\d t$, and covariation matrix $c_t=(c^{ij}_t)_{1\leq i,j\leq N} = \Sigma(t,\bm X_t)\Sigma(t,\bm X_t)^\top$. \\
$\hat c_m$ & Empirical covariation matrix $\Delta^n_m\bm X\,(\Delta^n_m\bm X)^\top$. \\[6pt]

\multicolumn{2}{l}{\textbf{Statistics}} \\[2pt]
$F^N$, $F^{N,n}$ & Aggregated off-diagonal covariation \eqref{eq:def_F_N} and its realized estimator \eqref{eq:def_FNn}. \\
$g_m$, $g(t)$ & $\tr(\hat c_mJ)$ and $\tr(c_tJ)$, so that $F^{N,n} = \frac{1}{N(N-1)} \sum_{m=1}^ng_m$ and $F^N = \frac{1}{N(N-1)} \int_0^1g(t)\d t$. \\
$V^N$ & Conditional asymptotic variance \eqref{eq:def_V^N}, equal to $\frac{2}{N^2(N-1)^2} \int_0^1\tr(c_tJc_tJ)\d t$. \\
$\bar{V}^N$ & Deterministic normaliser $\EP[V^N]$. It depends on $\theta$, hence on $n$ through $\sigma_{0,n}$ under local alternatives. \\
$V^{N,n}$ & Estimator \eqref{eq:def_Vn} of $V^N$, built from the differences $A^{ijkl}_n-D^{ijkl}_n$. \\
$U^{N,n}$ & Test statistic \eqref{eq:U_N_def} on $\{V^{N,n}>0\}$, set to $0$ on $\{V^{N,n}\leq0\}$ by \eqref{eq:convention_UNn}. \\
$\phi^{N,n}$ & Test \eqref{eq:test} of asymptotic level $\alpha\in(0,1)$, equal to $1$ on $\{V^{N,n}\leq0\}$. \\
$M^{N,n}$, $S^{N,n}$ & Centered statistic and signal term \eqref{eq:def_MNn_SNn}, set to $0$ on $\{V^{N,n}\leq0\}$, so that $U^{N,n}=M^{N,n}+S^{N,n}$ everywhere. \\[6pt]

\multicolumn{2}{l}{\textbf{Martingale decomposition}} \\[2pt]
$R^{N,n}$ & Drift remainder in \eqref{eq:decomp_mart_drift}. \\
$\xi^{N,n}_m$, $\chi^{N,n}_m$ & Martingale difference array $\frac{2\sqrt n}{N(N-1)} \sum_{i\neq j} \int_{I_m}(X^i_s-X^i_{t_{m-1}})\d M^j_s$ and its normalisation $\xi^{N,n}_m/\sqrt{\bar{V}^N}$. \\
$K^j_t$ & $\sum_{i\neq j}(X^i_t-X^i_{t_{m-1}})$ for $t\in I_m$, with drift part $K^{j,\mathrm{dr}}_t$ and martingale part $K^{j,\mathrm{mart}}_t$. \\[6pt]

\multicolumn{2}{l}{\textbf{Mean-field limits}} \\[2pt]
$\bm Y=(Y^1,\ldots,Y^N)$, $\nu^N_t$ & Solution of \eqref{eq:particle_system} with $\sigma_0\equiv0$, driven by the same $(X^i_0,B^i)_{1\leq i\leq N}$, and its empirical measure. \\
$\bar Y^i$, $\nu_t$ & Independent copies, defined in \eqref{eq:particle_system_no_CN}, of the solution of the McKean-Vlasov equation \eqref{eq:MKV_no_CN} without common noise, and its deterministic flow $\nu_t = \calL(\bar Y^1_t)$. \\
$\gamma(\rho)$ & Local signal-to-noise ratio of Theorem~\ref{thm:test_local_alternative}, computed along $(\nu_t)_{t\in[0,1]}$. It equals $\rho^2/(\sqrt2\,\sigma^2)$ when $\rho$ and $\sigma$ are constant. \\
$F^\infty$ & Limit of $F^N$ under a fixed alternative $\sigma_0\in \calS_0^1$, namely $F^\infty = \int_0^1\big(\int_\R\sigma_0(t,x,\mu_t)\,\mu_t(\mathrm{d}x)\big)^2\d t$, where $\mu_t$ is the conditional law given $B^0$ of the limiting McKean-Vlasov process with common noise, see \cite[Theorem~2.12]{Carmona_Delarue2}. \\[6pt]

\multicolumn{2}{l}{\textbf{Optimality}} \\[2pt]
$\theta^0_n$, $\theta_n$, $\vartheta^0_n$, $\vartheta_n$ & Sequences of parameters \eqref{eq:param_sequences}. The letter $\vartheta$ is reserved for parameters with zero drift. \\
$\Lambda_n$ & Log-likelihood ratio of $\PP^N_{\vartheta_n}|_{\calF^{\,n}_n}$ with respect to $\PP^N_{\vartheta^0_n}|_{\calF^{\,n}_n}$. \\
$\psi^{N,n}$ & Generic $\calF^{\,n}_n$-measurable test. \\
$\bar b_n$, $\bar\PP^{N,n}_\theta$ & Drift frozen at the last grid point and associated law for $\theta\in\Theta_{\mathrm{cst}}$, defined at the beginning of Section~\ref{sec:proofs_results_optimality}. \\
$T_n$ & Euler reduction map of Lemma~\ref{lem:euler_reduction}. \\
\end{longtable}}

\bigskip
\printbibliography

\end{document}